\documentclass[11pt,letterpaper,reqno]{amsart}
\usepackage[foot]{amsaddr}
\usepackage[margin=1in]{geometry}
\usepackage{amsmath,amsthm,amsfonts,amssymb,mathrsfs}
\usepackage{hyperref,color,enumerate}
\usepackage{graphicx,bm}
\allowdisplaybreaks
\hypersetup{
  pdftitle={Sample covariance matrices under quadratic-form concentration: An anisotropic local law and Tracy--Widom fluctuations at a random edge},
  pdfauthor={Yunxiao Ma; Long Yu; Wang Zhou}
}

\numberwithin{equation}{section}
\theoremstyle{plain}
\newtheorem{theorem}{Theorem}[section]
\newtheorem{proposition}[theorem]{Proposition}
\newtheorem{lemma}[theorem]{Lemma}
\newtheorem{corollary}[theorem]{Corollary}
\theoremstyle{definition}
\newtheorem{assumption}[theorem]{Assumption}
\newtheorem{definition}[theorem]{Definition}
\newtheorem{remark}[theorem]{Remark}
\newtheorem{example}[theorem]{Example}
\DeclareMathOperator{\Tr}{Tr}
\DeclareMathOperator{\diag}{diag}
\DeclareMathOperator{\supp}{supp}
\DeclareMathOperator{\Var}{Var}

\DeclareMathOperator{\Impart}{Im}
\DeclareMathOperator{\Repart}{Re}
\newcommand{\E}{\mathbb E}
\newcommand{\Prob}{\mathbb P}
\newcommand{\C}{\mathbb C}
\newcommand{\R}{\mathbb R}
\newcommand{\cE}{\mathcal E}
\newcommand{\bA}{\mathbf A}
\newcommand{\bB}{\mathbf B}
\newcommand{\bC}{\mathbf C}
\newcommand{\bD}{\mathbf D}
\newcommand{\bG}{\mathbf G}
\newcommand{\bH}{\mathbf H}
\newcommand{\bI}{\mathbf I}
\newcommand{\bK}{\mathbf K}
\newcommand{\bM}{\mathbf M}

\newcommand{\bR}{\mathbf R}

\newcommand{\bT}{\mathbf T}
\newcommand{\bV}{\mathbf V}

\newcommand{\bY}{\mathbf Y}

\newcommand{\bSigma}{\bm\Sigma}
\newcommand{\bx}{\mathbf x}
\newcommand{\by}{\mathbf y}
\newcommand{\bu}{\mathbf u}
\newcommand{\bv}{\mathbf v}
\newcommand{\bDelta}{\bm\Delta}

\newcommand{\cM}{\boldsymbol{\mathcal M}}

\newcommand{\Lpop}{\mathsf L_0}
\newcommand{\Lcut}{\mathsf L_{\cut}}
\newcommand{\Lemp}{\mathsf L_{\emp}}
\newcommand{\hM}{\widehat{\mathbf M}}

\newcommand{\cS}{\mathcal S}
\newcommand{\op}{\mathrm{op}}
\newcommand{\Frob}{\mathrm F}
\newcommand{\emp}{\mathrm e}
\newcommand{\cut}{\mathrm c}
\newcommand{\TW}{\mathrm{TW}}
\newcommand{\dd}{\,\mathrm d}
\newcommand{\one}{\mathbf 1}
\newcommand{\ii}{\mathrm i}

\title[Tracy--Widom law at a random edge]{Sample covariance matrices under\\
quadratic-form concentration: An anisotropic local law\\
and Tracy--Widom fluctuations at a random edge}
\author[Yunxiao Ma]{Yunxiao Ma$^{1,2}$}
\address{$^{1}$School of Mathematics, Harbin Institute of Technology}
\address{$^{2}$Department of Statistics and Data Science, National University of Singapore}
\author[Long Yu]{Long Yu$^{3}$}
\address{$^{3}$School of Statistics and Data Science, Institute of Data Science and Statistics,\newline\hspace*{\parindent}Shanghai University of Finance and Economics}
\author[Wang Zhou]{Wang Zhou$^{2,\ast}$}
\thanks{$^{\ast}$Corresponding author: \href{mailto:wangzhou@nus.edu.sg}{\texttt{wangzhou@nus.edu.sg}}}
\date{}

\begin{document}

\begin{abstract}
In this paper, we prove an anisotropic local law for sample covariance
matrices near a random right edge and a Tracy--Widom law for the largest
eigenvalue centered at that edge, both under the same quadratic-form
concentration condition.
We consider independent centered observations
$\bx_1,\ldots,\bx_N\in\R^n$ with $n\asymp N$ and a common,
possibly singular covariance matrix $\bSigma$, allowing dependence among
the coordinates of each observation.
Writing $\rho_i=\|\bx_i\|^2/\Tr\bSigma$, we assume
$\bigl|\bx_i^\top\bA\bx_i-\rho_i\Tr(\bSigma\bA)\bigr|\prec\|\bA\|_{\Frob}$
for deterministic $\bA$, with $|\rho_i-1|\prec N^{-\alpha}$ for some
fixed $0<\alpha\leq 1/2$.
Conditioning on the narrow intervals containing the observed $\rho_i$
yields concentration of quadratic forms around their conditional means
on the Frobenius scale, and the conditional second moments determine a
random equivalent of the resolvent and the associated right edge.
Near this edge, the anisotropic error bound has the same form as for
$\alpha=1/2$, and the conditional law of the centered and scaled largest
eigenvalue given these intervals converges weakly in probability to $\TW_1$.
When this edge is replaced by a deterministic centering, two phase
transitions occur at $\alpha=1/3$ and $\alpha=1/6$.
\end{abstract}

\maketitle

\section{Introduction}\label{sec:intro}

Let $\bx_1,\ldots,\bx_N$ be independent, centered observations in
$\R^n$ with common covariance $\bSigma$, where $n\asymp N$, and let
\[
 \bK=\frac1N\sum_{i=1}^N\bx_i\bx_i^\top
\]
be the sample covariance matrix, whose largest eigenvalue we denote by
$\lambda_1$. For Gaussian observations with $\bSigma=\bI$, $\lambda_1$
fluctuates on the $N^{-2/3}$ scale about the right edge of the
Marchenko--Pastur law, with a type~1 Tracy--Widom limit in the real case
\cite{Johnstone2001} and a type~2 limit in the complex case
\cite{Johansson2000}. This edge universality extends, under suitable
moment and regularity conditions, to observations of the form
$\bx_i=\bSigma^{1/2}\mathbf z_i$, where $\mathbf z_i$ has independent
entries with mean zero and unit variance
\cite{Soshnikov2002,ElKaroui2007,Peche2009,BaoPanZhou2015,HachemHardyNajim2016,LeeSchnelli2016,KnowlesYin2017,FanJohnstone2022},
namely
\begin{equation}\label{eq:intro-classical}
 \gamma_0N^{2/3}(\lambda_1-\Lpop)\Rightarrow\TW_1,
\end{equation}
where $\TW_1$ is the Tracy--Widom law with $\beta=1$, that is, the
limiting law of the rescaled largest eigenvalue of the Gaussian
orthogonal ensemble (GOE), $\Lpop$ is the rightmost edge of the support
of the deformed Marchenko--Pastur law and $\gamma_0$ is a
deterministic scaling factor of order one.

The proofs of \eqref{eq:intro-classical} rely on the independence of
the entries of $\mathbf z_i$, and in this paper we dispense with this
structure and assume only a concentration condition for the quadratic
forms of the observations, which allows dependent coordinates and
fluctuations of the norms of the observations of larger order than for
independent entries.
Let $\rho_i=\|\bx_i\|^2/\Tr\bSigma$ denote the normalized squared norm
of $\bx_i$. For a fixed $0<\alpha\le1/2$, we impose the quadratic-form
concentration (QFC) condition
\begin{equation}\label{eq:intro-split}
 \left|\bx_i^\top\bA\bx_i-\rho_i\Tr(\bSigma\bA)\right|\prec\|\bA\|_{\Frob},
 \qquad
 |\rho_i-1|\prec N^{-\alpha},
\end{equation}
uniformly in $1\le i\le N$ and in the choice of deterministic
$\bA\in\C^{n\times n}$. Here $\prec$ denotes stochastic domination
(Definition~\ref{def:domination}).
We show that under the QFC condition $\lambda_1$ has
Tracy--Widom fluctuations for every $\alpha$, but around a random edge
determined by the observed norms, and that the centering at $\Lpop$ in
\eqref{eq:intro-classical} remains valid in general only for
$\alpha>1/3$, and the centering at a second deterministic edge only
for $\alpha>1/6$.

For $\alpha=1/2$, the QFC condition is equivalent to
$|\bx_i^\top\bA\bx_i-\Tr(\bSigma\bA)|\prec\|\bA\|_{\Frob}$, under which
Fan et~al.~\cite{FanEtAl2026} proved an optimal averaged local law for the
resolvent of $\bK$, and an anisotropic local law under an additional
assumption on cumulant tensors, and Ma and Misiakiewicz~\cite{MaMisiakiewicz2026} removed
this additional assumption by a zigzag strategy along a characteristic
flow. Among the open problems at the end of their paper,
Ma and Misiakiewicz~\cite{MaMisiakiewicz2026} ask whether their assumptions alone imply
edge universality at every regular soft edge. We answer this question
affirmatively at the rightmost edge and extend the result to the whole
range $0<\alpha\le1/2$. For $\alpha<1/2$, the QFC condition describes
observations whose norms have relative fluctuations of order
$N^{-\alpha}$, such as elliptical data under the bounded support
condition of Wen et~al.~\cite[Condition~2.8]{WenEtAl2022} and the two-point
Gaussian mixture of Fan et~al.~\cite[Example~2.16]{FanEtAl2026}, for which they
note that their averaged local law does not hold in its quantitative
form, and further examples are given in Section~\ref{sec:examples}.

\subsection{Main contributions}\label{A:sec-results}

Suppose that the observations satisfy the assumptions of
Section~\ref{sec:assumptions}, including the quadratic-form concentration
condition \eqref{eq:intro-split} for a fixed $0<\alpha\le1/2$, and that
$\Lpop$ is a regular right edge. Let $\cE$ record the length label of each
observation, which discretizes its normalized squared norm $\rho_i$. The
conditional second moments $\E[\bx_i\bx_i^\top\mid\cE]$ determine a random
equivalent $\bM_{\emp}(z)$ for the sample resolvent $\bR(z)=(\bK-z\bI_n)^{-1}$.
The measure with Stieltjes transform $m_{\emp}(z)=N^{-1}\Tr\bM_{\emp}(z)$
has right edge $\Lemp$ and scaling factor $\gamma_{\emp}$, as defined in
Section~\ref{A:sec-edges}. We present the anisotropic local
law of Theorem~\ref{thm:local}(ii) and the Tracy--Widom limit of
Theorem~\ref{thm:tw} in abbreviated form.

\begin{theorem}\label{A:thm-informal}
There exist constants $r,\eta_0>0$ such that, for every fixed $\epsilon>0$,
uniformly in $z=E+\ii\eta$ with $|E-\Lemp|\le r$ and
$N^{-1+\epsilon}\le\eta\le\eta_0$, and in the choice of $\cE$-measurable
unit vectors $\bu,\bv$,
\[
 \left|\bu^*(\bR(z)-\bM_{\emp}(z))\bv\right|
 \prec \sqrt{\frac{\Impart m_{\emp}(z)}{N\eta}}+\frac1{N\eta}.
\]
\end{theorem}

The random equivalent absorbs the fluctuations of the norms of the
observations, so the error bound has the same form for every $\alpha$.
Theorem~\ref{thm:local} also gives the averaged local law, and
Lemma~\ref{lem:rigidity} gives rigidity of the largest eigenvalues
about the classical locations associated with $m_{\emp}$.

\begin{theorem}\label{A:thm-intro-tw}
For every fixed $s\in\R$,
\[
 \Prob\!\left\{\gamma_{\emp}N^{2/3}(\lambda_1-\Lemp)\le s
                   \,\middle|\,\cE\right\}
 \xrightarrow{\Prob} F_1(s),
\]
where $F_1$ is the distribution function of the Tracy--Widom law of
type~1. More generally, for every fixed $k$, the conditional joint
distribution of the $k$ largest eigenvalues, centered at $\Lemp$ and
scaled by $\gamma_{\emp}N^{2/3}$, converges weakly in probability to
the GOE edge limit. Both conclusions also hold unconditionally.
\end{theorem}

To determine when $\Lemp$ can be replaced by a deterministic centering,
let $\Lcut$ denote the deterministic edge defined in
Section~\ref{A:sec-edges}, with scaling factor $\gamma_{\cut}$, and write
\[
 \lambda_1-\Lpop=(\lambda_1-\Lemp)+(\Lemp-\Lcut)+(\Lcut-\Lpop).
\]
Let $\mathsf V_N=N^{-1}\sum_{i=1}^N\E(\rho_i-1)^2$.
Proposition~\ref{prop:edgecomparison} identifies a variance term
$\varkappa_N\mathsf V_N$ in $\Lcut-\Lpop$ and a random term of standard
deviation $\Lpop\sqrt{\mathsf V_N/N}$ in $\Lemp-\Lcut$. These terms
reach the $N^{-2/3}$ fluctuation scale at $\mathsf V_N\asymp N^{-2/3}$
and $\mathsf V_N\asymp N^{-1/3}$, respectively. In particular, when
$\mathsf V_N\asymp N^{-2\alpha}$, Corollaries~\ref{thm:cut}
and~\ref{thm:pop} give
\[
 \begin{aligned}
 \gamma_0N^{2/3}(\lambda_1-\Lpop)\Rightarrow\TW_1
   &\quad\Longleftrightarrow\quad \alpha>\tfrac13,\\
 \gamma_{\cut}N^{2/3}(\lambda_1-\Lcut)\Rightarrow\TW_1
   &\quad\Longleftrightarrow\quad \alpha>\tfrac16.
 \end{aligned}
\]
Under the respective convergence conditions in those corollaries, the
critical limit is a deterministically shifted Tracy--Widom law at
$\alpha=1/3$ and the convolution of a Tracy--Widom law with a Gaussian
law at $\alpha=1/6$.

For $\alpha=1/2$, the three edges agree up to $O_\prec(N^{-1})$, and
Corollary~\ref{thm:pop} recovers the Tracy--Widom limit
\eqref{eq:intro-classical} for the largest eigenvalue, as in
Chen and Lyu~\cite{ChenLyu2026}. Under the edge regularity condition of
Assumption~\ref{ass:edge}, the same centering and scaling yield the
joint GOE edge limit for any fixed number of leading eigenvalues,
without requiring a uniform positive lower bound on the eigenvalues
of $\bSigma$.

\subsection{Proof ideas}\label{A:sec-ideas}

When $\alpha<1/2$, condition \eqref{eq:intro-split} allows the fluctuations
of $\bx_i^\top\bA\bx_i$ about $\Tr(\bSigma\bA)$ to exceed the Frobenius
scale, but only through the term $(\rho_i-1)\Tr(\bSigma\bA)$. We therefore
condition on the length labels of the observations, choosing bins fine
enough that the variation of $\rho_i$ within each bin is negligible and
few enough that the moment bounds transfer to the conditional law for
typical labels. Given these labels, the observations remain independent
and their quadratic forms concentrate at the Frobenius scale around
$\Tr(\bC_i\bA)$, where the conditional second moments $\bC_i$ may vary
with $i$ and need not be proportional to $\bSigma$. We use the
decomposition $\bC_i=r_i\bSigma+\bD_i$, where $r_i$ is the conditional
mean of $\rho_i$ given the length label of $\bx_i$. The bound $\|\bD_i\|_{\Frob}\prec1$
makes the contribution of $\bD_i$ to normalized traces small enough to
characterize the right edge $\Lemp$ of the random equivalent
$\bM_{\emp}$ through a scalar equation and to establish the square-root
behavior of the density there.

For the averaged local law, averaging the centered quadratic forms with
the weights arising from their respective denominators controls the
residual in the scalar equation, whose stability then gives the trace
estimate. The anisotropic law requires a bound in each fixed direction,
for which the trace estimate alone is insufficient, while an expansion
in the coordinates of $\bx_i$ introduces higher cumulants that
\eqref{eq:intro-split} does not directly control. We adapt the resampling
method of Henheik and Knowles~\cite{HenheikKnowles2026} by resampling each observation as a
whole from its conditional law given its length label, independently
across observations, along an interpolation from $\bM_{\emp}$ to the
sample resolvent. By the rank-one resolvent identity, averaging over the
replacement of $\bx_i$ replaces its outer product by $\bC_i$ in the
leading jump term, which then cancels, per unit time, the corresponding
term in the derivative at fixed observations. The cancellation occurs
for each $i$ before summation, allowing us to control the remaining drift
and martingale and obtain the optimal directional bound even when the
conditional second moments differ.

For the Tracy--Widom limit, the difficulty is to introduce a common
isotropic Gaussian component while controlling the motion of the edge.
We first compare smoothed eigenvalue counts along an Ornstein--Uhlenbeck
flow that preserves every $\bC_i$ and hence fixes both the edge and its
scaling factor. The generator expansion contains a fourth-cumulant term with two
resolvent errors whose separate bounds are too large after integration
over the required flow time, so we delete a second observation to
estimate their product in conditional expectation, retaining the count
weights and the individual second moments. Since the Gaussian covariance
produced by the flow still depends on $i$ and may be singular, we deform
it along two paths. On Path~I, removing the corrections $\bD_i$ brings
the anisotropic local law directly into the comparison, as the derivative
of the smoothed count involves the resolvent in the eigendirections of
$\bD_i$. On Path~II, we add noise only in the eigendirections of
$\bSigma$ with small eigenvalues, where we prove a sharper trace
estimate. By moving the counting interval with the current edge and
scaling factor, we obtain a contribution from its endpoints that cancels the
leading drift due to the covariance change, allowing us to compare the
original edge counts with those at the endpoint and conclude by coupling
to a real white Wishart ensemble.

\subsection{Related work}\label{A:sec-related}

\subsubsection*{Quadratic-form conditions}
Bai and Zhou~\cite{BaiZhou2008} derived the limiting spectral distribution of sample
covariance matrices with dependent coordinates under the assumption that
$n^{-1}\{\bx_i^\top\bA\bx_i-\Tr(\bSigma\bA)\}$ converges to zero in
mean square for every deterministic $\bA$ of bounded operator norm.
For i.i.d.\ isotropic observations, Yaskov~\cite{Yaskov2016} showed that
convergence of this quantity to zero in probability is necessary and
sufficient for the Marchenko--Pastur law to hold after every deterministic
orthogonal projection whose rank divided by the sample size converges to
a positive limit. Bounds on the variance of quadratic forms yield the
global Marchenko--Pastur law for isotropic log-concave observations
\cite{PajorPastur2009} and for certain block-independent and random
tensor models \cite{BrysonVershyninZhao2021}.
For independent observations with identity covariance and a limiting
aspect ratio in $(0,\infty)\setminus\{1\}$, Pillai and Yin~\cite[Theorem~3.6]{PillaiYin2014}
derived the local Marchenko--Pastur law and eigenvalue rigidity from
large-deviation bounds on linear and quadratic forms. At the edge,
Tracy--Widom limits beyond sample covariance matrices with independent
entries were proved for sample correlation matrices
\cite{BaoPanZhou2012,PillaiYin2012}, for Kendall's rank correlation
matrix \cite{Bao2019Kendall} and, under an additional unconditionality
assumption, for isotropic log-concave observations \cite{BaoXu2025}.
For comparison, taking $\bA=\bI_n$ in a Frobenius-scale bound of the form
$\lvert\bx_i^\top\bA\bx_i-\Tr(\bSigma\bA)\rvert\prec\|\bA\|_{\Frob}$
gives $\lvert\rho_i-1\rvert\prec N^{-1/2}$. Condition~\eqref{eq:intro-split}
allows $\lvert\rho_i-1\rvert\prec N^{-\alpha}$ for any fixed
$0<\alpha\le1/2$, and throughout this range we obtain the local laws
near the empirical right edge and the Tracy--Widom limit at that edge
(Theorems~\ref{thm:local} and~\ref{thm:tw}).

\subsubsection*{Random edges}
Centering at a random edge can separate the Tracy--Widom fluctuations
of the largest eigenvalue from the fluctuations of the edge itself.
For a Wigner matrix deformed by an independent diagonal matrix with
i.i.d.\ entries, Lee and Schnelli~\cite{LeeSchnelli2015Deformed} proved that the largest
eigenvalue has Tracy--Widom fluctuations about the edge determined by
the empirical distribution of the diagonal entries. With deterministic
centering, the Tracy--Widom limit persists for perturbation strengths
smaller than $N^{-1/6}$ by a power of $N$, while Gaussian fluctuations
dominate for strengths larger by a power of $N$. When the strength is a
fixed positive multiple of $N^{-1/6}$, the limit is the convolution of
Tracy--Widom and Gaussian laws. Johansson~\cite{Johansson2007} had obtained the
corresponding critical limit for the deformed Gaussian unitary ensemble.
In sparse random matrices, the extreme eigenvalues are rigid
with respect to explicit random measures built from the matrix entries
\cite{HuangLandonYau2020,HuangYau2022} or up to explicit random
corrections of the edge \cite{Lee2024Sparse}, and Huang and Yau~\cite{HuangYau2022}
proved that, up to an explicit random shift, the fluctuations of the
extreme eigenvalues are given by the Tracy--Widom law. In the present
setting the random equivalent $\bM_{\emp}$ plays the role of these
random edges and measures, with the norms of the observations in place
of the random diagonal and $\mathsf V_N$ in place of the variance of the
diagonal entries, and it is determined by the conditional second moments
of the observations given the length labels.

\subsubsection*{Fluctuating norms}
For sample covariance matrices, the concentration of the observation norms
influences both the global spectral law and the fluctuations of the
largest eigenvalue.
If the normalized squared norms of the observations do not concentrate,
the limiting spectral distribution of scale mixtures and elliptical
models is in general not the deformed Marchenko--Pastur law
\cite{ElKaroui2009,LiYao2018}, and the largest eigenvalue can have a
Gaussian or a Weibull limit depending on the aspect ratio, as
Kwak, Lee and Park~\cite{KwakLeePark2021} showed for a random diagonal population
covariance with independent entries, which after transposition is a
model of observations with identity covariance and independent random
weights. For elliptical observations, Wen et~al.~\cite{WenEtAl2022} proved a
Tracy--Widom limit for the largest eigenvalue at the deformed
Marchenko--Pastur edge under a weak fourth-moment condition on the
radius. They also obtained this limit when the centered, normalized
squared radius satisfies their bounded-support condition with
$q_N\le N^{-5/12+\zeta}$ for sufficiently small $\zeta>0$.
In this bounded-support setting, Corollary~\ref{thm:pop} and
Example~\ref{ex:elliptical} give the same limit about $\Lpop$ whenever
$q_N=o(N^{-1/3})$.
In spiked elliptical models with a finite fourth moment of the radius,
Xie, Yu and Zhou~\cite{XieYuZhou2026} obtained Gaussian limits for the sample eigenvalues
associated with divergent spikes and a Tracy--Widom limit for the
largest non-spiked sample eigenvalue.

\subsubsection*{Transitions}
An edge displacement relative to the chosen deterministic center can
change the limiting law once it reaches the $N^{-2/3}$ Tracy--Widom scale.
For sparse random matrices, the Tracy--Widom limit holds if a
deterministic shift of the edge is included
\cite{LeeSchnelli2018Sparse,HwangLeeSchnelli2019}, while the
fluctuations are Gaussian below a critical sparsity
\cite{HuangLandonYau2020,HeKnowles2021}. For sample covariance matrices
with heavy-tailed entries, Bao, Lee and Xu~\cite{BaoLeeXu2023} found a transition from
Tracy--Widom to Gaussian fluctuations of the smallest nonzero eigenvalue
as the tails become heavier. In our model, when the average variance of
the normalized squared norms satisfies $\mathsf V_N\asymp N^{-2\alpha}$,
the deterministic shift $\Lcut-\Lpop$ reaches the $N^{-2/3}$ scale at
$\mathsf V_N\asymp N^{-2/3}$ ($\alpha=1/3$), and the standard deviation
of the random shift about $\Lcut$ reaches the same scale at
$\mathsf V_N\asymp N^{-1/3}$ ($\alpha=1/6$).

\subsection{Organization and notation}\label{sec:organization}

In Section~\ref{sec:model}, we give the assumptions, define the three
edges and state our main results. Section~\ref{sec:proofstructure} contains the
conditional concentration of the quadratic forms and some preliminary
lemmas, and Section~\ref{ss:centerproof} studies the empirical edge.
The averaged local law, the anisotropic local law and the eigenvalue
rigidity are proved in Sections~\ref{sec:localproof},
\ref{sec:anisproof} and~\ref{sec:rigidityproof}, the Tracy--Widom
limit in Section~\ref{sec:comparison}, and the comparison of the edges
together with Corollaries~\ref{thm:cut} and~\ref{thm:pop} in
Section~\ref{sec:phaseproof}. Appendix~\ref{B:app-center} treats the
self-consistent equations and the stability of the empirical edge, and
Appendices~\ref{C:app-pathlaw}, \ref{C:app-regularity} and~\ref{C:app-desmooth}
give the local laws along Paths~I--III, the coupling to a real white
Wishart ensemble and the comparison of smoothed and exact eigenvalue
counts, respectively.

Throughout the paper, $C$ and $c$ denote positive constants that do
not depend on $N$ and may change from line to line, and for positive
quantities $a_N\asymp b_N$ means that $c\le a_N/b_N\le C$. We write
$\Tr$ for the unnormalized trace, $\|\cdot\|$ for the Euclidean norm of
a vector and the operator norm of a matrix, and $\|\cdot\|_{\Frob}$ for
the Frobenius norm, and the superscripts $\top$ and $*$ denote
transpose and conjugate transpose. We denote weak convergence by
$\Rightarrow$ and convergence in probability by
$\xrightarrow{\Prob}$.

\section{Model and main results}\label{sec:model}

\subsection{Assumptions}\label{sec:assumptions}

\begin{definition}\label{def:domination}
Let $U=(U_N(u))$ and $V=(V_N(u))$ be two families of random variables,
where $V$ is nonnegative and $u$ ranges over a possibly $N$-dependent
parameter set $\mathcal U_N$. We say that $U$ is stochastically
dominated by $V$, uniformly in $u$, and write $U\prec V$ or
$U=O_\prec(V)$, if for every $\epsilon>0$ and $D>0$,
\begin{equation}\label{eq:domination}
 \sup_{u\in\mathcal U_N}
 \Prob\bigl(|U_N(u)|>N^\epsilon V_N(u)\bigr)
 \le N^{-D}
\end{equation}
for all sufficiently large $N$. An event $\Omega_N$
holds with high probability if, for every $D>0$,
$\Prob(\Omega_N)\ge1-N^{-D}$ for all sufficiently large $N$. For
deterministic $U$ and $V$, the relation $U\prec V$ means that
$|U|\le N^\epsilon V$ for every $\epsilon>0$ and all sufficiently large
$N$.
\end{definition}

\begin{assumption}\label{ass:model}
\leavevmode
\begin{list}{}{\setlength{\leftmargin}{2.4em}\setlength{\labelwidth}{1.9em}%
\setlength{\labelsep}{0.5em}\setlength{\itemsep}{0pt}\setlength{\parsep}{0pt}%
\setlength{\topsep}{2pt}\setlength{\partopsep}{0pt}}
\item[(i)] The observations $\bx_1,\ldots,\bx_N\in\R^n$ are independent
and centered with common covariance $\bSigma\succeq0$.
\item[(ii)] There exist constants $c,C>0$ such that
\begin{equation}\label{eq:population-bounds}
 c\le n/N\le C,\qquad \|\bSigma\|\le C,\qquad
 cN\le\Tr\bSigma\le CN.
\end{equation}
\item[(iii)] For every fixed $p\ge1$ there exists a constant $C_p$ such
that $\max_i\E\|\bx_i\|^p\le N^{C_p}$.
\end{list}
\end{assumption}

\begin{assumption}\label{A:ass-qfc}
There exists a fixed $\alpha\in(0,1/2]$ such that the QFC condition
\eqref{eq:intro-split}, with $\rho_i$ as defined there, holds uniformly
in $1\le i\le N$ and in deterministic $\bA\in\C^{n\times n}$, and we
write $\nu_N=N^{-\alpha}$.
\end{assumption}

\begin{remark}\label{A:rem-qfc}
Since $|\Tr(\bSigma\bA)|\le C\sqrt N\|\bA\|_{\Frob}$, for $\alpha=1/2$
the QFC condition \eqref{eq:intro-split} is equivalent to
$|\bx_i^\top\bA\bx_i-\Tr(\bSigma\bA)|\prec\|\bA\|_{\Frob}$, which is the
condition of Fan et~al.~\cite{FanEtAl2026} and Ma and Misiakiewicz~\cite{MaMisiakiewicz2026}.
\end{remark}

Let $\sigma_1,\ldots,\sigma_n$ be the eigenvalues of $\bSigma$. The
function
\begin{equation}\label{eq:mpmap}
 f_0(v)=-\frac1v+\frac1N\sum_{a=1}^n\frac{\sigma_a}{1+\sigma_av},
 \qquad -\|\bSigma\|^{-1}<v<0,
\end{equation}
has a unique critical point $v_0$, and $\Lpop=f_0(v_0)$ is the right
edge of the deformed Marchenko--Pastur law.

\begin{assumption}\label{ass:edge}
There exists a constant $c>0$ such that $\min_a(1+\sigma_av_0)\ge c$
and $\Lpop$ is at distance at least $c$ from zero and from every other
edge of the support of the deformed Marchenko--Pastur law.
\end{assumption}

\begin{remark}\label{rem:assumptions}
Apart from the independence of the observations, the only condition on
their distribution is Assumption~\ref{A:ass-qfc}, and in particular no
independence between the coordinates of an observation is required.
Assumption~\ref{ass:model}(iii) is technical and allows us to pass from
the bounds in \eqref{eq:intro-split}, which hold with high probability,
to bounds on moments. Assumption~\ref{ass:edge} is the regularity
condition of Knowles and Yin~\cite{KnowlesYin2017} at the right edge of the deformed
Marchenko--Pastur law, and it involves only the population covariance
$\bSigma$, while the regularity of the empirical edge $\Lemp$ defined
below, which is random, is not assumed and is proved in Proposition~\ref{prop:empedge}.
\end{remark}

\subsection{The three edges}\label{A:sec-edges}

In contrast to $\Lpop$, which does not depend on the distribution of
$\rho_i$, the deterministic edge $\Lcut$ is obtained by taking the
expectation over $\rho_i$. Since $\rho_i$ and the direction
$\bx_i/\|\bx_i\|$ may be dependent, the expectation is taken jointly
over $\bx_i$, and we truncate $\rho_i$ by the indicator
$\chi_i=\one_{\{|\rho_i-1|\le N^{-\alpha/2}\}}$, which is equal to one
with high probability by \eqref{eq:intro-split}, and define
$\bM_{\cut}(z)$ for $z\in\C_+$ by
\begin{equation}\label{eq:cutcenter}
 \bM_{\cut}(z)^{-1}=-z\bI_n+\frac1N\sum_{i=1}^N\E\!\left[
       \frac{\bx_i\bx_i^\top\chi_i}
            {1+\rho_i s_{\cut}(z)}\right],
\end{equation}
where $s_{\cut}(z)=N^{-1}\Tr\{\bSigma\bM_{\cut}(z)\}$ and the solution
is chosen with $\Impart s_{\cut}(z)>0$. We let $\Lcut$ denote the right
edge of the measure with Stieltjes transform $N^{-1}\Tr\bM_{\cut}(z)$.

The empirical edge $\Lemp$ is defined by conditioning on the observed
values of $\rho_i$, which we first discretize. With $\varsigma=N^{-3}$, we
define the length label of $\bx_i$ by
\[
 \cE_i=\lfloor\rho_i/\varsigma\rfloor
 \quad\text{if } |\rho_i-1|\le N^{-\alpha/2},
 \qquad \cE_i=-1\quad\text{otherwise}.
\]
Since $\cE_i$ is a function of $\bx_i$ alone, the observations remain
independent conditionally on $\cE=\sigma(\cE_1,\ldots,\cE_N)$. We
define the conditional second moment
\begin{equation}\label{eq:conditionalprofile}
 \bC_i=\E(\bx_i\bx_i^\top\mid\cE_i),
\end{equation}
refer to $(\bC_i)_{i=1}^N$ as the profile, and decompose $\bC_i$ as
\[
 \bC_i=r_i\bSigma+\bD_i,\qquad
 r_i=\frac{\Tr\bC_i}{\Tr\bSigma},\qquad \Tr\bD_i=0.
\]
Here $r_i=\E(\rho_i\mid\cE_i)$ is the conditional mean of $\rho_i$, and
$\bD_i$ is the part of $\bC_i$ that is not proportional to $\bSigma$,
which vanishes when the direction $\bx_i/\|\bx_i\|$ is independent of
$\rho_i$.

Conditionally on $\cE$, the quadratic form $\bx_i^\top\bA\bx_i$
concentrates around $\Tr(\bC_i\bA)$ on the scale $\|\bA\|_{\Frob}$
(Proposition~\ref{prop:environment}). We therefore use the full
conditional second moment of each observation in the following equation.

\begin{definition}\label{def:profile-edge}
Given positive semidefinite $n\times n$ matrices $\bC_1,\ldots,\bC_N$,
let $\bM_{\emp}$ be the solution on $\C_+$ of
\begin{equation}\label{eq:empcenter}
 \bM_{\emp}(z)^{-1}
 =-z\bI_n+\frac1N\sum_{i=1}^N
       \frac{\bC_i}{1+N^{-1}\Tr\{\bC_i\bM_{\emp}(z)\}}
\end{equation}
for which $z\mapsto\bu^*\bM_{\emp}(z)\bu$ is the Stieltjes transform
of a probability measure on $[0,\infty)$ for every unit vector
$\bu\in\C^n$. The associated measure $\mu_{\emp}$
has mass $n/N$, and its Stieltjes transform and right edge are given by
\[
 m_{\emp}(z)=\frac1N\Tr\bM_{\emp}(z)
   =\int_{[0,\infty)}\frac{\mu_{\emp}(\dd x)}{x-z},
 \qquad \Lemp=\sup\supp\mu_{\emp}.
\]
\end{definition}

Equation~\eqref{eq:empcenter} is the matrix form of the system in
Wagner et~al.~\cite[Theorem~1]{WagnerEtAl2012}. Proposition~\ref{ss:center} establishes
existence and uniqueness in the stated class. Taking $\bC_i=\bSigma$
for every $i$ gives the deformed Marchenko--Pastur equation
$\bM_0(z)^{-1}=-z\bI_n+\bSigma/(1+N^{-1}\Tr\{\bSigma\bM_0(z)\})$
and its edge $\Lpop$, while $\Lcut$ is determined by the joint
expectation in \eqref{eq:cutcenter}.

For the conditional second moments in \eqref{eq:conditionalprofile},
$\Lemp$ is the empirical right edge. It incorporates the dependence
of the direction on the length through $\bD_i$ and changes by at most
$O_\prec(N^{-1})$ under the changes of partition in Remark~\ref{rem:partition}.
The following proposition establishes its regularity and specifies
the scaling factor $\gamma_{\emp}$. We use the same normalization for
$\gamma_{\cut}$ and $\gamma_0$ at $\Lcut$ and $\Lpop$.

\begin{proposition}\label{prop:empedge}
Under Assumptions~\ref{ass:model}, \ref{A:ass-qfc} and~\ref{ass:edge},
there exist
constants $c,C>0$ such that, with high probability, $\mu_{\emp}$ has a
density near $\Lemp$ of the form
\begin{equation}\label{eq:airyscale}
 \mu_{\emp}(\dd E)
 =\frac{\gamma_{\emp}^{3/2}}{\pi}\sqrt{\Lemp-E}\,
   \{1+O(\Lemp-E)\}\,\dd E,\qquad E\uparrow\Lemp,
\end{equation}
with $c\le\gamma_{\emp}\le C$ and a remainder that is uniform in $N$.
\end{proposition}

\subsection{Local laws and rigidity}\label{sec:locallaws}

Our first main result compares the resolvent
$\bR(z)=(\bK-z\bI_n)^{-1}$ with $\bM_{\emp}(z)$ near $\Lemp$.
For constants $r,\eta_0>0$ and a fixed $\epsilon_0>0$, we define the
spectral domain
\[
 \mathcal D_{\emp}(\epsilon_0)
 =\{z=E+\ii\eta: |E-\Lemp|\le r,
              \ N^{-1+\epsilon_0}\le\eta\le\eta_0\}
\]
and the control parameter
\[
 \Psi(z)=\sqrt{\frac{\Impart m_{\emp}(z)}{N\eta}}
                 +\frac1{N\eta},
\]
and we let $\lambda_1\ge\cdots\ge\lambda_n$ be the eigenvalues of
$\bK$.

\begin{theorem}\label{thm:local}
Suppose that Assumptions~\ref{ass:model}, \ref{A:ass-qfc}
and~\ref{ass:edge} hold. Then
there exist constants $r,\eta_0>0$ such that, for every fixed
$\epsilon_0>0$, the following estimates hold uniformly in
$z\in\mathcal D_{\emp}(\epsilon_0)$ and in $\cE$-measurable unit
vectors $\bu,\bv$ and matrices $\bB$ with $\|\bB\|\le C$.
\begin{enumerate}
\item[(i)] (Averaged local law)
\begin{equation}\label{eq:averagedlaw}
 \left|\frac1N\Tr\{\bB(\bR(z)-\bM_{\emp}(z))\}\right|
       \prec\frac1{N\eta}.
\end{equation}
For $E>\Lemp$, we also have
\begin{equation*}\tag{\theequation$'$}\label{eq:averagedlaw-exterior}
 \left|\frac1N\Tr\{\bB(\bR(z)-\bM_{\emp}(z))\}\right|
 \prec\frac1{N(E-\Lemp)}+\frac1{(N\eta)^2\sqrt{E-\Lemp}}.
\end{equation*}
\item[(ii)] (Anisotropic local law)
\begin{equation}\label{eq:anisotropiclaw}
 |\bu^*(\bR(z)-\bM_{\emp}(z))\bv|\prec\Psi(z).
\end{equation}
\end{enumerate}
\end{theorem}

Since deterministic vectors and matrices are $\cE$-measurable,
Theorem~\ref{thm:local} holds in particular for deterministic $\bu$,
$\bv$ and $\bB$. The right-hand sides of \eqref{eq:averagedlaw} and
\eqref{eq:anisotropiclaw} are those of the local laws for $\alpha=1/2$
and do not depend on $\alpha$, since the fluctuations of
$\rho_1,\ldots,\rho_N$ enter only through $\bM_{\emp}$. The eigenvalues
near the edge are compared with the classical locations $q_k$ of
$\mu_{\emp}$, which are defined by
\[
 N\mu_{\emp}([q_k,\infty))=k-\tfrac12 .
\]

\begin{lemma}\label{lem:rigidity}
Suppose that Assumptions~\ref{ass:model}, \ref{A:ass-qfc}
and~\ref{ass:edge} hold. Then
there exists a constant $c_*>0$ such that
\begin{equation}\label{eq:rigidity}
 |\lambda_k-q_k|\prec k^{-1/3}N^{-2/3}
\end{equation}
uniformly in $1\le k\le c_*N$.
\end{lemma}

The proofs of Theorem~\ref{thm:local} and Lemma~\ref{lem:rigidity} are
given in Sections~\ref{sec:localproof}--\ref{sec:rigidityproof}.

\subsection{Tracy--Widom limit at the empirical edge}\label{A:sec-tw}

Our second main result is the Tracy--Widom limit of the largest
eigenvalues about $\Lemp$, which holds for every $\alpha\in(0,1/2]$.

\begin{theorem}\label{thm:tw}
Suppose that Assumptions~\ref{ass:model}, \ref{A:ass-qfc}
and~\ref{ass:edge} hold. Then,
for every fixed $s\in\R$,
\begin{equation}\label{eq:conditionaltw}
 \Prob\left\{\gamma_{\emp}N^{2/3}
             (\lambda_1-\Lemp)\le s\mid\cE\right\}
       \xrightarrow{\Prob}F_1(s),
\end{equation}
where $F_1$ is the distribution function of $\TW_1$. More generally, for every fixed $k\ge1$, the conditional joint
distribution of $(\gamma_{\emp}N^{2/3}(\lambda_j-\Lemp))_{j=1}^k$ given
$\cE$ converges weakly in probability to the limiting joint distribution
of $(N^{2/3}(\mu_j-2))_{j=1}^k$, where $\mu_1\ge\cdots\ge\mu_N$ are the
eigenvalues of an $N\times N$ GOE matrix with off-diagonal variance
$1/N$, and the same limits hold
unconditionally.
\end{theorem}

Theorem~\ref{thm:tw} is proved in Section~\ref{sec:comparison}.

\subsection{Comparison of the edges and phase transitions}\label{sec:phase}

The limit \eqref{eq:conditionaltw} remains valid with $\Lemp$ replaced
by a deterministic edge whenever the two edges differ by
$o_{\Prob}(N^{-2/3})$. The differences between the three edges are
governed by the average variance and the sample mean of
$\rho_1,\ldots,\rho_N$,
\[
 \mathsf V_N=\frac1N\sum_{i=1}^N\E(\rho_i-1)^2,\qquad
 \bar\rho=\frac1N\sum_{i=1}^N\rho_i.
\]

\begin{proposition}\label{prop:edgecomparison}
Under Assumptions~\ref{ass:model}, \ref{A:ass-qfc} and~\ref{ass:edge},
\begin{equation}\label{eq:phase-det}
 \Lcut-\Lpop=\varkappa_N\mathsf V_N
   +O_\prec\!\left(\nu_N\mathsf V_N
   +\left(\frac{\mathsf V_N}N\right)^{1/2}+\frac1N\right),
\end{equation}
\begin{equation}\label{eq:phase-rand}
 \Lemp-\Lcut=\Lpop(\bar\rho-1)+\beta_N
   +O_\prec\!\left(\nu_N\left(\frac{\mathsf V_N}N\right)^{1/2}
   +\frac1N\right),
\end{equation}
where $v_0$ is the critical point of $f_0$ in \eqref{eq:mpmap},
$\varkappa_N=-\Lpop(1+\Lpop v_0)$, and
\begin{equation}\label{eq:beta}
 \beta_N=\frac1{N^2}\sum_{i=1}^N
   \E\left[\frac{\rho_i\chi_i\Tr\{(\bx_i\bx_i^\top-\rho_i\bSigma)
                          (\bI_n+v_0\bSigma)^{-1}\}}
        {\{1-(\rho_i-1)\varkappa_N/\Lpop\}^2}\right].
\end{equation}
There is a constant
$c>0$ such that $c\le\varkappa_N\le c^{-1}$, and
$|\beta_N|\prec(\mathsf V_N/N)^{1/2}$ with $\beta_N=0$ when
$\E(\bx_i\bx_i^\top\mid\rho_i)=\rho_i\bSigma$ for every $i$. In particular,
\begin{equation}\label{eq:centershift}
 |\Lcut-\Lpop|\prec\nu_N^2+\frac{\nu_N}{\sqrt N},\qquad
 |\Lemp-\Lcut|\prec\frac{\nu_N}{\sqrt N},
\end{equation}
and the scaling factors satisfy $\gamma_{\cut}/\gamma_0\to1$ and
$\gamma_{\emp}/\gamma_0\xrightarrow{\Prob}1$.
\end{proposition}

\begin{remark}\label{rem:edgecomparison}
The deterministic term $\beta_N$ in \eqref{eq:phase-rand} can be of the
same order as the random fluctuation $\Lpop(\bar\rho-1)$. It therefore
contributes to the mean of the Gaussian component in
Corollary~\ref{thm:cut}(ii) and is included in the centering
$\Lcut+\beta_N$ in Corollary~\ref{thm:cut}(iii).
\end{remark}

Combining Proposition~\ref{prop:edgecomparison} with
Theorem~\ref{thm:tw} gives the limits under the two deterministic
centerings.

\begin{corollary}\label{thm:cut}
Suppose that Assumptions~\ref{ass:model}, \ref{A:ass-qfc}
and~\ref{ass:edge} hold.
\begin{enumerate}
\item[(i)] If $N^{1/3}\mathsf V_N\to0$ and $N^{2/3}\beta_N\to0$, then
Theorem~\ref{thm:tw} holds with $(\Lemp,\gamma_{\emp})$ replaced by
$(\Lcut,\gamma_{\cut})$, and in particular
$\gamma_{\cut}N^{2/3}(\lambda_1-\Lcut)\Rightarrow\TW_1$.
\item[(ii)] If $\gamma_0^2\Lpop^2N^{1/3}\mathsf V_N\to\mathfrak s^2\in(0,\infty)$
and $\gamma_0N^{2/3}\beta_N\to\mathfrak b$, then
$\gamma_{\cut}N^{2/3}(\lambda_1-\Lcut)\Rightarrow W+Y$, where
$W\sim\TW_1$ and $Y\sim\mathcal N(\mathfrak b,\mathfrak s^2)$ are
independent.
\item[(iii)] If $N^{1/3}\mathsf V_N\to\infty$, then
\[
 \frac{\lambda_1-\Lcut-\beta_N}{\Lpop(\mathsf V_N/N)^{1/2}}
 \Rightarrow\mathcal N(0,1).
\]
\end{enumerate}
\end{corollary}

\begin{corollary}\label{thm:pop}
Suppose that Assumptions~\ref{ass:model}, \ref{A:ass-qfc}
and~\ref{ass:edge} hold.
\begin{enumerate}
\item[(i)] If $N^{2/3}\mathsf V_N\to0$, then
Theorem~\ref{thm:tw} holds with $(\Lemp,\gamma_{\emp})$ replaced by
$(\Lpop,\gamma_0)$, and in particular
$\gamma_0N^{2/3}(\lambda_1-\Lpop)\Rightarrow\TW_1$.
\item[(ii)] If $\gamma_0\varkappa_NN^{2/3}\mathsf V_N\to\mathfrak c\in(0,\infty)$,
then $\gamma_0N^{2/3}(\lambda_1-\Lpop)\Rightarrow\TW_1+\mathfrak c$.
\item[(iii)] If $N^{2/3}\mathsf V_N\to\infty$, then
$N^{2/3}(\lambda_1-\Lpop)\xrightarrow{\Prob}+\infty$.
\end{enumerate}
\end{corollary}

Theorem~\ref{thm:tw} and Corollaries~\ref{thm:cut} and~\ref{thm:pop}
give the limit under each of the three centerings. The assumptions on
$\beta_N$ in Corollary~\ref{thm:cut}(i) and (ii) hold, with $\mathfrak b=0$, when
$\E(\bx_i\bx_i^\top\mid\rho_i)=\rho_i\bSigma$ for every $i$, and the assumption in (i) also
holds when $\mathsf V_N\le N^{-1/3-c}$ for some fixed $c>0$. By the
second bound in \eqref{eq:intro-split} and
Assumption~\ref{ass:model}(iii), we have
$\mathsf V_N\prec\nu_N^2$. When this bound is
attained, that is, $\mathsf V_N\asymp\nu_N^2$, the transitions in
Corollaries~\ref{thm:pop} and~\ref{thm:cut} occur at $\alpha=1/3$ and
$\alpha=1/6$, respectively, and the Tracy--Widom limits about $\Lpop$
and $\Lcut$ hold if and only if $\alpha>1/3$ and $\alpha>1/6$, since
for $\alpha>1/6$ the condition on $\beta_N$ in Corollary~\ref{thm:cut}(i)
follows from the bound on $\beta_N$ in
Proposition~\ref{prop:edgecomparison}, while at $\alpha=1/3$ the
deterministic shift and at $\alpha=1/6$ the standard deviation of the
random shift are of order exactly $N^{-2/3}$.

\begin{corollary}\label{cor:ratio}
Suppose that Assumptions~\ref{ass:model}, \ref{A:ass-qfc}
and~\ref{ass:edge} hold and
that $\alpha>1/12$. Then
\[
 \gamma_{\cut}N^{2/3}\left(\frac{\lambda_1}{\bar\rho}-\Lcut-\beta_N\right)
 \Rightarrow\TW_1 .
\]
\end{corollary}

Since $\bar\rho=\Tr\bK/\Tr\bSigma$, Corollary~\ref{cor:ratio} shows
that the Gaussian fluctuations in Corollary~\ref{thm:cut} are those of
$\Tr\bK$ and that the transition at $\alpha=1/6$ does not occur for
the ratio of $\lambda_1$ to $\Tr\bK$, while the transition at
$\alpha=1/3$ is not affected by this normalization.

Proposition~\ref{prop:edgecomparison} and Corollaries~\ref{thm:cut},
\ref{thm:pop} and~\ref{cor:ratio} are proved in Section~\ref{sec:phaseproof}.

\subsection{Examples}\label{sec:examples}

For $\alpha=1/2$, a detailed list of examples is given in
Ma and Misiakiewicz~\cite[Section~2.5]{MaMisiakiewicz2026} and is not repeated here, and
the following examples allow $\alpha<1/2$, in which case the
distribution of $\rho_i$ depends on $N$.

\begin{example}\label{ex:elliptical}
Let $\bx_i=\xi_i\bSigma^{1/2}\bu_i$, where $\bu_i$ is uniformly
distributed on the unit sphere of $\R^n$ and $\xi_i\ge0$ is independent
of $\bu_i$ with $\E\xi_i^2=n$ and $\E\xi_i^p\le N^{C_p}$. Then
Assumptions~\ref{ass:model} and~\ref{A:ass-qfc} hold whenever
$|\xi_i^2/n-1|\prec N^{-\alpha}$, which is the case with $\alpha=1/2$
for the normal, Pearson type II and Kotz-type distributions of
Hu et~al.~\cite{HuLiLiuZhou2019}, and with $\alpha<1/2$ under Condition~2.8 of
Wen et~al.~\cite{WenEtAl2022} and for the multivariate $t$ distribution with
$d_N\asymp N^{2\alpha}$ degrees of freedom, for which
$\xi_i^2=(d_N-2)\chi_n^2/\chi_{d_N}^2$ with independent chi-square
variables and $\mathsf V_N\asymp N^{-2\alpha}$, so that the transitions
at $\alpha=1/3$ and $\alpha=1/6$ correspond to $d_N\asymp N^{2/3}$
and $d_N\asymp N^{1/3}$.
In this example $\rho_i$ and the direction $\bx_i/\|\bx_i\|$ are in
general dependent, but since $\xi_i$ is independent of $\bu_i$ and
the trace in \eqref{eq:beta} is $\xi_i^2$ times a centered
quadratic form in $\bu_i$, whose covariance with
$\bu_i^\top\bSigma\bu_i$ is of order $N^{-1}$, we have
$\beta_N=O(N^{-1})$, so that the conditions on $\beta_N$ in
Corollary~\ref{thm:cut}(i) and (ii) hold with $\mathfrak b=0$, and
$\beta_N$ is negligible in Corollaries~\ref{thm:cut}(iii)
and~\ref{cor:ratio}.
\end{example}

\begin{example}\label{ex:latent}
Let $\bSigma=\bI_n$ and let the entries of $\bx_i$ be i.i.d.\
conditionally on a latent variable $\vartheta_i$, with conditional mean
zero, conditional variance $\sigma^2(\vartheta_i)$ and uniformly bounded
conditional moments, as in Fan et~al.~\cite[Example~2.16]{FanEtAl2026}. Then
Assumptions~\ref{ass:model} and~\ref{A:ass-qfc} hold whenever
$\E\sigma^2(\vartheta_i)=1$ and
$|\sigma^2(\vartheta_i)-1|\prec N^{-\alpha}$. For the two-point Gaussian
mixture $\bx_i\sim\mathcal N(0,(1+\delta_N\iota_i)\bI_n)$ of
Fan et~al.~\cite[(2.19)]{FanEtAl2026} with symmetric signs $\iota_i$, $\delta_N=N^{-\alpha}$ and $n=N$, we have
$\Lpop=\varkappa_N=4$, $\gamma_0=2^{-4/3}$ and $\beta_N=0$, and the limits at $\Lpop$ for $\alpha=1/3$ and at $\Lcut$ for
$\alpha=1/6$ are $\TW_1+2^{2/3}$ and the convolution of $\TW_1$ and
$\mathcal N(0,2^{4/3})$, respectively.
\end{example}

\begin{example}\label{ex:covmixture}
Let $\bx_i\sim\mathcal N(0,\bSigma_k)$ with probability $\pi_k$ for
$k=1,\ldots,K$, where $K$ is fixed and $\bSigma=\sum_k\pi_k\bSigma_k$,
which is a mixture model of the form studied by
Benaych-Georges and Couillet~\cite{BenaychGeorgesCouillet2016} and Wagner et~al.~\cite{WagnerEtAl2012}. With $t_k=\Tr\bSigma_k/\Tr\bSigma$,
Assumptions~\ref{ass:model} and~\ref{A:ass-qfc} hold whenever $\|\bSigma_k\|\le C$,
$|t_k-1|\le N^{-\alpha}$ and $\|\bSigma_k-t_k\bSigma\|_{\Frob}\le C$
for every $k$, so that the class covariances agree with $\bSigma$ up
to the scalars $t_k$ and perturbations of bounded Frobenius norm, and
the two-point mixture of Fan et~al.~\cite{FanEtAl2026} is the
case $\bSigma_k=(1\pm\delta_N)\bI_n$. In this example the matrices
$\bD_i$ do not vanish in general.
\end{example}

\section{Conditional concentration and preliminaries}\label{sec:proofstructure}

Throughout the rest of the paper,
Assumptions~\ref{ass:model}, \ref{A:ass-qfc} and~\ref{ass:edge} hold.
In this section
we prove that, conditionally on $\cE$, the quadratic forms of the
$i$th observation concentrate around $\Tr(\bC_i\bA)$ on the scale
$\|\bA\|_{\Frob}$ and that $\bC_i$ is close to $\bSigma$, and we
collect the moment bounds and the resolvent identities that are used
in the following sections.

\subsection{Conditional concentration}\label{ss:condmoments}

We denote by $\E_{\cE}[\cdot]=\E[\cdot\mid\cE]$ the conditional
expectation given $\cE$, by $\E_i[\cdot]=\E[\cdot\mid\cE,(\bx_j)_{j\ne i}]$ the
conditional expectation given $\cE$ and the observations other than
$\bx_i$, and by $\overline{\bC}=N^{-1}\sum_i\bC_i$ the average of the
profile.

\begin{proposition}\label{prop:environment}
Under Assumptions~\ref{ass:model} and~\ref{A:ass-qfc}, we have
\begin{equation}\label{eq:envbounds}
 \max_i|r_i-1|\prec\nu_N,\qquad
 \max_i\|\bD_i\|_{\Frob}\prec1,
\end{equation}
and, for every fixed $p\ge1$,
\begin{equation}\label{eq:conditionalqfc}
 \E\left(\left|\bx_i^\top\bA\bx_i-\Tr(\bC_i\bA)\right|^p
       \mid\cE\right)
 \prec\|\bA\|_{\Frob}^p
\end{equation}
simultaneously for all $1\le i\le N$ and all deterministic
$\bA\in\C^{n\times n}$.
\end{proposition}

\begin{proof}[Proof of Proposition~\ref{prop:environment}]
By \eqref{eq:intro-split} and the moment bound of
Assumption~\ref{ass:model}(iii), for every fixed $p>0$,
uniformly in $i$ and in deterministic $\bA$,
\begin{equation}\label{ss:radialmom}
 \E|\rho_i-1|^p\prec\nu_N^p,\qquad
 \E|\bx_i^\top\bA\bx_i-\rho_i\Tr(\bSigma\bA)|^p\prec\|\bA\|_{\Frob}^p.
\end{equation}
Since $\cE_i$ takes $O(N^3)$ values, conditional Jensen's inequality and
\eqref{ss:radialmom} give, for every fixed $p\ge1$ and every fixed integer $q\ge1$,
\[
 \begin{aligned}
 &\E\!\left[\left(\sup_{\|\bA\|_{\Frob}=1}
     \E\!\left(|\bx_i^\top\bA\bx_i-\rho_i\Tr(\bSigma\bA)|^p
               \,\middle|\,\cE_i\right)\right)^q\right]\\
 &\quad\le\sum_j\sup_{\|\bA\|_{\Frob}=1}
     \E\!\left[\one_{\{\cE_i=j\}}
       |\bx_i^\top\bA\bx_i-\rho_i\Tr(\bSigma\bA)|^{pq}\right]\prec N^3 .
 \end{aligned}
\]
Taking $q$th roots and using H\"older's inequality with $q$ arbitrarily
large yields, uniformly in $i$,
\begin{equation}\label{eq:label-moments}
 \E\!\left[\sup_{\|\bA\|_{\Frob}=1}
   \E\!\left(|\bx_i^\top\bA\bx_i-\rho_i\Tr(\bSigma\bA)|^p
             \,\middle|\,\cE_i\right)\right]\prec1 .
\end{equation}

Since $r_i=\E(\rho_i\mid\cE_i)$, we have
\[
 \bD_i=\bC_i-r_i\bSigma
 =\E\!\left(\bx_i\bx_i^\top-\rho_i\bSigma\mid\cE_i\right).
\]
Frobenius duality and conditional Jensen's inequality, together with
\eqref{eq:label-moments} and \eqref{ss:radialmom}, give
\begin{equation}\label{ss:envmoments}
 \E\|\bD_i\|_{\Frob}^p\prec1,\qquad
 \E|r_i-1|^p\le\E|\rho_i-1|^p\prec\nu_N^p .
\end{equation}
Markov's inequality and a union bound over $i$ yield \eqref{eq:envbounds}.

On $\{|\rho_i-1|\le N^{-\alpha/2}\}$ we have
$|\rho_i-r_i|=|\rho_i-\E(\rho_i\mid\cE_i)|\le N^{-3}$, so we obtain
\[
 \begin{aligned}
 &\E\!\left(|\bx_i^\top\bA\bx_i-\Tr(\bC_i\bA)|^p\,\middle|\,\cE\right)\\
 &\quad\le C_p\E\!\left(|\bx_i^\top\bA\bx_i-\rho_i\Tr(\bSigma\bA)|^p
                   \,\middle|\,\cE_i\right)
           +C_p N^{-5p/2}\|\bA\|_{\Frob}^p .
 \end{aligned}
\]
Markov's inequality applied to the $q$th moment above and a union bound
over $i$ give \eqref{eq:conditionalqfc}.
\end{proof}

We will repeatedly use the following bounds on conditional moments and
operator norms.

\begin{lemma}\label{ss:moments}
Under Assumptions~\ref{ass:model} and~\ref{A:ass-qfc}, the following hold.
\begin{enumerate}
\item[(i)] (Conditional moments) For every fixed $p\ge1$, simultaneously
for all $i\ne j$, $\bA\in\C^{n\times n}$ and $\bu\in\C^n$,
\begin{align}
 \E_i|\bu^*\bx_i|^{2p}&\prec\|\bu\|^{2p},
 \label{ss:linear}\\
 \E_i\|\bA\bx_i\|^{2p}+\E_i\E_j|\bx_i^\top\bA\bx_j|^{2p}
 &\prec\|\bA\|_{\Frob}^{2p}.
 \label{ss:normmoments}
\end{align}
In each bound the test vector or matrix may depend on $\cE$ and on the
observations held fixed in the corresponding conditional expectation.
\item[(ii)] (Operator norms) With high probability,
\[
 \|\overline{\bC}\|\le C,\qquad \|\bK\|\le C+(\log N)^2,
\]
and hence $\|\bK\|\prec1$.
\end{enumerate}
\end{lemma}

\begin{proof}
Since $\|\bC_i\|\le r_i\|\bSigma\|+\|\bD_i\|_{\Frob}\prec1$ by
\eqref{eq:envbounds}, the bound \eqref{eq:conditionalqfc} with
$\bA=\bu\bu^*$ gives \eqref{ss:linear}, and \eqref{eq:conditionalqfc} with
$\bA^*\bA$ in place of $\bA$ and
$\|\bA^*\bA\|_{\Frob}\le\|\bA\|_{\Frob}^2$ gives the bound on
$\E_i\|\bA\bx_i\|^{2p}$ in \eqref{ss:normmoments}. Applying
\eqref{ss:linear} to the vector $\bA\bx_j$ and then this bound to
$\bx_j$ gives the bound on $\E_i\E_j|\bx_i^\top\bA\bx_j|^{2p}$.

Since the $\bD_i$ are independent and centered, Rosenthal's inequality
\cite[Corollary~2]{Pinelis2014Rosenthal} and \eqref{ss:envmoments} give,
for every fixed $p\ge1$,
\begin{equation}\label{ss:hilbertsum}
 \E\left\|\frac1N\sum_i\bD_i\right\|_{\Frob}^{2p}
 \le C_pN^{-p}\max_i\E\|\bD_i\|_{\Frob}^{2p}
 \prec N^{-p}.
\end{equation}
Together with \eqref{eq:envbounds}, this yields
\[
 \|\overline{\bC}-\bSigma\|
 \le\max_i|r_i-1|\,\|\bSigma\|
       +\left\|\frac1N\sum_i\bD_i\right\|_{\Frob}
 \prec\nu_N+N^{-1/2}
\]
and hence $\|\overline{\bC}\|\le C$ with high probability.

For fixed $\epsilon>0$ and any finite set of fixed moment orders, let
$\cE^\ast\in\cE$ be the event on which all $\cE_i\ne-1$,
$\|\overline{\bC}\|\le C$, $\|N^{-1}\sum_i\bD_i\|_{\Frob}\le N^{-1/2+\epsilon}$,
and the bounds in \eqref{eq:envbounds},
\eqref{eq:conditionalqfc} and \eqref{ss:linear}--\eqref{ss:normmoments}
hold simultaneously with a factor $N^\epsilon$ on their right-hand sides.
By \eqref{eq:intro-split}, \eqref{ss:hilbertsum}, Proposition~\ref{prop:environment} and part (i),
this event has high probability. On $\cE^\ast$,
$\max_i\|\bx_i\|^2\le(1+N^{-\alpha/2})\Tr\bSigma\le CN$ conditionally
almost surely, and hence $\max_i\Tr\bC_i\le CN$. Applying the matrix
Bernstein inequality \cite[Theorem~6.1]{Tropp2012} conditionally on $\cE$
gives
\[
 \Prob\!\left(\|\bK-\overline{\bC}\|>(\log N)^2\,\middle|\,\cE\right)
 \le 2n\exp\{-c(\log N)^2\},
\]
which proves (ii).
\end{proof}

In the proofs of the local laws and rigidity
(Sections~\ref{sec:localproof}--\ref{sec:rigidityproof}), we work on
$\cE^\ast$ under the conditional law given $\cE$.

\subsection{Preliminary lemmas}\label{ss:prelim}

We record three deterministic lemmas, on Stieltjes transforms, on the
resolvent of $\bK$ after the removal of observations and on the
critical points of analytic functions of two variables.

\begin{lemma}\label{ss:herglotz}
Let $f$ be analytic on $\C_+$ with $\Impart f\ge0$. Then, for $E\in\R$
and $0<\eta\le\eta'$,
\[
 \Impart f(E+\ii\eta)\le\frac{\eta'}{\eta}\Impart f(E+\ii\eta'),\qquad
 |f(E+\ii\eta)-f(E+\ii\eta')|
     \le\frac{\eta'-\eta}{\eta}\Impart f(E+\ii\eta').
\]
\end{lemma}

\begin{proof}
By the Schwarz--Pick lemma, $|f'(z)|\le\Impart f(z)/\eta$ for
$z=E+\ii\eta$, so that
$\partial_\eta\{\eta\Impart f(E+\ii\eta)\}\ge0$, which gives the first
bound. The Schwarz--Pick bound and the first bound give
$|f'(E+\ii s)|\le\eta'\Impart f(E+\ii\eta')/s^2$ for
$\eta\le s\le\eta'$, and integrating over $s$ gives the second bound.
\end{proof}

\begin{definition}\label{def:column-deletion}
For $\mathcal T\subseteq\{1,\ldots,N\}$ and $z\in\C_+$, set
\[
 \begin{aligned}
 \bK^{(\mathcal T)}&=\frac1N\sum_{j\notin\mathcal T}\bx_j\bx_j^\top,
 &\bR^{(\mathcal T)}&=(\bK^{(\mathcal T)}-z\bI_n)^{-1},\\
 s_R^{(\mathcal T)}&=\frac1N\Tr(\bSigma\bR^{(\mathcal T)}),
 &m_R^{(\mathcal T)}&=\frac1N\Tr\bR^{(\mathcal T)}.
 \end{aligned}
\]
For $i\notin\mathcal T$, write $\mathcal Ti=\mathcal T\cup\{i\}$ and set
$\varpi_i^{(\mathcal T)}=N^{-1}\bx_i^\top\bR^{(\mathcal Ti)}\bx_i$.
We omit the superscript for $\mathcal T=\varnothing$ and write $(i)$
for $(\{i\})$, so that $\varpi_i=N^{-1}\bx_i^\top\bR^{(i)}\bx_i$.
\end{definition}

\begin{lemma}\label{ss:resolventidentities}
For $z=E+\ii\eta\in\C_+$ and $\mathcal T\subseteq\{1,\ldots,N\}$,
we have, for every $i\notin\mathcal T$,
\[
 \bR^{(\mathcal T)}-\bR^{(\mathcal T i)}
 =-\frac{\bR^{(\mathcal T i)}\bx_i\bx_i^\top\bR^{(\mathcal T i)}}{N(1+\varpi_i^{(\mathcal T)})},
\]
\[
 \|\bR^{(\mathcal T)}\|_{\Frob}^2=\frac{\Impart\Tr\bR^{(\mathcal T)}}{\eta},
 \qquad
 \|\bR^{(\mathcal T)}-\bR^{(\mathcal T i)}\|_1
       =\frac{\Impart \varpi_i^{(\mathcal T)}}{\eta|1+\varpi_i^{(\mathcal T)}|},
\]
where $\|\cdot\|_1$ is the trace norm. Moreover,
\[
 \|\bR^{(\mathcal T)}\|\le\frac1\eta,\qquad
 |1+\varpi_i^{(\mathcal T)}|^{-1}\le\frac{|z|}\eta,\qquad
 |\Tr\{\bB(\bR-\bR^{(\mathcal T)})\}|\le\frac{2|\mathcal T|\,\|\bB\|}{\eta}
\]
for every $\bB\in\C^{n\times n}$.
\end{lemma}

\begin{proof}
The first identity is the Sherman--Morrison formula, and the second is
the Ward identity, which follows from
$(\bR^{(\mathcal T)})^*\bR^{(\mathcal T)}=\eta^{-1}\Impart\bR^{(\mathcal T)}$.
Since the right-hand side of the first identity has rank one and
$\|\bR^{(\mathcal T i)}\bx_i\|^2=N\eta^{-1}\Impart\varpi_i^{(\mathcal T)}$,
we obtain the third identity. The bound on $\|\bR^{(\mathcal T)}\|$
follows from the spectral theorem, and the bound on
$|1+\varpi_i^{(\mathcal T)}|^{-1}$ follows from
$\Impart\{z(1+\varpi_i^{(\mathcal T)})\}\ge\eta$, which holds since
$\bK^{(\mathcal T i)}\succeq0$. The last bound holds since
$\bR-\bR^{(\mathcal T)}$ has rank at most $|\mathcal T|$ and operator
norm at most $2/\eta$.
\end{proof}

We say that $(s,z)$ is a critical point of an analytic function of
$(s,z)\in\C^2$ if the function and its derivative in $s$ vanish at
$(s,z)$, and for an analytic function $\Delta$ on a bidisk, we denote
by $\|\Delta\|_{C^2}$ the supremum over the bidisk of the absolute
values of its derivatives up to order two.

\begin{lemma}\label{lem:fold}
Let $f(s,z)$ be analytic and bounded on a fixed bidisk centered at
a critical point $x_b=(s_b,L_b)$ of $f$, and suppose that
$-\partial_z f(x_b)\ge c$ and $\partial_s^2 f(x_b)\ge c$ for a
constant $c>0$. If $\Delta$ is analytic on this bidisk with
$\|\Delta\|_{C^2}\le\varepsilon$ and $\varepsilon$ is sufficiently
small, then $f+\Delta$ has a unique critical point
$(s_1,L_1)$ in a fixed neighborhood of $x_b$, and
\[
 |s_1-s_b|+|L_1-L_b|=O(\varepsilon),\qquad
 L_1-L_b=-\frac{\Delta(x_b)}{\partial_z f(x_b)}+O(\varepsilon^2).
\]
\end{lemma}

\begin{proof}
For $F=(f,\partial_s f)^\top$, we have
$\det DF(x_b)=-\partial_z f(x_b)\,\partial_s^2 f(x_b)$, whose absolute
value is at least $c^2$. The perturbation $(\Delta,\partial_s\Delta)^\top$
is $O(\varepsilon)$ in $C^1$, so the quantitative inverse function
theorem gives a unique zero $x_1=(s_1,L_1)$ of the perturbed map near
$x_b$, with $|x_1-x_b|=O(\varepsilon)$. Since $\partial_s f(x_b)=0$,
\[
 0=(f+\Delta)(x_1)=\partial_z f(x_b)(L_1-L_b)+\Delta(x_b)
      +O(\varepsilon^2).
\]
\end{proof}

\section{Regularity of the empirical edge}\label{ss:centerproof}

We express the matrix solution of \eqref{eq:empcenter} in terms of a
scalar parameter $s$ and then characterize the empirical right edge
$\Lemp$ through the self-consistent equation for $s$.
Starting from the regular right edge $\Lpop$ of the deformed
Marchenko--Pastur law, we use the equation for the deterministic edge
$\Lcut$ to transfer regularity to $\Lemp$ (Proposition~\ref{prop:empedge})
and obtain separate bounds on $|\Lcut-\Lpop|$ and $|\Lemp-\Lcut|$.
The existence and uniqueness of the
solutions of \eqref{eq:cutcenter} and \eqref{eq:empcenter}
(Proposition~\ref{ss:center}) and the stability of $\Lemp$ under the
removal of observations and under the choice of the partition
(Lemma~\ref{lem:proof-centerdeletion} and Remark~\ref{rem:partition}) are
proved in Appendix~\ref{B:app-center}, and throughout this section we
work on $\cE^\ast$.

For this comparison, set $p_0(s)=(1+s)^{-1}$ and define
\[
 \begin{aligned}
 p_{\cut}(s)&=\frac1N\sum_i\E\frac{\rho_i\chi_i}{1+\rho_i s},&
 \bH_{\cut}(s)&=\frac1N\sum_i\E\frac{(\bx_i\bx_i^\top-\rho_i\bSigma)\chi_i}{1+\rho_i s},\\
 p_{\emp}(s)&=\frac1N\sum_i\frac{r_i}{1+r_i s},&
 \bH_{\emp}(s)&=\frac1N\sum_i\frac{\bD_i}{1+r_i s}.
 \end{aligned}
\]

\subsection{The scalar equations and their critical points}\label{ss:scalarsec}

\begin{lemma}\label{ss:analyticresponses}
Let $\mathcal O_0\subset\C$ be a fixed bounded domain such that
$|1+\rho s|\ge c>0$ for all $s\in\mathcal O_0$ and all $\rho$ satisfying
$|\rho-1|\le N^{-\alpha/2}$.
For every fixed $k\ge0$, uniformly on compact subsets of
$\mathcal O_0$,
\begin{equation}\label{ss:cutresponse}
 |\partial_s^k(p_{\cut}-p_0)|\prec\nu_N^2,\qquad
 \|\partial_s^k\bH_{\cut}\|_{\Frob}\prec\nu_N,
\end{equation}
and
\begin{equation}\label{ss:empresponse}
 \|\partial_s^k\bH_{\emp}\|_{\Frob}\prec\nu_N,\quad
 |\partial_s^k(p_{\emp}-p_{\cut})|\prec\frac{\nu_N}{\sqrt N},\quad
 \|\partial_s^k(\bH_{\emp}-\bH_{\cut})\|_{\Frob}\prec N^{-1/2}.
\end{equation}
\end{lemma}

\begin{proof}
Since $\E\rho_i=1$ and $\E(\bx_i\bx_i^\top)=\bSigma$, expanding at
$\rho_i=1$ gives, for arbitrarily large fixed $D>0$,
\[
 \begin{aligned}
 |\partial_s^k(p_{\cut}-p_0)|
 &=\left|\frac1N\sum_i\E\!\left[
    (\rho_i-1)^2\chi_i\,\partial_s^k
    \frac{s}{(1+s)^2(1+\rho_i s)}\right]\right|+O(N^{-D})\\
 &\le\frac{C_k}{N}\sum_i\E|\rho_i-1|^2+O(N^{-D})
 \prec\nu_N^2,\\[3pt]
 \|\partial_s^k\bH_{\cut}\|_{\Frob}
 &=\left\|\frac1N\sum_i\E\!\left[
    (\bx_i\bx_i^\top-\rho_i\bSigma)(\rho_i-1)\chi_i\,\partial_s^k
    \frac{s}{(1+s)(1+\rho_i s)}\right]\right\|_{\Frob}+O(N^{-D})\\
 &\prec\frac1N\sum_i(\E|\rho_i-1|^2)^{1/2}+N^{-D}\prec\nu_N.
 \end{aligned}
\]

On $\{\chi_i=1\}$, we have $|\rho_i-r_i|\le\varsigma$ and
$\|\bx_i\bx_i^\top-\rho_i\bSigma\|_{\Frob}\le CN$, and
we replace the denominator $1+\rho_i s$ by $1+r_i s$ in the $i$th terms
defining $p_{\cut}(s)$ and $\bH_{\cut}(s)$ and then take conditional
expectations given $\cE_i$ to obtain $r_i/(1+r_i s)$ and
$\bD_i/(1+r_i s)$, respectively.
By Rosenthal's inequality and the moment bounds \eqref{ss:radialmom}
and \eqref{ss:envmoments}, for every fixed $m\ge1$ we have
\begin{equation}\label{ss:responseconcentration}
 \begin{aligned}
 &\E\left|\partial_s^k\left(\frac1N\sum_{i:\chi_i=1}\frac{r_i}{1+r_i s}
                      -p_{\cut}(s)\right)\right|^{2m}\\
 &\quad\le C_{k,m}\left[N^{-m}\max_i
       \left(\E|r_i-1|^{2m}+\Prob(\chi_i=0)\right)+\varsigma^{2m}\right]
       \prec N^{-m}\nu_N^{2m},\\[3pt]
 &\E\left\|\partial_s^k\left(\frac1N\sum_{i:\chi_i=1}\frac{\bD_i}{1+r_i s}
                      -\bH_{\cut}(s)\right)\right\|_{\Frob}^{2m}\\
 &\quad\le C_{k,m}\left[N^{-m}\max_i\E\|\bD_i\|_{\Frob}^{2m}
                          +(N\varsigma)^{2m}\right]\prec N^{-m}.
 \end{aligned}
\end{equation}
Since all observations are retained on $\cE^\ast$, Markov's inequality and
a lattice argument applied to \eqref{ss:responseconcentration} give the
two difference bounds in \eqref{ss:empresponse} uniformly on compact
subsets of $\mathcal O_0$, which together with \eqref{ss:cutresponse} gives
$\|\partial_s^k\bH_{\emp}\|_{\Frob}\prec\nu_N+N^{-1/2}\lesssim\nu_N$.
\end{proof}

To bound $\Lcut-\Lpop$, we compare the critical points of
$\Upsilon_0(s,z)=0$ and $\Upsilon_{\cut}(s,z)=0$, where
\[
 \begin{aligned}
 \Upsilon_0(s,z)
 &=s-\frac1N\Tr\{\bSigma(\bT_0(s)-z\bI_n)^{-1}\},\\
 \Upsilon_{\cut}(s,z)
 &=s-\frac1N\Tr\{\bSigma(\bT_{\cut}(s)-z\bI_n)^{-1}\}.
 \end{aligned}
\]
Here $\bT_0(s)=p_0(s)\bSigma$ and
$\bT_{\cut}(s)=p_{\cut}(s)\bSigma+\bH_{\cut}(s)$, and the corresponding solutions are
$s_0(z)=N^{-1}\Tr\{\bSigma\bM_0(z)\}$ and $s_{\cut}(z)$ from
\eqref{eq:cutcenter}, respectively, and we likewise set
$s_{\emp}(z)=N^{-1}\Tr\{\bSigma\bM_{\emp}(z)\}$.

For a sufficiently small fixed $r>0$, consider $(s,z)\in\C^2$ satisfying
\[
 |s-s_0(\Lpop)|<r,\qquad |z-\Lpop|<r.
\]
By \eqref{eq:mpmap} and Assumption~\ref{ass:edge}, there is a constant
$c>0$, independent of $N$, such that
\[
 \min_{1\le a\le n}|p_0(s)\sigma_a-z|\ge c,\qquad
 \Repart(1+\rho s)\ge c\quad\text{for all }\rho\text{ with }|\rho-1|\le N^{-\alpha/2}.
\]
Since $\|\bT_{\cut}-\bT_0\|\prec\nu_N$ by \eqref{ss:cutresponse},
both inverses are uniformly bounded throughout this range.

For the empirical equation \eqref{eq:empcenter}, define $\hM$ and
$\Upsilon$ on the same range by
\begin{equation}\label{eq:scalarreduction}
 \begin{aligned}
 \hM(s,z)^{-1}
 &=-z\bI_n+\frac1N\sum_i
   \frac{\bC_i}{1+r_is+N^{-1}\Tr\{\bD_i\hM(s,z)\}},\\
 \Upsilon(s,z)&=s-\frac1N\Tr\{\bSigma\hM(s,z)\}.
 \end{aligned}
\end{equation}
By \eqref{eq:envbounds}, Lemma~\ref{ss:analyticresponses} and the resolvent
identity, with high probability over $\cE$ the map in \eqref{eq:scalarreduction}
is a contraction of a fixed ball into itself throughout this range, so its
fixed point $\hM$ is locally unique and analytic in $(s,z)$, with $\|\hM\|\le C$.

\begin{lemma}\label{lem:scalar-comparison}
For every fixed integer $k\ge0$, with the norms taken over
$|s-s_0(\Lpop)|<r/2$ and $|z-\Lpop|<r/2$, we have
\begin{align}
 \|\Upsilon_{\cut}-\Upsilon_0\|_{C^k}
 &\prec\nu_N^2+\frac{\nu_N}{\sqrt N},\label{ss:cutscalar}\\
 \|\Upsilon-\Upsilon_{\cut}\|_{C^k}
 &\prec\frac{\nu_N}{\sqrt N}.\label{ss:fullscalar}
\end{align}
\end{lemma}

\begin{proof}
For \eqref{ss:cutscalar}, \eqref{ss:cutresponse} gives
\[
 \begin{aligned}
 |\Upsilon_{\cut}-\Upsilon_0|
 &=\frac1N\left|\Tr\!\left\{\bSigma(\bT_{\cut}-z\bI_n)^{-1}
     [(p_{\cut}-p_0)\bSigma+\bH_{\cut}](\bT_0-z\bI_n)^{-1}\right\}\right|\\
 &\lesssim |p_{\cut}-p_0|+N^{-1/2}\|\bH_{\cut}\|_{\Frob}
   \prec\nu_N^2+\nu_N/\sqrt N .
 \end{aligned}
\]

Throughout the range of radius $r$,
\[
 \max_i N^{-1}|\Tr(\bD_i\hM)|
 \le N^{-1}\max_i\|\bD_i\|_{\Frob}\|\hM\|_{\Frob}\prec N^{-1/2}.
\]
For \eqref{ss:fullscalar}, expanding $\hM^{-1}+z\bI_n-\bT_{\cut}$ inside the trace
and using \eqref{ss:empresponse} and $\|\hM\|\le C$ gives
\begin{align}
 |\Upsilon-\Upsilon_{\cut}|
 &=\frac1N\left|\Tr\!\left\{\hM\bSigma(\bT_{\cut}-z\bI_n)^{-1}
      [\hM^{-1}+z\bI_n-\bT_{\cut}]\right\}\right|\notag\\
 &=\frac1N\Biggl|\Tr\!\Biggl\{\hM\bSigma(\bT_{\cut}-z\bI_n)^{-1}
    \Biggl[(p_{\emp}-p_{\cut})\bSigma+\bH_{\emp}-\bH_{\cut}
       +\underbrace{\frac{\bSigma}{N}\Tr\{(\partial_s\bH_{\emp})\hM\}}
                     _{\|\cdot\|\,\prec\,\nu_N/\sqrt N}\notag\\
 &\quad{}-\underbrace{\frac1{N^2}\sum_i\frac{\bD_i\Tr(\bD_i\hM)}{(1+r_i s)^2}}
                     _{\|\cdot\|_{\Frob}\,\prec\,N^{-1/2}}
       +\underbrace{\frac1N\sum_i
       \frac{\bC_i\{N^{-1}\Tr(\bD_i\hM)\}^2}
            {(1+r_i s)^2\{1+r_i s+N^{-1}\Tr(\bD_i\hM)\}}}
                     _{\|\cdot\|\,\prec\,N^{-1}}\Biggr]\Biggr\}\Biggr|\label{ss:fullresponse}\\
 &\lesssim |p_{\emp}-p_{\cut}|+N^{-1/2}\|\bH_{\emp}-\bH_{\cut}\|_{\Frob}
          +O_\prec\!\left(\nu_N/\sqrt N+N^{-1}\right)
          \prec\nu_N/\sqrt N .\notag
\end{align}
Cauchy's formula with $r$ replaced by $r/2$ gives
\eqref{ss:cutscalar} and \eqref{ss:fullscalar} for every fixed $k$.
\end{proof}

\begin{lemma}\label{lem:right-edge-identification}
With high probability over the length labels, the unique critical points of
$\Upsilon_{\cut}$ and $\Upsilon$ in a fixed neighborhood of
$(s_0(\Lpop),\Lpop)$ are $(s_{\cut}(\Lcut),\Lcut)$ and
$(s_{\emp}(\Lemp),\Lemp)$, respectively. On the same event, uniformly for
$z\in\C_+$ in a sufficiently small fixed neighborhood of $\Lemp$,
\begin{equation}\label{ss:normalform}
 \bigl|s_{\emp}(z)-s_{\emp}(\Lemp)\bigr|\asymp\sqrt{|z-\Lemp|}.
\end{equation}
\end{lemma}

\begin{proof}
At $(s_0(\Lpop),\Lpop)$, \eqref{eq:mpmap} and Assumption~\ref{ass:edge}
give $\Upsilon_0=\partial_s\Upsilon_0=0$ and
\[
 -\partial_z\Upsilon_0=\frac1N\Tr\{\bSigma\bM_0(\Lpop)^2\}\asymp1,
 \qquad
 -\frac{\partial_s^2\Upsilon_0}{\partial_z\Upsilon_0}
 =(\Lpop v_0^2)^2 f_0''(v_0)\asymp1,
\]
where the second identity follows by differentiating
$s_0(f_0(v))=-1-[vf_0(v)]^{-1}$ at $v_0$.
By Lemmas~\ref{lem:fold} and~\ref{lem:scalar-comparison}, with high
probability over the length labels each perturbed equation has a unique
nearby critical point. Both points are real by conjugation and uniqueness,
and at each point the local function $z=Z(s)$ satisfies $Z'=0$ and
$Z''\asymp1$.

For $j\in\{\cut,\emp\}$, let $b$ be the critical value of the corresponding
equation. For large real $E$, \eqref{eq:cutcenter} and \eqref{eq:empcenter}
give the real branches $\bM_j(E)\sim-\bI_n/E$ by contraction.
On compact intervals a fixed distance to the right of $\Lpop$, the bounds
$\min_a(1+\sigma_a v)\ge c$ and
$\partial_s\Upsilon_0(s_0(E),E)=v^2f_0'(v)\ge c$ allow the estimates
in the proof of Lemma~\ref{lem:scalar-comparison} and the implicit function
theorem to continue these branches into the edge neighborhood.
Since $s_j$ is a Stieltjes transform, $s_j'(E)>0$ along this branch,
which selects the increasing inverse of $Z$. Thus $\bM_j$ is real analytic on $(b,\infty)$, which
lies outside the support of its trace measure.

Writing $s_j(b)=\lim_{E\downarrow b}s_j(E)$, Taylor expansion of
$z=Z(s_j(z))$ at the critical point gives
\[
 z-b=(s_j(z)-s_j(b))^2
 \left(\tfrac12 Z''(s_j(b))+O(|s_j(z)-s_j(b)|)\right).
\]
Since $\Impart s_j(z)>0$ on $\C_+$, this gives
$\Impart s_j(E+\ii0)\asymp\sqrt{b-E}$ for $E<b$ close to $b$.
As $\Impart s_j\le\|\bSigma\|N^{-1}\Tr\Impart\bM_j$, the support of the
trace measure reaches $b$ from the left, so $b=\mathsf L_j$.
Taking absolute values in the same expansion for $j=\emp$ gives
\eqref{ss:normalform}.
\end{proof}

\subsection{Proof of Proposition~\ref{prop:empedge}}\label{ss:edgeproof}

\begin{proof}
Applying Lemma~\ref{lem:fold} to the two comparisons in
Lemma~\ref{lem:scalar-comparison} at the critical points of
Lemma~\ref{lem:right-edge-identification} gives
\begin{equation}\label{ss:criticalcomparison}
 \begin{aligned}
 |\Lcut-\Lpop|+|s_{\cut}(\Lcut)-s_0(\Lpop)|
       &\prec\nu_N^2+\frac{\nu_N}{\sqrt N},\\
 |\Lemp-\Lcut|+|s_{\emp}(\Lemp)-s_{\cut}(\Lcut)|
       &\prec\frac{\nu_N}{\sqrt N}.
 \end{aligned}
\end{equation}

With $\xi=\sqrt{z-\Lemp}$ in the first quadrant, the increasing inverse
of $Z$ and \eqref{eq:scalarreduction} extend $s_{\emp}(\Lemp+\xi^2)$ and
$m_{\emp}(\Lemp+\xi^2)$ analytically to a fixed disk about zero, with
uniform bounds and real Taylor coefficients. The $O_\prec(N^{-1/2})$
operator norm bounds for the last three terms in brackets in \eqref{ss:fullresponse},
the resolvent identity and Cauchy's formula give, on the range of radius
$r/2$ and for each fixed $k\ge0$,
\begin{equation}\label{ss:matrixelimination}
 \left\|\hM-[-z\bI_n+p_{\emp}\bSigma+\bH_{\emp}]^{-1}\right\|_{C^k(\op)}
 \prec N^{-1/2}.
\end{equation}
At $(s_{\emp}(\Lemp),\Lemp)$, the chain rule,
\eqref{ss:cutresponse}--\eqref{ss:empresponse}, \eqref{ss:criticalcomparison}
and \eqref{ss:matrixelimination} with $k=1$ give the linear coefficient
\[
 \begin{aligned}
 \gamma_{\emp}^{3/2}
 &:=\left.\frac{\dd}{\dd\xi}m_{\emp}(\Lemp+\xi^2)\right|_{\xi=0}
 =\sqrt{\frac{2}{Z''}}\,\frac1N\Tr\partial_s\hM\\
 &=\sqrt{\frac{2}{Z''}}\left\{
 \frac{\Tr\{\bSigma\bM_0(\Lpop)^2\}}{N(1+s_0(\Lpop))^2}
 +o_{\Prob}(1)\right\}\asymp1.
 \end{aligned}
\]
At $\xi=\ii\sqrt{\Lemp-E}$ the quadratic term is real, so with high
probability Stieltjes inversion gives
\[
 \pi\,\frac{\dd\mu_{\emp}}{\dd E}(E)
 =\Impart m_{\emp}(E+\ii0)
 =\gamma_{\emp}^{3/2}\sqrt{\Lemp-E}+O\bigl((\Lemp-E)^{3/2}\bigr)
\]
uniformly in $N$ for $E<\Lemp$ close to $\Lemp$, proving \eqref{eq:airyscale}.

Near zero the $\xi$-derivatives of both traces have real parts comparable
to one, while $\bM_{\emp}(\Lemp+\xi^2)$ has a bounded $\xi$-derivative in
operator norm and is Hermitian for real $\xi$ on the continued branch.
Integrating along the vertical segment from $\Repart\xi$ to $\xi$ gives,
for $z=E+\ii\eta$,
\begin{align}
 \Impart m_{\emp}(z)&\asymp\Impart s_{\emp}(z)\asymp\Impart\xi\asymp
 \begin{cases}
  \sqrt{|E-\Lemp|+\eta},&E\le \Lemp,\\
  \eta/\sqrt{|E-\Lemp|+\eta},&E\ge \Lemp,
 \end{cases}\label{ss:edgegeometry}\\
 \Impart\bM_{\emp}(z)&\preceq C\Impart\xi\,\bI_n
 \preceq C\Impart m_{\emp}(z)\bI_n .\label{B:eq-imM}
\end{align}
By Lemma~\ref{lem:scalar-comparison} and \eqref{ss:criticalcomparison},
the empirical curvature $Z''=-\partial_s^2\Upsilon/\partial_z\Upsilon$
differs from its population counterpart by $o_{\Prob}(1)$, so the
coefficient formula above and its deterministic analogue for $\Upsilon_{\cut}$ give
\[
 \gamma_{\emp}/\gamma_0\xrightarrow{\Prob}1,\qquad
 \gamma_{\cut}/\gamma_0\longrightarrow1.
\]
\end{proof}

\section{Averaged local law}\label{sec:localproof}\label{ss:avgsec}

We prove \eqref{eq:averagedlaw} along an interpolation from
$\bM_{\emp}$ to $\bR$ with the observations fixed.
Weighted fluctuation averaging bounds the residual of the scalar
equation for the weighted trace. Stability transfers this bound to the
trace along the interpolation and gives \eqref{eq:averagedlaw-exterior}
at its endpoint.

\subsection{The interpolation and scalar stability}\label{ss:stabilityproof}\label{B:ss-interp}

For $z\in\mathcal D_{\emp}(\epsilon_0)$, let
$\mathfrak m_i=N^{-1}\Tr(\bC_i\bM_{\emp})$ and
$\bT=N^{-1}\sum_i\bC_i/(1+\mathfrak m_i)$, so that
$\bM_{\emp}^{-1}=-z\bI_n+\bT$ by \eqref{eq:empcenter}.
Keeping the observations fixed, define for $0\le a\le1$
\begin{equation}\label{eq:refresh-source}
 \bG_a=\left[-z\bI_n+(1-a)\bT+
 \frac1N\sum_i\frac{a\bx_i\bx_i^\top}{1+(1-a)\mathfrak m_i}\right]^{-1},
 \qquad s_G=\frac1N\Tr(\bSigma\bG_a),
\end{equation}
so that $\bG_0=\bM_{\emp}$ and $\bG_1=\bR$. For
$\bG_a^{(\mathcal T)}$ we omit the summands indexed by $\mathcal T$
while keeping $\bT$, all $\mathfrak m_i$ and the normalization $1/N$
fixed. Since $\Impart\mathfrak m_i\ge0$,
$-\Impart(\bG_a^{(\mathcal T)})^{-1}\succeq\eta\bI_n$ and
$\|\bG_a^{(\mathcal T)}\|\le\eta^{-1}$, including $\mathcal T=\varnothing$.
By Section~\ref{ss:centerproof}, \eqref{eq:envbounds} and
$\mathfrak m_i=r_i s_{\emp}+N^{-1}\Tr(\bD_i\bM_{\emp})$,
\begin{equation}\label{sa:geometry}
 \|\bM_{\emp}\|\le C,\quad -\Repart\bM_{\emp}^{-1}\succeq c\bI_n,\quad
 \Repart(1+\mathfrak m_i)\ge c,\quad
 \Impart\mathfrak m_i\asymp\Impart m_{\emp}(z)\ge c\eta .
\end{equation}

At fixed $z$, the analogue of \eqref{eq:scalarreduction} along
\eqref{eq:refresh-source} is
\begin{equation}\label{sa:scalar}
 \begin{aligned}
 \hM_a(s)^{-1}
 &=-z\bI_n+(1-a)\bT+
 \frac aN\sum_i\frac{\bC_i}{1+(1-a)\mathfrak m_i+
          ar_i s+(a/N)\Tr(\bD_i\hM_a(s))},\\
 \Upsilon(s,z;a)&=s-\frac1N\Tr\{\bSigma\hM_a(s)\}.
 \end{aligned}
\end{equation}
At $s=s_{\emp}(z)$, the matrix $\bM_{\emp}(z)$ solves
\eqref{sa:scalar} with denominators $1+\mathfrak m_i$.
The contraction following \eqref{eq:scalarreduction} applies uniformly
in $a$ by \eqref{sa:geometry} and \eqref{eq:envbounds}, giving a bounded,
locally unique analytic solution in $s$ on a fixed neighborhood of
$s_{\emp}(\Lemp)$. In particular, $\Upsilon(s_{\emp}(z),z;a)=0$, and at
$a=1$ we have $\hM_1(s)=\hM(s,z)$ and $\Upsilon(s,z;1)=\Upsilon(s,z)$.

\begin{lemma}\label{lem:scalar-stability}
Fix sufficiently small $r,\eta_0>0$ and then take $c>0$ sufficiently
small. With high probability over $\cE$, the following estimates hold
uniformly for $z=E+\ii\eta\in\mathcal D_{\emp}(\epsilon_0)$.
For every $a\in[0,1]$ and continuous $u$ on $[0,a]$ taking values in this neighborhood, with
$u(0)=s_{\emp}(z)$ and
$\Delta=\sup_{0\le t\le a}|\Upsilon(u(t),z;t)|\le c$,
\begin{equation}\label{sa:strongstability}
 |u(a)-s_{\emp}(z)|\le\frac{C\Delta}{\delta_a+\sqrt\Delta},
 \qquad \delta_a=1-a+\sqrt{|E-\Lemp|+\eta}.
\end{equation}
At $a=1$, let $u$ and $\Delta$ be continuous on the vertical segment
$z'=E+\ii\eta'$, $\eta\le\eta'\le\eta_0$, with $u$ in the same
neighborhood and $0<\Delta\le c$ nonincreasing in $\eta'$.
If $|u(E+\ii\eta_0)-s_{\emp}(E+\ii\eta_0)|\le c$ and
$|\Upsilon(u(z'),z')|\le\Delta(z')$ throughout the segment, then
\begin{equation}\label{eq:scalar-stability}
 |u(z)-s_{\emp}(z)|\le
 \frac{C\Delta(z)}{\sqrt{|E-\Lemp|+\eta+\Delta(z)}} .
\end{equation}
For all $a\in[0,1]$ and $s$ in this neighborhood,
\begin{equation}\label{eq:matrix-transfer}
 \|\hM_a(s)-\bM_{\emp}(z)\|\le C|s-s_{\emp}(z)|.
\end{equation}
\end{lemma}

\begin{proof}
At $s=s_{\emp}(z)$, differentiating \eqref{sa:scalar} and then
subtracting $a^2$ times the identity at $a=1$ give
\begin{equation}\label{sa:response}
 \begin{aligned}
 \partial_s\hM_a
 &=\frac{a^2}{N}\bM_{\emp}
    \left[\sum_i\frac{\bC_i\{r_i+N^{-1}\Tr(\bD_i\,\partial_s\hM_a)\}}
                       {(1+\mathfrak m_i)^2}\right]\bM_{\emp},\\
 \|\partial_s\hM_a-a^2\partial_s\hM_1\|
 &\prec a^2N^{-1/2}\|\partial_s\hM_a-\partial_s\hM_1\|,
 \end{aligned}
\end{equation}
where we used \eqref{eq:envbounds} and $\|\overline{\bC}\|\le C$.
Absorbing the last term after writing
$\partial_s\hM_a-\partial_s\hM_1=(\partial_s\hM_a-a^2\partial_s\hM_1)
 -(1-a^2)\partial_s\hM_1$ gives
\begin{equation}\label{sa:gap}
 \partial_s\Upsilon(s_{\emp},z;a)=(1-a^2)+a^2\partial_s\Upsilon(s_{\emp},z)
         +O_\prec((1-a^2)N^{-1/2}).
\end{equation}
By Lemma~\ref{lem:right-edge-identification}, the leading term of
$\partial_s\Upsilon(s_{\emp},z)$ is a positive real multiple of
$\sqrt{z-\Lemp}$ in the first quadrant. Hence
\begin{equation}\label{ss:tworoots}
 |\partial_s\Upsilon(s_{\emp},z;a)|\asymp\delta_a,\qquad
 |\partial_s\Upsilon(s_{\emp},z)|\asymp\sqrt{|E-\Lemp|+\eta}.
\end{equation}

For sufficiently small $c_2>0$, if $\Delta\le c_2\delta_a^2$, Taylor expansion on
$|s-s_{\emp}|=c_1\delta_t$ gives
$|\Upsilon(s,z;t)|\gtrsim\delta_t^2\ge\delta_a^2$ for small fixed $c_1$.
Continuity from $u(0)=s_{\emp}$ keeps $u(t)$ inside this circle, where
the linear term gives \eqref{sa:strongstability}.
If $\Delta>c_2\delta_a^2$, then $a$ is close to one and $z$ to
$\Lemp$. By \eqref{sa:scalar} and the nonzero curvature in
Lemma~\ref{lem:right-edge-identification}, the quadratic coefficient is
bounded away from zero there, so
$\Delta\ge c_1|u(a)-s_{\emp}|^2-C\delta_a|u(a)-s_{\emp}|$.

For \eqref{eq:scalar-stability}, the quadratic expansion at $a=1$
gives two local roots separated by order $\sqrt{|E-\Lemp|+\eta'}$,
and the residual is comparable to the product of the distances to them,
as in Yang~\cite[Lemma~5.11]{Yang2019}.
When $\Delta(z)\ll |E-\Lemp|+\eta$, the initial condition selects
$s_{\emp}$ at $\eta_0$, and the monotonicity of $\Delta$ excludes equal
distances along the segment. Otherwise the root separation and the
distance to the nearer root at $z$ are both $O(\sqrt{\Delta(z)})$,
and finally Cauchy's estimate for \eqref{sa:scalar} gives
\eqref{eq:matrix-transfer}.
\end{proof}

\subsection{Fluctuation averaging}\label{ss:averagingproof}

For $\bG_a$ in \eqref{eq:refresh-source}, write
$\varpi_{G,i}=N^{-1}\bx_i^\top\bG_a^{(i)}\bx_i$ and
$d_i=1+(1-a)\mathfrak m_i+a\varpi_{G,i}$.

\begin{lemma}\label{lem:proof-averaging}
Fix $c>0$, $0\le a\le1$ and $z=E+\ii\eta\in\mathcal D_{\emp}(\epsilon_0)$.
Suppose that for a deterministic $(N\eta)^{-1}\le\Lambda\le N^{-c}$,
\begin{equation}\label{ss:prior}
 |s_G-s_{\emp}|+\left|N^{-1}\Tr\bG_a-m_{\emp}\right|\prec\Lambda .
\end{equation}
With $\Phi=\sqrt{(\eta+\Impart m_{\emp}+\Lambda)/(N\eta)}+(N\eta)^{-1}$,
for every $\cE$-measurable $\bA$ with $\|\bA\|\le C$ we have, uniformly
in the choice of $a,z$ and $\bA$,
\[
 \begin{aligned}
 \left|\frac1{N^2}\sum_i
 \frac{\Tr[(\bx_i\bx_i^\top-\bC_i)\bG_a^{(i)}\bA]}{d_i}\right|&\prec\Phi^2,\\
 \left|\frac1{N^2}\sum_i
 \frac{r_i\Tr[(\bx_i\bx_i^\top-\bC_i)\bG_a^{(i)}\bA]}{d_i^2}\right|&\prec\Phi^2 .
 \end{aligned}
\]
\end{lemma}

\begin{proof}
Deleting $|\mathcal T|$ observations changes $\bG_a$ by a matrix of rank
at most $|\mathcal T|$ and norm at most $2/\eta$. Thus
$-\Impart(\bG_a^{(\mathcal T)})^{-1}\succeq\eta\bI_n$ gives
\begin{equation}\label{sa:frobward}
 \frac{\|\bG_a^{(\mathcal T)}\|_{\Frob}^2}{N^2}
 \le\frac{\Impart\Tr\bG_a^{(\mathcal T)}}{N^2\eta}
 \le\frac{\Impart(N^{-1}\Tr\bG_a)+2|\mathcal T|/(N\eta)}{N\eta},
\end{equation}
which is $O_\prec(\Phi^2)$ for bounded $|\mathcal T|$ by \eqref{ss:prior}.
Given the other observations, $\bG_a^{(i)}\bA$ is fixed, so
\eqref{eq:conditionalqfc} bounds its normalized centered quadratic form
by $O_\prec(\Phi)$. With $\zeta_i=N^{-1}\Tr[(\bx_i\bx_i^\top-\bC_i)\bG_a^{(i)}]$,
\begin{equation}\label{ss:denominatordifference}
 \varpi_{G,i}-r_i s_G=\zeta_i+\frac1N\Tr(\bD_i\bG_a^{(i)})
       +\frac{r_i}{N}\Tr\{\bSigma(\bG_a^{(i)}-\bG_a)\}
       =O_\prec(\Phi)
\end{equation}
by \eqref{eq:envbounds} and \eqref{sa:frobward}, also after any fixed
number of further deletions. In particular, edge regularity bounds the
denominators away from zero with high probability.

For $i\ne j$, \eqref{sa:frobward} and \eqref{ss:normmoments} give
\begin{equation}\label{ss:restored-bounds}
 \|\bG_a^{(ij)}\|_{\Frob}\prec N\Phi,\qquad
 \|\bG_a^{(ij)}\bx_j\|\prec N\Phi,\qquad
 |\bx_i^\top\bG_a^{(ij)}\bx_j|\prec N\Phi .
\end{equation}
Restoring the $j$th observation gives
\begin{equation}\label{ss:restorationderivative}
 \bG_a^{(i)}-\bG_a^{(ij)}
 =-\frac{a\bG_a^{(ij)}\bx_j\bx_j^\top\bG_a^{(ij)}}
 {N[1+(1-a)\mathfrak m_j+(a/N)\bx_j^\top\bG_a^{(ij)}\bx_j]} .
\end{equation}
For fixed $d=|\mathcal I|\ge1$ and $i\notin\mathcal I$, the mixed
difference $\Delta_{\mathcal I}\bG_a^{(i)}
=\sum_{U\subseteq\mathcal I}(-1)^{|U|}\bG_a^{(Ui)}$ satisfies
\[
 \Delta_{\mathcal I}\bG_a^{(i)}
 =-\frac aN\sum_{j\in\mathcal I}
 \frac{\bG_a^{(i)}\bx_j\bx_j^\top}{1+(1-a)\mathfrak m_j}\,
 \Delta_{\mathcal I\setminus\{j\}}\bG_a^{(ij)} .
\]
Iteration leaves two end vectors, $d-1$ off-diagonal factors and
$\bG_a^{(\mathcal I i)}$ at the right endpoint. Deleting the
observation on the right in each off-diagonal factor by \eqref{ss:restorationderivative}
allows us to apply \eqref{ss:restored-bounds}, so \eqref{eq:conditionalqfc} gives
\begin{equation}\label{ss:fixed-difference}
 \frac1N\left|\Tr[(\bx_i\bx_i^\top-\bC_i)
          (\Delta_{\mathcal I}\bG_a^{(i)})\bA]\right|
 \prec N^{-1-d}(N\Phi)^2(N\Phi)^{d-1}=\Phi^{d+1}.
\end{equation}
The bound holds after any fixed number of further deletions and in each
fixed conditional $L^p$ norm by the polynomial bounds on the resolvent
and on the observations, and for $d=0$ it follows from \eqref{eq:conditionalqfc}.

For bounded $\cE$-measurable weights $w_i$, expand the conditional
$2p$th moment of the weighted average in minors and mixed differences
over the singleton indices other than the index of each factor.
Centering with respect to its own observation forces each singleton to occur in a
difference of another factor, so \eqref{ss:fixed-difference} and
H\"older's inequality bound the contribution of a pattern of $k$ distinct
indices with $\ell$ singletons by
\[
 O_\prec(N^{k-2p}\Phi^{2p+\ell})=O_\prec(\Phi^{4p}),
 \qquad 2k-\ell\le2p,\quad \Phi\ge N^{-1/2}.
\]
Summing over the patterns and applying Markov's inequality gives, for
bounded $|\mathcal T|$,
\begin{equation}\label{eq:column-fluctuation-average}
 \left|\frac1{N^2}\sum_{i\notin\mathcal T}w_i
 \Tr[(\bx_i\bx_i^\top-\bC_i)\bG_a^{(\mathcal Ti)}\bA]\right|\prec\Phi^2 .
\end{equation}
This argument applies to any normalized summands depending only on
the undeleted observations given $\cE$ and centered under $\E_i$, provided
their mixed differences have conditional $L^p$ norm
$\prec\Phi^{|\mathcal I|+1}$ for every fixed $p\ge1$, uniformly over $i$
and disjoint bounded sets $\mathcal T,\mathcal I$ excluding $i$, with
$cN^{-1/2}\le\Phi\le1$ measurable with respect to $\cE$.

Apply \eqref{eq:column-fluctuation-average} with weights
$[1+(1-a)\mathfrak m_i+a r_i u]^{-1}$ and
$r_i[1+(1-a)\mathfrak m_i+a r_i u]^{-2}$ on a sufficiently fine
polynomial grid near $s_{\emp}$. The weights have bounded derivatives,
so the estimates extend to $u=s_G$. By \eqref{ss:denominatordifference},
replacing $r_i s_G$ by $\varpi_{G,i}$ costs $O_\prec(\Phi^2)$ in either average.
\end{proof}

\begin{lemma}\label{lem:resolvent-residual}
Fix $z=E+\ii\eta\in\mathcal D_{\emp}(\epsilon_0)$.
\begin{enumerate}
\item[(i)] At $a=1$ and $\eta=\eta_0$,
$|s_R-s_{\emp}|+|m_R-m_{\emp}|\prec N^{-1}$ uniformly in $E$.
\item[(ii)] Under \eqref{ss:prior}, uniformly in the choice of $a,z$
and of $\cE$-measurable $\bB$ with $\|\bB\|\le C$,
\begin{equation}\label{eq:foldresidual}
 \left|\frac1N\Tr\{\bB(\bG_a-\hM_a(s_G))\}\right|+|\Upsilon(s_G,z;a)|
 \prec \frac{\eta+\Impart m_{\emp}+\Lambda}{N\eta}+\frac1{(N\eta)^2}.
\end{equation}
\end{enumerate}
\end{lemma}

\begin{proof}
With $b_G=N^{-1}\sum_i r_i/d_i$, the rank-one identity gives
\begin{equation}\label{eq:residual-identity}
 \begin{aligned}
 \bI_n+\{z\bI_n-(1-a)\bT\}\bG_a
 &=ab_G\bSigma\bG_a+\frac aN\sum_i\frac{\bD_i\bG_a}{d_i}\\
 &\quad+\frac aN\sum_i
 \frac{(\bx_i\bx_i^\top-\bC_i)\bG_a^{(i)}
             +\bC_i(\bG_a^{(i)}-\bG_a)}{d_i}.
 \end{aligned}
\end{equation}
A comparison of \eqref{eq:residual-identity} with \eqref{sa:scalar} at
$s=s_G$ shows that the coefficients of $\bSigma$ differ by $a\Delta_b$, where
\begin{equation}\label{ss:coefficient-gap}
 \Delta_b=b_G-\frac1N\sum_i
 \frac{r_i}{1+(1-a)\mathfrak m_i+a r_i s_G
                   +(a/N)\Tr\{\bD_i\hM_a(s_G)\}} .
\end{equation}
In the following identities $\hM_a$ is evaluated at $s_G$, and at fixed
$(a,z)$ we first test on a fine polynomial grid in $s$ near $s_{\emp}$
and $t$ near zero, then use the bounded parameter derivatives to
substitute $(s_G,\Delta_b)$.

For the coarse bound, apply \eqref{eq:conditionalqfc} to Frobenius-normalized
tests on a grid also in $a$, extend by the resolvent identity and restrict to
all $a$ with $|s_G-s_{\emp}|+|N^{-1}\Tr\bG_a-m_{\emp}|\le N^{-\epsilon_0/8}$.
By \eqref{sa:frobward} and \eqref{ss:denominatordifference},
$d_i$ differs from the $i$th denominator in \eqref{ss:coefficient-gap}
by $O_\prec((N\eta)^{-1/2})$ uniformly in $i$, giving
$\Delta_b\prec(N\eta)^{-1/2}$. Expanding $\hM_a^{-1}\bG_a-\bI_n$ by
\eqref{sa:scalar} and \eqref{eq:residual-identity}, bounding the centered
traces separately and using $\|\bG_a-\bG_a^{(i)}\|_1\le2/\eta$ gives
\[
 \frac1N\Tr\!\left\{\bB\big[(\bI_n+a\Delta_b\hM_a\bSigma)\bG_a-\hM_a\big]\right\}
 =O_\prec((N\eta)^{-1/2}).
\]
Testing instead with $\bB(\bI_n+a\Delta_b\hM_a\bSigma)^{-1}$ gives,
also taking $\bB=\bSigma$ for the scalar residual,
\begin{equation}\label{sa:auxaverage}
 \left|\frac1N\Tr\{\bB(\bG_a-\hM_a)\}\right|+|\Upsilon(s_G,z;a)|
 \prec (N\eta)^{-1/2}.
\end{equation}

Under \eqref{ss:prior} the denominator differences are $O_\prec(\Phi)$,
so $\Delta_b\prec\Phi$, and the rank-one identity and \eqref{ss:normmoments} give
\begin{equation}\label{ss:finedeletion}
 \frac1N\|\bG_a-\bG_a^{(i)}\|_1
 =\frac{a\|\bG_a^{(i)}\bx_i\|^2}{N^2|d_i|}
 \prec\frac{\|\bG_a^{(i)}\|_{\Frob}^2}{N^2}\prec\Phi^2 .
\end{equation}
Since $N^{-1}|\Tr(\bB\hM_a\bD_i\bG_a)|
\le\|\bB\hM_a\|\,\|\bD_i\|_{\Frob}\|\bG_a\|_{\Frob}/N\prec\Phi$,
\eqref{eq:residual-identity}, \eqref{ss:finedeletion} and the first
estimate of Lemma~\ref{lem:proof-averaging} give
\begin{equation}\label{ss:shifted-trace}
 \begin{aligned}
 &\frac1N\Tr\!\left\{\bB\big[(\bI_n+a\Delta_b\hM_a\bSigma)\bG_a-\hM_a\big]\right\}\\
 &\qquad=-\frac a{N^2}\sum_i
 \frac{\Tr[(\bx_i\bx_i^\top-\bC_i)\bG_a^{(i)}\bB\hM_a]}{d_i}
       +O_\prec(\Phi^2)=O_\prec(\Phi^2).
 \end{aligned}
\end{equation}
We apply \eqref{ss:shifted-trace} to $\bD_i/(1+\|\bD_i\|)$ and use
\eqref{eq:envbounds}, and since $N^{-1}|\Tr(\bD_i\hM_a\bSigma\bG_a)|\prec\Phi$
and $\Delta_b\prec\Phi$, we get
$N^{-1}|\Tr\{\bD_i(\bG_a-\hM_a)\}|\prec\Phi^2$ uniformly in $i$.
Expanding the reciprocals in \eqref{ss:coefficient-gap} and using
\eqref{ss:finedeletion} and the second estimate of Lemma~\ref{lem:proof-averaging} gives
\begin{equation}\label{ss:dimprovement}
 \begin{aligned}
 \Delta_b
 &=-\frac aN\sum_i\frac{r_i}{d_i^2}
    \left(\varpi_{G,i}-r_i s_G-\frac1N\Tr(\bD_i\hM_a)\right)+O_\prec(\Phi^2)\\
 &=-\frac aN\sum_i\frac{r_i}{d_i^2}
    \left[\zeta_i+\frac1N\Tr\{\bC_i(\bG_a^{(i)}-\bG_a)+\bD_i(\bG_a-\hM_a)\}\right]
       +O_\prec(\Phi^2)\\
 &=-\frac aN\sum_i\frac{r_i\zeta_i}{d_i^2}+O_\prec(\Phi^2)=O_\prec(\Phi^2).
 \end{aligned}
\end{equation}
With the same test as in \eqref{sa:auxaverage}, \eqref{ss:shifted-trace} now gives
\[
 \frac1N\Tr\{\bB(\bG_a-\hM_a)\}
 =\frac1N\Tr\!\left\{\bB\big[(\bI_n+a\Delta_b\hM_a\bSigma)^{-1}-\bI_n\big]
 \hM_a\right\}+O_\prec(\Phi^2)=O_\prec(\Phi^2),
\]
and taking $\bB=\bSigma$ gives the scalar residual in \eqref{eq:foldresidual}.

For (i), at $a=1$ and $\eta=\eta_0$, the leave-one-out comparison
with the population profile uses only bounded resolvents, as in
Ma and Misiakiewicz~\cite[Proposition~4.6]{MaMisiakiewicz2026}.
For $(\bG,s)=(\bR,s_R)$ or $(\bM_{\emp},s_{\emp})$,
\eqref{eq:envbounds} and \eqref{eq:conditionalqfc} give
\[
 \begin{aligned}
 \max_i|\varpi_i-s_R|+
 \max_i\left|N^{-1}\Tr(\bC_i\bM_{\emp})-s_{\emp}\right|&\prec\nu_N,\\
 \frac1N\left|\Tr\!\left[\bB\{\bG-(\bT_0(s)-z\bI_n)^{-1}\}\right]\right|
       &\prec\nu_N,\qquad \bB=\bI_n,\bSigma .
 \end{aligned}
\]
Indeed, $\Impart\{z(1+s)\}\ge\eta_0$ by the Stieltjes representation,
also with $\varpi_i$ and $\mathfrak m_i$ in place of $s$. In the sample trace, substituting
$s_R^{(i)}$ for $s_R$ in the test matrix costs $O(N^{-1})$, after
which \eqref{eq:conditionalqfc} bounds the centered trace by
$O_\prec(N^{-1/2})$, and the profile error follows from
$\bC_i-\bSigma=(r_i-1)\bSigma+\bD_i$ and \eqref{eq:envbounds}.

Thus $|\Upsilon_0(s,z)|\prec\nu_N$ for either $s$, and with $q=z(1+s)$,
\[
 \frac1N\sum_{j=1}^n\frac{\sigma_j^2}{|\sigma_j-q|^2}
 =1-\frac{\eta_0+\Impart\{z\Upsilon_0(s,z)\}}{\Impart q}
 \le1-c_{\eta_0}.
\]
The Cauchy--Schwarz inequality in the difference
$\Upsilon_0(s_R,z)-\Upsilon_0(s_{\emp},z)$ then gives
$|s_R-s_{\emp}|\prec\nu_N$, and the ordinary trace comparison gives
$|m_R-m_{\emp}|\prec\nu_N$. Applying (ii) with $\Lambda=\nu_N$ gives
$|\Upsilon(s_R,z)|\prec N^{-1}$ at this height, and since
$|\partial_s\Upsilon(s_{\emp},z)|\ge c_{\eta_0}$, Taylor expansion and
$\|\hM_1(s_R)-\bM_{\emp}\|\lesssim |s_R-s_{\emp}|$ give (i).
\end{proof}

\subsection{Proof of the averaged local law}\label{B:ss-avgproof}

\begin{proof}[Proof of Theorem~\ref{thm:local}\textup{(i)}]
We fix $z\in\mathcal D_{\emp}(\epsilon_0)$ and start from $\bG_0=\bM_{\emp}$,
and up to the first $a$ at which the sum of the two trace errors in
\eqref{ss:prior} reaches $N^{-\epsilon_0/8}$, \eqref{sa:auxaverage},
\eqref{sa:strongstability} and \eqref{eq:matrix-transfer} give, uniformly in $a$,
\[
 |s_G-s_{\emp}|+\left|\frac1N\Tr\bG_a-m_{\emp}\right|
 \prec (N\eta)^{-1/4}\le N^{-\epsilon_0/4}.
\]
By continuity, the threshold is reached with negligible probability,
so this bound holds throughout $[0,1]$.

Suppose now that \eqref{ss:prior} holds uniformly for $0\le a\le1$,
and apply \eqref{eq:foldresidual}
on a fine polynomial grid in $(a,z)$. By \eqref{eq:refresh-source},
$\|\partial_a\bG_a\|\prec\eta^{-2}$, and the resolvent identity and
the polynomial derivative bounds in $z$ extend the estimates between grid
points. Taking $\bB=\bSigma$ bounds the supremum of the scalar residual
along the interpolation by $O_\prec(\Phi^2)$. Taking $\bB=\bI_n$ and using
\eqref{eq:matrix-transfer}, \eqref{sa:strongstability} and
$\eta+\Impart m_{\emp}\lesssim\sqrt{|E-\Lemp|+\eta}$ gives
\begin{equation}\label{sa:improvement}
 \begin{aligned}
 \sup_{0\le a\le1}\left(|s_G-s_{\emp}|+
           \left|\frac1N\Tr\bG_a-m_{\emp}\right|\right)
 &\prec \Phi^2+\frac{\Phi^2}{\sqrt{|E-\Lemp|+\eta}+\Phi}\\
 &\lesssim \frac1{N\eta}+\sqrt{\frac{\Lambda}{N\eta}}.
 \end{aligned}
\end{equation}
For $\Lambda=(N\eta)^{-c'}$ this improves $c'$ to $(1+c')/2$,
and starting at $c'=1/4$ and iterating yields \eqref{ss:prior} with
$\Lambda=(N\eta)^{-1}$ uniformly in $a$. Applying \eqref{eq:foldresidual}
and \eqref{eq:matrix-transfer} to a bounded $\cE$-measurable test matrix
$\bB$, we obtain, uniformly for $z\in\mathcal D_{\emp}(\epsilon_0)$,
\begin{equation}\label{eq:fixed-column-average}
 \sup_{0\le a\le1}
 \left|\frac1N\Tr\{\bB(\bG_a-\bM_{\emp})\}\right|
 \prec\frac1{N\eta},
\end{equation}
which at $a=1$ gives \eqref{eq:averagedlaw}.

For $E>\Lemp$, substitute $\Lambda=(N\eta)^{-1}$ in
\eqref{eq:foldresidual} along the whole interpolation. By \eqref{ss:edgegeometry},
$\Impart m_{\emp}\lesssim\eta/\sqrt{E-\Lemp+\eta}$, so applying
\eqref{sa:strongstability} at $a=1$ gives
\[
 |s_R-s_{\emp}|\prec\frac1{\sqrt{E-\Lemp+\eta}}
  \left\{\frac1{N\sqrt{E-\Lemp+\eta}}+\frac1{(N\eta)^2}\right\},
\]
which together with \eqref{eq:matrix-transfer} and \eqref{eq:foldresidual} for
$\bB$ gives \eqref{eq:averagedlaw-exterior}.
\end{proof}

\section{Anisotropic local law}\label{sec:anisproof}\label{sa:anissec}

We fix $z\in\mathcal D_{\emp}(\epsilon_0)$ and, to prove \eqref{eq:anisotropiclaw},
resample the observations independently along \eqref{eq:refresh-source}
to obtain a martingale
decomposition for each directional quadratic form.

\subsection{Trace estimates for the interpolation}

\begin{lemma}\label{lem:proof-source}
Uniformly for $a\in[0,1]$ and $z\in\mathcal D_{\emp}(\epsilon_0)$,
\[
 \begin{aligned}
 \left|\frac1N\Tr(\bG_a-\bM_{\emp})\right|
     &\prec \frac1{N\eta},\\
 \left|\frac1N\Tr\{\bSigma(\bG_a-\bM_{\emp})\}\right|
     &\prec \frac1{N\eta}.
 \end{aligned}
\]
Both estimates hold uniformly in $i$ with $\bG_a^{(i)}$ in place of $\bG_a$.
\end{lemma}

\begin{proof}
We take $\bB=\bI_n,\bSigma$ in \eqref{eq:fixed-column-average}, and
the resolvent difference $\bG_a-\bG_a^{(i)}$ has rank at most one and
trace norm at most $2/\eta$, which gives both estimates after deletion.
\end{proof}

\subsection{The resampling dynamics}\label{B:ss-resampling}

Starting from $\bx_i(a_0)=\bx_i$ at $a_0=N^{-3}$, we resample each
observation independently from its conditional law given $\cE_i$ at the
points of its own Poisson process on $(a_0,1]$ with intensity $\dd a/a$.
For $a_0<a\le1$, $a-$ denotes the limit from the left, so that
$\bx_i(a-)=\lim_{s\uparrow a}\bx_i(s)$. At a replacement of the $i$th observation,
$\bx_i(a-)$ is the old observation and $\bx_i(a)$ is the new draw,
and we use the same convention for all processes below.
Let $\widetilde{\bG}_a$ denote \eqref{eq:refresh-source} evaluated at the
observations at $a$, and let $\widetilde{\bG}_a^{(i)}$ denote the
corresponding matrix with the $i$th summand omitted, so that
$\widetilde{\bG}_{a_0}=\bG_{a_0}$. At each fixed
$a\in[a_0,1]$, conditional on $\cE$, the observations remain independent
with their original conditional laws. Hence $\widetilde{\bG}_a$ has the
same conditional law as $\bG_a$, and in particular $\widetilde{\bG}_1$
has the conditional law of $\bR$.

For a real $\cE$-measurable unit vector $\bu$, let
$F_a=\bu^\top(\widetilde{\bG}_a-\bM_{\emp})\bu$, and for $\bx\in\R^n$ let
$\Delta_i(a,\bx)$ be the change from $F_{a-}$ when $\bx_i(a-)$ is
replaced by $\bx$. Between two consecutive replacements the
observations are fixed and $F_a$ has the derivative $\partial_aF_a$,
and it jumps by $\Delta_i(a,\bx_i')$ when the $i$th observation is
replaced by an independent copy $\bx_i'$, which occurs at rate $1/a$.
With $\E_i'$ denoting expectation over $\bx_i'$, we have
\begin{equation}\label{eq:refresh-decomposition}
 F_a=F_{a_0}+\int_{a_0}^a b_s\dd s+J_a,\qquad
 b_s=\partial_sF_s+\frac1s\sum_i\E_i'\Delta_i(s,\bx_i'),
\end{equation}
where, with
$\tau_{i,1}<\tau_{i,2}<\cdots$ denoting the points at which the $i$th
observation is replaced,
\[
 J_a=\sum_i\sum_{k:\tau_{i,k}\le a}\Delta_i(\tau_{i,k},\bx_i(\tau_{i,k}))
     -\int_{a_0}^a\frac1s\sum_i\E_i'\Delta_i(s,\bx_i')\dd s
\]
is a martingale with $J_{a_0}=0$.
\begin{lemma}\label{lem:refresh-drift}
For fixed $\epsilon>0$, let
$a_\ast=\inf\{a\in[a_0,1]:|F_a|\ge N^{\epsilon/4}\Psi(z)\}$,
with $\inf\varnothing=\infty$.
If $N\eta\Impart m_{\emp}(z)\ge N^{\epsilon}$, then, uniformly in such
$z$ and in $\bu$,
\[
 \int_{a_0}^{1\wedge a_\ast}|b_a|\dd a\prec\Psi(z),\qquad
 \sup_{a_0\le a\le1}|J_{a\wedge a_\ast}|\prec\Psi(z).
\]
\end{lemma}

\begin{proof}
We write $\bx_i$ and $\bK$ for $\bx_i(a)$ and
$\bK(a)$, respectively. When the $i$th observation is replaced, the
Sherman--Morrison formula gives
\[
 \Delta_i(a,\bx_i')=\frac aN\left\{
 \frac{(\bx_i(a-)^\top\widetilde{\bG}_{a-}^{(i)}\bu)^2}{d_i(\bx_i(a-))}
 -\frac{({\bx_i'}^\top\widetilde{\bG}_{a-}^{(i)}\bu)^2}{d_i(\bx_i')}\right\},
\]
where $h_i(\bx)=N^{-1}\bx^\top\widetilde{\bG}_a^{(i)}\bx$ and
$d_i(\bx)=1+\mathfrak m_i+a\{h_i(\bx)-\mathfrak m_i\}$. Both the drift
and the jump martingale require bounds on these denominators and on
the two squared linear forms.

At fixed $a$, Lemma~\ref{lem:proof-source}, \eqref{sa:geometry} and
$\bC_i=r_i\bSigma+\bD_i$ give
\[
 \frac{\|\widetilde{\bG}_a^{(i)}\|_{\Frob}^2}{N^2}
 \le\frac{\Impart\Tr\widetilde{\bG}_a^{(i)}}{N^2\eta}\prec\Psi^2,
 \qquad
 \frac1N\big|\Tr\{\bC_i(\widetilde{\bG}_a^{(i)}-\bM_{\emp})\}\big|\prec\Psi .
\]
By \eqref{eq:conditionalqfc}, for every fixed $p\ge1$,
\[
 |h_i(\bx_i)-\mathfrak m_i|
 +\big(\E_i'|h_i(\bx_i')-\mathfrak m_i|^p\big)^{1/p}\prec\Psi .
\]
By the Sherman--Morrison formula and \eqref{eq:refresh-source},
\begin{equation}\label{sa:refresh-denom}
 \frac1{|d_i(\bx)|}
 \le \frac1{|1+(1-a)\mathfrak m_i|}
    +\frac{a\|\bx\|^2}{N\eta\,|1+(1-a)\mathfrak m_i|^2}
 \le C\left(1+\frac{\|\bx\|^2}{N\eta}\right).
\end{equation}
On $\cE^\ast$, $\|\bx_i'\|^2\le CN$, so \eqref{sa:refresh-denom} gives,
for every fixed $p\ge1$,
\[
 \begin{aligned}
 \E_i'|d_i(\bx_i')|^{-p}
 &\le (2/c)^p+C_p(1+\eta^{-1})^p
      \E_i'\one_{\{|d_i(\bx_i')|<c/2\}}\\
 &\le (2/c)^p+C_{p,q}(1+\eta^{-1})^p
      \E_i'|h_i(\bx_i')-\mathfrak m_i|^q
 \prec 1,
 \end{aligned}
\]
where $q$ is fixed sufficiently large that $(1+\eta^{-1})^p\Psi^q\le1$.

Conditional on $\cE$ and the replacement times $(\tau_{i,k})_{i,k}$,
the observations remain independent with their original conditional laws
between consecutive replacements.
Using a polynomial grid on each interval and the resolvent bound following
\eqref{eq:refresh-source}, we extend the fixed-time estimates uniformly
to all intervals and their pre-jump limits, then restrict to $a_0<a\le a_\ast$.

To estimate the numerators in the jump formula by \eqref{ss:linear},
we bound $\|\widetilde{\bG}_a^{(i)}\bu\|^2$ before stopping.
\begin{equation}\label{eq:refresh-column-ward}
 \begin{aligned}
 \Impart(\bu^\top\widetilde{\bG}_a^{(i)}\bu)
 &= (\widetilde{\bG}_a^{(i)}\bu)^*
    \bigl[-\Impart\bigl((\widetilde{\bG}_a^{(i)})^{-1}\bigr)\bigr]
    (\widetilde{\bG}_a^{(i)}\bu)\\
 &\ge \eta\|\widetilde{\bG}_a^{(i)}\bu\|^2
    +\frac{ca(1-a)\Impart m_{\emp}(z)}{N}
      \sum_{j\ne i}\frac{|\bx_j^\top\widetilde{\bG}_a^{(i)}\bu|^2}
                         {|1+(1-a)\mathfrak m_j|^2},\\[3pt]
 \|\widetilde{\bG}_a^{(i)}\bu\|^2
 &\le C\left(1+
    \left\|\frac aN\sum_{j\ne i}\bx_j
        \frac{\bx_j^\top\widetilde{\bG}_a^{(i)}\bu}
             {1+(1-a)\mathfrak m_j}\right\|^2\right)\\
 &\le C+\frac{Ca^2\|\bK\|}{N}
      \sum_{j\ne i}\frac{|\bx_j^\top\widetilde{\bG}_a^{(i)}\bu|^2}
                         {|1+(1-a)\mathfrak m_j|^2}.
 \end{aligned}
\end{equation}
Multiplying the second estimate in \eqref{eq:refresh-column-ward} by
$(1-a)\Impart m_{\emp}(z)$ and applying the first gives, at the left
limit and with $\eta_a=\eta+(1-a)\Impart m_{\emp}(z)$,
\[
 \eta_a\|\widetilde{\bG}_{a-}^{(i)}\bu\|^2
 \le C(1-a)\Impart m_{\emp}(z)
    +C(1+a\|\bK(a-)\|)\Impart(\bu^\top\widetilde{\bG}_{a-}^{(i)}\bu).
\]
For $a_0<a\le1\wedge a_\ast$, the stopping condition and
\eqref{B:eq-imM} give
\[
 \Impart(\bu^\top\widetilde{\bG}_{a-}\bu)
 \le \bu^\top(\Impart\bM_{\emp})\bu+|F_{a-}|
 \le C\Impart m_{\emp}(z)+N^{\epsilon/4}\Psi(z)
 \le C\Impart m_{\emp}(z),
\]
since $N\eta\Impart m_{\emp}(z)\ge N^\epsilon$ implies
$\Psi(z)\le2N^{-\epsilon/2}\Impart m_{\emp}(z)$.
The deletion formula and \eqref{ss:linear} give
\[
 \big|\bu^\top(\widetilde{\bG}_{a-}^{(i)}-\widetilde{\bG}_{a-})\bu\big|
 =\frac{a|\bx_i(a-)^\top\widetilde{\bG}_{a-}^{(i)}\bu|^2}
        {N|d_i(\bx_i(a-))|}
 \prec\frac aN\|\widetilde{\bG}_{a-}^{(i)}\bu\|^2.
\]
Using $\|\bK(a-)\|\prec1$ and $N\eta_a\ge N^{\epsilon_0}$, we obtain
\begin{equation}\label{sa:refresh-ward}
 \begin{gathered}
 \|\widetilde{\bG}_{a-}^{(i)}\bu\|^2
 \le O_\prec\!\left(\frac{\Impart m_{\emp}(z)}{\eta_a}\right)
    +O_\prec\!\left(\frac{a}{N\eta_a}\right)
 \|\widetilde{\bG}_{a-}^{(i)}\bu\|^2
 \prec \frac{\Impart m_{\emp}(z)}{\eta_a},\qquad a_0<a\le1\wedge a_\ast .
 \end{gathered}
\end{equation}
Applying \eqref{ss:linear} at the left limit gives
\begin{equation}\label{eq:refresh-projection}
 |\bx_i(a-)^\top\widetilde{\bG}_{a-}^{(i)}\bu|^2+
 \big(\E_i'|{\bx_i'}^\top\widetilde{\bG}_{a-}^{(i)}\bu|^{2p}\big)^{1/p}
 \prec\frac{\Impart m_{\emp}(z)}{\eta_a},\qquad p\ge1\ \text{fixed}.
\end{equation}

For the drift, differentiating \eqref{eq:refresh-source} at fixed observations
and using $\widetilde{\bG}_a\bx_i=(1+(1-a)\mathfrak m_i)
\widetilde{\bG}_a^{(i)}\bx_i/d_i(\bx_i)$ gives
\begin{equation}\label{eq:refresh-derivative}
 \partial_a F_a=\bu^\top\widetilde{\bG}_a\bT\widetilde{\bG}_a\bu
  -\frac1N\sum_i\frac{(1+\mathfrak m_i)(\bx_i^\top\widetilde{\bG}_a^{(i)}\bu)^2}
                         {d_i(\bx_i)^2}.
\end{equation}
Using $d_i(\bx)-(1+\mathfrak m_i)=a(h_i(\bx)-\mathfrak m_i)$
and $\E_i'[\bx_i'{\bx_i'}^\top]=\bC_i$, we obtain
\begin{equation}\label{sa:refresh-generator}
 \begin{aligned}
 b_a={}&\frac1N\sum_i
 \frac{\bu^\top(\widetilde{\bG}_a\bC_i\widetilde{\bG}_a-
             \widetilde{\bG}_a^{(i)}\bC_i\widetilde{\bG}_a^{(i)})\bu}{1+\mathfrak m_i}
 +\frac aN\sum_i\frac{(h_i(\bx_i)-\mathfrak m_i)(\bx_i^\top\widetilde{\bG}_a^{(i)}\bu)^2}
                            {d_i(\bx_i)^2}\\
 &+\frac aN\sum_i\E_i'\frac{(h_i(\bx_i')-\mathfrak m_i)({\bx_i'}^\top\widetilde{\bG}_a^{(i)}\bu)^2}
                         {(1+\mathfrak m_i)d_i(\bx_i')}.
 \end{aligned}
\end{equation}
For the second sum, \eqref{eq:refresh-projection} gives
\[
 \frac{|h_i(\bx_i)-\mathfrak m_i|\,
       |\bx_i^\top\widetilde{\bG}_a^{(i)}\bu|^2}{|d_i(\bx_i)|^2}
 \prec \Psi\,\frac{\Impart m_{\emp}(z)}{\eta_a}.
\]
For the third sum, H\"older's inequality and \eqref{eq:refresh-projection} give
\[
 \begin{aligned}
 &\left|\E_i'\frac{(h_i(\bx_i')-\mathfrak m_i)
              ({\bx_i'}^\top\widetilde{\bG}_a^{(i)}\bu)^2}
              {(1+\mathfrak m_i)d_i(\bx_i')}\right|\\
 &\quad\le \frac{1}{|1+\mathfrak m_i|}
    \bigl(\E_i'|h_i(\bx_i')-\mathfrak m_i|^3\bigr)^{1/3}
    \bigl(\E_i'|{\bx_i'}^\top\widetilde{\bG}_a^{(i)}\bu|^6\bigr)^{1/3}
    \bigl(\E_i'|d_i(\bx_i')|^{-3}\bigr)^{1/3}
 \prec \Psi\,\frac{\Impart m_{\emp}(z)}{\eta_a}.
 \end{aligned}
\]
For the first sum, the same rank-one identity together with
\eqref{ss:linear}--\eqref{ss:normmoments} and
\eqref{sa:refresh-ward}--\eqref{eq:refresh-projection} gives
\[
 \begin{aligned}
 &\bu^\top(\widetilde{\bG}_a\bC_i\widetilde{\bG}_a-
 \widetilde{\bG}_a^{(i)}\bC_i\widetilde{\bG}_a^{(i)})\bu\\
 &\quad=-\frac{2a(\bx_i^\top\widetilde{\bG}_a^{(i)}\bu)
                  (\bx_i^\top\widetilde{\bG}_a^{(i)}\bC_i\widetilde{\bG}_a^{(i)}\bu)}
                 {N d_i(\bx_i)}
        +\frac{a^2(\bx_i^\top\widetilde{\bG}_a^{(i)}\bu)^2
                  (\bx_i^\top\widetilde{\bG}_a^{(i)}\bC_i\widetilde{\bG}_a^{(i)}\bx_i)}
                 {N^2 d_i(\bx_i)^2}\\
 &\quad=O_\prec\!\left(\frac{a\Impart m_{\emp}(z)}{N\eta\eta_a}\right)
       +O_\prec\!\left(\frac{a^2\Psi^2\Impart m_{\emp}(z)}{\eta_a}\right).
 \end{aligned}
\]
As $(N\eta)^{-1}\le\Psi\le1$, \eqref{sa:refresh-generator} yields
\[
 |b_a|\prec\frac{a\Psi\Impart m_{\emp}(z)}{\eta_a},
 \qquad
 \int_{a_0}^{1\wedge a_\ast}|b_a|\dd a
 \prec\Psi\log\!\left(1+\frac{\Impart m_{\emp}(z)}{\eta}\right)\prec\Psi .
\]

At a replacement of the $i$th observation, $J_a-J_{a-}=\Delta_i(a,\bx_i(a))$,
and for every fixed $p\ge2$, the maximal inequality of
Marinelli and R{\"o}ckner~\cite[Theorem~3.2]{MarinelliRockner2014} and \eqref{eq:refresh-projection} give
\begin{equation}\label{sa:refresh-comp}
 \begin{aligned}
 \E\!\left[\sup_{a_0\le a\le1}|J_{a\wedge a_\ast}|^p
       \,\middle|\,\cE\right]
 &\le C_p\,\E\!\left[\mathcal A_2(1)^{p/2}+\mathcal A_p(1)
       \,\middle|\,\cE\right],\\
 \mathcal A_p(1)
 :=\int_{a_0}^{1\wedge a_\ast}\sum_i
       \E_i'|\Delta_i(a,\bx_i')|^p\,\frac{\dd a}{a}
 &\prec N^{1-p}\int_0^1
       \frac{a^{p-1}\{\Impart m_{\emp}(z)\}^p}{\eta_a^p}\,\dd a\\
 &\le C_p\left(\frac{\Impart m_{\emp}(z)}{N\eta}\right)^{p-1}
 \le C_p\Psi^{2p-2}.
 \end{aligned}
\end{equation}
By the resolvent bound following \eqref{eq:refresh-source},
$|\Delta_i(a,\bx)|\le2/\eta$ for every $\bx\in\R^n$. Hence
\[
 \frac{\mathcal A_p(1)}{\Psi^p}
 \le N\left(\frac{2}{\eta\Psi}\right)^p\log(1/a_0)
 \le 2^pN^{p+1}\log(1/a_0).
\]
By \eqref{sa:refresh-comp} and $\Psi\le1$, we have
$\mathcal A_p(1)/\Psi^p\prec1$, and thus, for fixed $r\ge1$ and $\xi>0$,
\[
 \E\!\left[\left(\frac{\mathcal A_p(1)}{\Psi^p}\right)^r\right]
 \le N^\xi+\bigl[2^pN^{p+1}\log(1/a_0)\bigr]^r
       \Prob\!\left(\frac{\mathcal A_p(1)}{\Psi^p}>N^{\xi/r}\right)
 \le C_{p,r,\xi}N^\xi .
\]
As $\Psi$ is $\cE$-measurable, Markov's inequality and
\eqref{sa:refresh-comp} give, for every $\delta>0$,
\[
 \begin{aligned}
 \Prob\!\left(\sup_{a_0\le a\le1}|J_{a\wedge a_\ast}|>N^\delta\Psi\right)
 &\le C_pN^{-p\delta}\E\!\left[
       \left(\frac{\mathcal A_2(1)}{\Psi^2}\right)^{p/2}
       +\frac{\mathcal A_p(1)}{\Psi^p}\right]\\
 &\le C_{p,\xi}N^{-p\delta+\xi},
 \end{aligned}
\]
and taking $p$ arbitrarily large gives $\sup_{a_0\le a\le1}|J_{a\wedge a_\ast}|\prec\Psi$.
\end{proof}

\subsection{Proof of the anisotropic local law}\label{sa:refreshdrift}

\begin{proof}[Proof of \eqref{eq:anisotropiclaw}]
Fix $0<\epsilon<1$ and a real $\cE$-measurable unit vector $\bu$,
and suppose first that $N\eta\Impart m_{\emp}(z)\ge N^\epsilon$.
Lemma~\ref{ss:moments}(ii) and \eqref{eq:refresh-source} give
$\|\widetilde{\bG}_{a_0}^{-1}-\bM_{\emp}^{-1}\|\prec a_0$,
hence $|F_{a_0}|\prec a_0$ by \eqref{sa:geometry}.
Equation~\eqref{eq:refresh-decomposition} and Lemma~\ref{lem:refresh-drift} give
\[
 \sup_{a_0\le a\le1}|F_{a\wedge a_\ast}|
 \le |F_{a_0}|+\int_{a_0}^{1\wedge a_\ast}|b_a|\,\dd a
      +\sup_{a_0\le a\le1}|J_{a\wedge a_\ast}|\prec\Psi(z).
\]
If $a_\ast\le1$, then $|F_{a_\ast}|\ge N^{\epsilon/4}\Psi(z)$,
so that $a_\ast>1$ with high probability and $|F_1|\prec\Psi(z)$.
Given $\cE$, $F_1$ has the law of $\bu^\top(\bR(z)-\bM_{\emp}(z))\bu$,
which gives $|\bu^\top(\bR(z)-\bM_{\emp}(z))\bu|\prec\Psi(z)$.

Suppose next that $N\eta\Impart m_{\emp}(z)<N^\epsilon$,
while $\Impart m_{\emp}(E+\ii\eta_0)\ge c$ by \eqref{ss:edgegeometry}.
Since $h\mapsto h\Impart m_{\emp}(E+\ii h)$ is continuous and nondecreasing
by Lemma~\ref{ss:herglotz}, take $\eta'$ to be the first height above
$\eta$ at which $N\eta'\Impart m_{\emp}(z')=N^\epsilon$, where $z'=E+\ii\eta'$,
and this height is fixed given $\cE$. The bound just proved at $z'$ and
\eqref{B:eq-imM} give
\[
 \Impart(\bu^\top\bR(z')\bu)
 \prec \Impart m_{\emp}(z')+\Psi(z')\le C\Impart m_{\emp}(z').
\]
Applying Lemma~\ref{ss:herglotz} separately to $\bu^\top\bR\bu$ and
$\bu^\top\bM_{\emp}\bu$ yields
\[
 \begin{aligned}
 |\bu^\top(\bR(z)-\bM_{\emp}(z))\bu|
 &\le |\bu^\top(\bR(z')-\bM_{\emp}(z'))\bu|
 +\frac{\eta'-\eta}{\eta}\,\Impart\{\bu^\top(\bR(z')+\bM_{\emp}(z'))\bu\}\\
 &\prec \Psi(z')+\frac{\eta'}{\eta}\Impart m_{\emp}(z')
 =\frac{N^{\epsilon/2}+1}{N\eta'}+\frac{N^\epsilon}{N\eta}
 \le\frac{3N^\epsilon}{N\eta}.
 \end{aligned}
\]
Since $(N\eta)^{-1}\le\Psi(z)$ and $\epsilon$ is arbitrarily small,
the desired bound follows. Since both matrices are symmetric under
transposition, \eqref{eq:anisotropiclaw} follows by polarization.
\end{proof}

After deleting the observations indexed by $\mathcal T$, we apply the
preceding proof to the remaining observations with the same normalization $1/N$.
By \eqref{eq:centerdeletion}, for each fixed $k$ and all $\cE$-measurable
unit vectors $\bu,\bv$, we obtain in a common edge neighborhood
\begin{equation}\label{eq:anisotropic-minors}
 \max_{|\mathcal T|\le k}
 \big|\bu^*(\bR^{(\mathcal T)}(z)-\bM_{\emp}(z))\bv\big|
 \prec \Psi(z).
\end{equation}

\section{Eigenvalue rigidity}\label{sec:rigidityproof}\label{ss:outliers}

\begin{proof}[Proof of Lemma~\ref{lem:rigidity}]
To exclude eigenvalues above $\Lemp+N^{-2/3+\epsilon}$ for sufficiently
small fixed $\epsilon>0$, take $\eta=N^{-2/3-\epsilon/4}$ and
$\epsilon_0<1/3-\epsilon/4$. Then \eqref{ss:edgegeometry} and
\eqref{eq:averagedlaw-exterior} with $\bB=\bI_n$ give
\[
 N\eta\,\Impart m_R(E+\ii\eta)\prec N^{-\epsilon/4},
 \qquad N^{-2/3+\epsilon}\le E-\Lemp\le r.
\]
Keep $\eta=N^{-2/3-\epsilon/4}$ fixed and increase $E$ from $\Lemp+r/2$
to $C+(\log N)^2$. At the left endpoint, \eqref{eq:averagedlaw} with
$\bB=\bI_n,\bSigma$ gives
\[
 |m_R-m_{\emp}|+|s_R-s_{\emp}|\prec (N\eta)^{-1}.
\]
On compact subintervals of $[\Lemp+r/2,\infty)$, the proof of
Lemma~\ref{lem:right-edge-identification} bounds the denominators in
\eqref{eq:scalarreduction} and $|\partial_s\Upsilon(s_{\emp}(z),z)|$
away from zero. For large $E$, \eqref{eq:scalarreduction} gives
$\bM_{\emp}(z)=-z^{-1}\bI_n+O(E^{-2})$ and
$\partial_s\Upsilon(s_{\emp}(z),z)=1+O(E^{-2})$, so these bounds are
uniform throughout the interval.

Up to the first $E$ at which the sum of the two trace errors reaches
$N^{-\epsilon_0/8}$, the proof of \eqref{sa:auxaverage} at $a=1$,
using \eqref{eq:conditionalqfc} and \eqref{sa:frobward}, bounds the
residuals by $O_\prec((N\eta)^{-1/2})$ on a fine grid in $E$.
Linear stability gives the same bound for the trace errors, and
continuity extends it throughout the interval. Since
$\Impart m_{\emp}(z)\le C_r\eta$, the proof of \eqref{eq:foldresidual}
with $\Lambda=(N\eta)^{-1/2}$ and linear stability now give, uniformly in $E$,
\[
 N\eta\,\Impart m_R(E+\ii\eta)
 \prec N\eta^2+\eta+(N\eta)^{-1/2}
 \le C N^{-\epsilon/4}
\]
for sufficiently small fixed $\epsilon>0$.
At $E=\lambda_j$,
\[
 N\eta\,\Impart m_R(\lambda_j+\ii\eta)
 =1+\sum_{\ell\ne j}\frac{\eta^2}{(\lambda_\ell-\lambda_j)^2+\eta^2}\ge1.
\]
The uniform upper bounds exclude eigenvalues in both intervals, and
Lemma~\ref{ss:moments}(ii) excludes eigenvalues above $C+(\log N)^2$, so
for every fixed $\epsilon>0$ we have with high probability
\begin{equation}\label{eq:top-edge-upper}
 \lambda_1\le\Lemp+N^{-2/3+\epsilon}.
\end{equation}

Conditionally on $\cE$, the averaged local law \eqref{eq:averagedlaw} with
$\bB=\bI_n$ gives $|m_R-m_{\emp}|\prec(N\eta)^{-1}$ down to
$\eta=N^{-1+\delta}$ for every sufficiently small fixed $\delta>0$.
Together with $\Impart m_{\emp}\le C$ from \eqref{ss:edgegeometry}, this
bound allows us to apply the smoothing argument of
Pillai and Yin~\cite[Section~8.1, proof of (8.6)]{PillaiYin2014} to obtain, for
sufficiently small fixed $r>0$,
\[
 \sup_{\Lemp-r\le E_1\le E_2\le\Lemp+r}
 \left|\#\{j:E_1\le\lambda_j<E_2\}-N\mu_{\emp}([E_1,E_2))\right|\prec1.
\]
At $E_2=\Lemp+r$, \eqref{eq:top-edge-upper} gives $\lambda_1<E_2$ with
high probability, and $\mu_{\emp}([E_2,\infty))=0$ by the definition of
$\Lemp$. Writing $n_{\emp}(E)=\mu_{\emp}([E,\infty))$ and setting $E_1=E$,
we obtain
\begin{equation}\label{ss:sharpcount}
 \sup_{|E-\Lemp|\le r}
 \left|\#\{j:\lambda_j\ge E\}-N n_{\emp}(E)\right|\prec1 .
\end{equation}

For $h=\lceil N^\delta\rceil$ with fixed $\delta>0$ sufficiently small,
applying \eqref{ss:sharpcount} at $q_{k+h}$ and using $N n_{\emp}(q_j)=j-1/2$
gives $\lambda_k\ge q_{k+h}$ with high probability for $1\le k\le c_*N$.
For $2h\le k\le c_*N$ the same estimate at $q_{k-h}$ gives
$\lambda_k\le q_{k-h}$, while for $k<2h$ we use
$\lambda_k\le\Lemp+N^{-2/3+\delta}$ from \eqref{eq:top-edge-upper}.
Proposition~\ref{prop:empedge} gives $q_j-q_{j+1}\asymp N^{-2/3}j^{-1/3}$
and $\Lemp-q_j\asymp(j/N)^{2/3}$ for $j\le 2c_*N$ with $c_*>0$
sufficiently small, so \eqref{eq:rigidity} follows by taking $\delta$
arbitrarily small.
\end{proof}

\section{Edge universality}\label{sec:comparison}\label{se:twsec}

The Ornstein--Uhlenbeck flow preserves the conditional second moments
$\bC_i$, and Lemma~\ref{lem:tw-flow} compares the smoothed counts at
the fixed edge $\Lemp$. Lemma~\ref{lem:tw-transports} compares these
counts along Paths~I and~II in \eqref{eq:noisepaths}, using the edge and
scaling factor of each profile. At the common endpoint of Paths~II and~III,
Lemma~\ref{lem:tw-endpoint} couples the leading eigenvalues to those
of a white Wishart matrix.

\subsection{The Ornstein--Uhlenbeck flow}\label{sec:ouflow}

Take independent Rademacher signs $\varepsilon_i$, independent of
the observations, and let $\widetilde{\bx}_i=\varepsilon_i\bx_i$.
The sign change preserves $\bx_i\bx_i^\top$ and $\|\bx_i\|^2$, hence
also $\bK$ and the length label $\cE_i$ of each observation. Since $\E\varepsilon_i=0$,
\[
\begin{aligned}
 \E[\widetilde{\bx}_i\mid\cE] &= 0,\qquad
 \E[\widetilde{\bx}_i\widetilde{\bx}_i^\top\mid\cE]
 = \E[\bx_i\bx_i^\top\mid\cE]=\bC_i.
\end{aligned}
\]
Starting from these observations, consider the flow
\[
 \dd\widetilde{\bx}_i(t)
 =-\tfrac12\widetilde{\bx}_i(t)\dd t
   +\bC_i^{1/2}\dd\boldsymbol{\mathcal B}_i(t),
 \qquad \widetilde{\bx}_i(0)=\widetilde{\bx}_i,
\]
where the $\boldsymbol{\mathcal B}_i$ are independent standard Brownian
motions in $\R^n$ independent of the observations and signs, so that for each fixed $t\ge0$ we have
\begin{equation}\label{eq:ou-representation}
 \widetilde{\bx}_i(t)\overset{\mathrm d}{=}
 e^{-t/2}\widetilde{\bx}_i(0)
 +\sqrt{1-e^{-t}}\,\bC_i^{1/2}\mathbf g_i
\end{equation}
jointly in $i$ conditionally on $\cE$. The $\mathbf g_i$ are independent
standard Gaussian vectors in $\R^n$, independent of the initial
observations and signs. Given $\cE$, the observations
$\widetilde{\bx}_i(t)$ remain independent
and centered, and
$\E\{\widetilde{\bx}_i(t)\widetilde{\bx}_i(t)^\top\mid\cE\}=\bC_i$.
Hence $\bM_{\emp}$, $\Lemp$ and $\gamma_{\emp}$ are constant along the flow.
The sample covariance matrix at time $t$ and its resolvent are
$\bK_t=N^{-1}\sum_i\widetilde{\bx}_i(t)\widetilde{\bx}_i(t)^\top$ and
$\bR_t(z)=(\bK_t-z\bI_n)^{-1}$, with $\bK_0=\bK$.

Along the flow, $\E_i$ denotes the conditional expectation given
$\cE$ and $(\widetilde{\bx}_j(t))_{j\ne i}$.

\begin{lemma}\label{ss:gaussianmoments}
For each fixed $t\ge0$, the conditional bounds \eqref{eq:conditionalqfc} and
\eqref{ss:linear}--\eqref{ss:normmoments} hold for $\widetilde{\bx}_i(t)$.
Moreover, $\|\bK_t\|\prec1$ and, for a sufficiently large $C_1$,
$\max_i\|\widetilde{\bx}_i(t)\|\le C_1\sqrt N$ with high probability.
Truncating the observations $\widetilde{\bx}_i(t)$ at $C_1\sqrt N$ changes their conditional second
moments by $O_\prec(N^{-D})$ in operator norm, uniformly in $i$, for every
fixed $D>0$. All bounds are uniform in the choice of $t$.
\end{lemma}

By Lemma~\ref{ss:gaussianmoments} and the stability estimates in
Section~\ref{ss:centerproof}, truncation changes $\Lemp$ and $\bM_{\emp}(z)$
by $O_\prec(N^{-D})$ for every fixed $D>0$, uniformly in
$z\in\mathcal D_{\emp}(\epsilon_0)$.
The proofs of Theorem~\ref{thm:local} and Lemma~\ref{lem:rigidity} thus give
the same local laws and rigidity for $\bK_t$ with the original random
equivalent, uniformly in the choice of fixed $t$.

\subsection{Comparison along the flow}\label{sc:section}

We compare the joint laws of the largest $k$ eigenvalues at times $0$ and
$T=N^{-1/3+\omega}$ through smoothed counts above fixed thresholds
$u_1,\ldots,u_k\in\R$ on the Tracy--Widom scale, where $k\ge1$ is fixed,
$\omega>4\nu>0$ and $\omega+4\nu<1/6$. The spectral location of a
threshold $u$, the common upper cutoff and the smoothing width are
\begin{equation}\label{eq:edge-count-window}
 E(u)=\Lemp+\frac{u}{\gamma_{\emp}N^{2/3}},\qquad
 U=E(N^{\nu/4}),\qquad
 \eta=\frac{N^{-\nu}}{\gamma_{\emp}N^{2/3}}.
\end{equation}
For $\epsilon_0<1/3-\nu$, each interval $[E(u_r),U]+\ii\eta$ lies in
$\mathcal D_{\emp}(\epsilon_0)$, and we let $z_\ell$ range over
$E(u_r)\pm\ii\eta$ $(1\le r\le k)$ and $U\pm\ii\eta$, so that
$|\Repart z_\ell-\Lemp|\le CN^{-2/3+\nu/4}$ and $|\Impart z_\ell|=\eta$.

On $\cE^\ast$, consider the observations $\widetilde{\bx}_i$ at a fixed time
$t\in[0,T]$. All fixed-time estimates below are uniform in the choice of $t$.
Let $\lambda_1\ge\cdots\ge\lambda_n$ be the eigenvalues of $\bK_t$, and let a superscript $(\mathcal T)$
denote deletion as in Definition~\ref{def:column-deletion} with the
endpoints and $\eta$ held fixed.

With $\psi=N^{-1/3+\nu}$, the Ward identity and estimates
\eqref{ss:normmoments} and \eqref{ss:finedeletion} give, for
$|\mathcal T|=O(1)$ and $j\in\mathcal T$,
\begin{equation}\label{sc:basic}
 \begin{gathered}
 \bigl\|\frac{1}{N}\bR_t^{(\mathcal T)}(z_\ell)\bigr\|_{\Frob}\prec\psi,\quad
 \bigl\|\frac{1}{N}\bR_t^{(\mathcal T)}(z_\ell)\widetilde{\bx}_j\bigr\|\prec\psi, \quad
 \bigl\|\frac{1}{N}\bigl(\bR_t^{(\mathcal T)}(z_\ell)
   -\bR_t^{(\mathcal T\setminus\{j\})}(z_\ell)\bigr)\bigr\|_1\prec\psi^2 .
 \end{gathered}
\end{equation}

Let $\bDelta_i^\ell=\bR_t^{(i)}(z_\ell)-\bM_{\emp}(z_\ell)$, and
for a four-index array $H=(H_{abcd})$ and $n\times n$ matrices $\bA,\bB$,
write $H(\bA,\bB)=\sum_{a,b,c,d}H_{abcd}A_{ab}B_{cd}$ and let $K_H$ be
the largest operator norm among the three $n^2\times n^2$ matrices obtained
by grouping the indices of $H$ into a row pair and a column pair.

\begin{lemma}\label{sc:response}
Let $H_i$ be completely symmetric $\cE$-measurable arrays with
$K_{H_i}\prec1$, and let $W_i\prec1$ be weights with $|W_i|\le N^C$
such that, for every $j\ne i$, there exists $W_i^{(j)}\prec1$ with
$|W_i^{(j)}|\le N^C$, measurable with respect to $\cE$ and the observations
other than $j$, such that $W_i-W_i^{(j)}\prec\psi$. Then, uniformly in $i$, $\ell$ and $m$,
\begin{equation}\label{sc:responsebound}
 \left|\E_{\cE}\{W_iH_i(\bDelta_i^\ell,\bDelta_i^m)\}\right|
       \prec N^{7/6+4\nu}.
\end{equation}
\end{lemma}

\begin{proof}
To take the conditional expectation over the $j$th observation with
$j\ne i$, we delete it from $\bR_t^{(i)}$. By Lemma~\ref{ss:gaussianmoments},
\eqref{sc:basic} and \eqref{eq:averagedlaw} with $\bB=\bC_j$,
\begin{subequations}
\begin{equation}\label{sc:column-weight}
 P_{j\ell}^{(i)}
 :=\left(1+\frac1N\widetilde{\bx}_j^\top\bR_t^{(ij)}(z_\ell)
                         \widetilde{\bx}_j\right)^{-1}
 =\frac{1}{1+\mathfrak m_j(z_\ell)}+O_\prec(\psi),
\end{equation}
where $\mathfrak m_j(z)=N^{-1}\Tr\{\bC_j\bM_{\emp}(z)\}$ as in
Section~\ref{B:ss-interp}.
The resolvent identity and the rank-one deletion formula give
\begin{equation}\label{sc:oneexpansion}
 \begin{aligned}
 \bDelta_i^\ell={}
 &\bM_{\emp}(z_\ell)\left(z_\ell\bI_n+\bM_{\emp}(z_\ell)^{-1}
       -\frac1N\sum_{j\ne i}P_{j\ell}^{(i)}\bC_j\right)\bR_t^{(i)}(z_\ell)\\
 &-\frac1N\sum_{j\ne i}P_{j\ell}^{(i)}
      \bM_{\emp}(z_\ell)(\widetilde{\bx}_j\widetilde{\bx}_j^\top-\bC_j)
      \bR_t^{(ij)}(z_\ell)\\
 &-\frac1N\sum_{j\ne i}P_{j\ell}^{(i)}\bM_{\emp}(z_\ell)\bC_j
                 \bigl(\bR_t^{(ij)}(z_\ell)-\bR_t^{(i)}(z_\ell)\bigr).
 \end{aligned}
\end{equation}
\end{subequations}
By \eqref{eq:empcenter} and \eqref{sc:basic},
\[
 \begin{aligned}
 \left\|z_\ell\bI_n+\bM_{\emp}(z_\ell)^{-1}
       -\frac1N\sum_{j\ne i}P_{j\ell}^{(i)}\bC_j\right\|&\prec\psi,\\
 \left\|\bM_{\emp}(z_\ell)\left(z_\ell\bI_n+\bM_{\emp}(z_\ell)^{-1}
       -\frac1N\sum_{j\ne i}P_{j\ell}^{(i)}\bC_j\right)
       \bR_t^{(i)}(z_\ell)\right\|_{\Frob}
       &\prec\psi\,\|\bR_t^{(i)}(z_\ell)\|_{\Frob}\prec N\psi^2.
 \end{aligned}
\]
The last term in \eqref{sc:oneexpansion} has the same Frobenius bound
by \eqref{sc:basic}. Since $|W_i|K_{H_i}\prec1$ and
$\|\bDelta_i^m\|_{\Frob}\prec N\psi$, the first and last terms contribute
$O_\prec((N\psi^2)(N\psi))=O_\prec(N^2\psi^3)$ to
$W_iH_i(\bDelta_i^\ell,\bDelta_i^m)$.

For each $j\ne i$ in the second term of \eqref{sc:oneexpansion}, we expand
the second argument of $H_i$ as
\[
 \bDelta_i^m
 =\bR_t^{(ij)}(z_m)-\bM_{\emp}(z_m)
 -\frac{P_{jm}^{(i)}}{N}\,
    \bR_t^{(ij)}(z_m)\widetilde{\bx}_j\widetilde{\bx}_j^\top
    \bR_t^{(ij)}(z_m).
\]
Substituting this expansion into the second term of \eqref{sc:oneexpansion} gives
\begin{equation}\label{sc:twosums}
 \begin{aligned}
 W_i H_i(\bDelta_i^\ell,\bDelta_i^m)
   ={}&-\frac1N\sum_{j\ne i}W_iP_{j\ell}^{(i)}\Xi_{ij}
      +\frac1{N^2}\sum_{j\ne i}W_iP_{j\ell}^{(i)}P_{jm}^{(i)}\Xi'_{ij}
      +O_\prec(N^2\psi^3),\\
 \Xi_{ij}={}&H_i\bigl(\bM_{\emp}(z_\ell)
       (\widetilde{\bx}_j\widetilde{\bx}_j^\top-\bC_j)\bR_t^{(ij)}(z_\ell),
       \bR_t^{(ij)}(z_m)-\bM_{\emp}(z_m)\bigr),\\
 \Xi'_{ij}={}&H_i\bigl(\bM_{\emp}(z_\ell)
       (\widetilde{\bx}_j\widetilde{\bx}_j^\top-\bC_j)\bR_t^{(ij)}(z_\ell),
       \bR_t^{(ij)}(z_m)\widetilde{\bx}_j\widetilde{\bx}_j^\top
       \bR_t^{(ij)}(z_m)\bigr).
 \end{aligned}
\end{equation}
Taking $\E_j$ in the definition of $\Xi_{ij}$
and using Lemma~\ref{ss:gaussianmoments} and \eqref{sc:basic}, we obtain
\begin{equation}\label{sc:linearcentering}
 \begin{aligned}
 \E_j\Xi_{ij}
 &=H_i\bigl(\bM_{\emp}(z_\ell)
      (\E_j[\widetilde{\bx}_j\widetilde{\bx}_j^\top]-\bC_j)
      \bR_t^{(ij)}(z_\ell),\,\bR_t^{(ij)}(z_m)-\bM_{\emp}(z_m)\bigr)=0,\\
 |\Xi_{ij}|
 &\prec \|\bR_t^{(ij)}(z_\ell)\|\,
        \|\bR_t^{(ij)}(z_m)-\bM_{\emp}(z_m)\|_{\Frob}
 \prec \eta^{-1}N\psi\prec N^2\psi^2 .
 \end{aligned}
\end{equation}

Let $\kappa_j$ denote the conditional fourth cumulant tensor of
$\widetilde{\bx}_j$ given $\cE$.
Expanding the conditional fourth moment in $\E_j\Xi'_{ij}$ gives
\[
 \begin{aligned}
 &\E_j\bigl[(\widetilde x_{j,a}\widetilde x_{j,b}-(\bC_j)_{ab})
                 \widetilde x_{j,c}\widetilde x_{j,d}\bigr]\\
 &\quad=\E_j[\widetilde x_{j,a}\widetilde x_{j,b}
              \widetilde x_{j,c}\widetilde x_{j,d}]
         -(\bC_j)_{ab}\E_j[\widetilde x_{j,c}\widetilde x_{j,d}]\\
 &\quad=(\kappa_j)_{abcd}
     +\bigl[(\bC_j)_{ab}(\bC_j)_{cd}+(\bC_j)_{ac}(\bC_j)_{bd}
                         +(\bC_j)_{ad}(\bC_j)_{bc}\bigr]
     -(\bC_j)_{ab}(\bC_j)_{cd}\\
 &\quad=(\kappa_j)_{abcd}
      +(\bC_j)_{ac}(\bC_j)_{bd}+(\bC_j)_{ad}(\bC_j)_{bc}.
 \end{aligned}
\]
By symmetry of $H_i$, the two cross pairings give
\begin{equation}\label{sc:gaussianpairs}
 \begin{aligned}
 &\left|\sum_{a,b,c,d}\bigl[(H_i)_{abcd}+(H_i)_{abdc}\bigr]\,
       \bigl(\bM_{\emp}(z_\ell)\bC_j\bR_t^{(ij)}(z_m)\bigr)_{ac}
       \bigl(\bR_t^{(ij)}(z_\ell)\bC_j\bR_t^{(ij)}(z_m)\bigr)_{bd}\right|\\
 &\qquad=\left|2H_i\bigl(\bM_{\emp}(z_\ell)\bC_j\bR_t^{(ij)}(z_m),
               \bR_t^{(ij)}(z_\ell)\bC_j\bR_t^{(ij)}(z_m)\bigr)\right|\\
 &\qquad\prec
   \|\bR_t^{(ij)}(z_\ell)\|_{\Frob}\|\bR_t^{(ij)}(z_m)\|
             \|\bR_t^{(ij)}(z_m)\|_{\Frob}
   \prec N^3\psi^3=N^{2+3\nu}.
 \end{aligned}
\end{equation}
For fixed $b,c$, the Cauchy--Schwarz inequality gives
\[
 \begin{aligned}
 &\sum_{a,d}\left|(\kappa_j)_{abcd}
       \sum_e (H_i)_{ebcd}\bigl(\bM_{\emp}(z_\ell)\bigr)_{ea}\right|\\
 &\;\le
   \left(\sum_{a,d}|(\kappa_j)_{abcd}|^2\right)^{1/2}
   \left(\sum_{a,d}\left|\sum_e (H_i)_{ebcd}
                      \bigl(\bM_{\emp}(z_\ell)\bigr)_{ea}\right|^2\right)^{1/2}\\
 &\;\le
   \left(\sum_{a,d}|(\kappa_j)_{abcd}|^2\right)^{1/2}
   \|\bM_{\emp}(z_\ell)\|
   \left(\sum_{e,d}|(H_i)_{ebcd}|^2\right)^{1/2}
 \le K_{\kappa_j}K_{H_i}\|\bM_{\emp}(z_\ell)\|\prec1 ,
 \end{aligned}
\]
and the same bound holds with $b,d$ or $c,d$ fixed.
Diagonalizing $\bK_t^{(ij)}$ and denoting its eigenvalues by $\lambda_b^{(ij)}$,
we apply
$3xyz\le(xy)^{3/2}+(xz)^{3/2}+(yz)^{3/2}$ to the absolute values of the three
resolvent factors to obtain
\[
 \begin{aligned}
 &\left|\E_j\Xi'_{ij}-2H_i\bigl(\bM_{\emp}(z_\ell)\bC_j\bR_t^{(ij)}(z_m),
                        \bR_t^{(ij)}(z_\ell)\bC_j\bR_t^{(ij)}(z_m)\bigr)\right|\\
 &\quad=\left|\sum_{a,b,c,d}
     \frac{(\kappa_j)_{abcd}\sum_e (H_i)_{ebcd}(\bM_{\emp}(z_\ell))_{ea}}
          {(\lambda_b^{(ij)}-z_\ell)(\lambda_c^{(ij)}-z_m)(\lambda_d^{(ij)}-z_m)}
       \right|\\
 &\quad\prec 2\sum_{b,c}
      \frac{1}{|\lambda_b^{(ij)}-z_\ell|^{3/2}|\lambda_c^{(ij)}-z_m|^{3/2}}
     +\sum_{c,d}
      \frac{1}{|\lambda_c^{(ij)}-z_m|^{3/2}|\lambda_d^{(ij)}-z_m|^{3/2}}\\
 &\quad=2\Tr|\bR_t^{(ij)}(z_\ell)|^{3/2}\Tr|\bR_t^{(ij)}(z_m)|^{3/2}
       +\bigl(\Tr|\bR_t^{(ij)}(z_m)|^{3/2}\bigr)^2 .
 \end{aligned}
\]
Uniformly for $\eta\le d\le c$ with $c>0$ sufficiently small,
\eqref{ss:sharpcount} and Proposition~\ref{prop:empedge} give
\[
 \begin{aligned}
 \#\{b:|\lambda_b^{(ij)}-\Repart z_\ell|\le d\}
 &\le 2+\#\{b:|\lambda_b-\Repart z_\ell|\le d\}\\
 &\prec 1+N\mu_{\emp}([\Repart z_\ell-d,\Repart z_\ell+d])\\
 &\prec 1+N\int_{\Repart z_\ell-d}^{\Repart z_\ell+d}
                  \sqrt{(\Lemp-E)_+}\,\dd E\\
 &\lesssim 1+Nd\sqrt{|\Repart z_\ell-\Lemp|+d}
 \lesssim 1+N^{2/3+\nu/8}d+Nd^{3/2}.
 \end{aligned}
\]
Taking $d=2^h\eta$ and summing over $h$, we obtain
\begin{equation}\label{sc:schatten}
 \begin{aligned}
 \Tr|\bR_t^{(ij)}(z_\ell)|^{3/2}
 &\lesssim N+\sum_{\substack{h\ge0\\2^h\eta\le c}}
  \frac{\#\{b:|\lambda_b^{(ij)}-\Repart z_\ell|\le2^h\eta\}}
       {(2^h\eta)^{3/2}}\\
 &\prec N+\sum_{\substack{h\ge0\\2^h\eta\le c}}
   \bigl[(2^h\eta)^{-3/2}+N^{2/3+\nu/8}(2^h\eta)^{-1/2}+N\bigr]\\
 &\lesssim\eta^{-3/2}+N^{2/3+\nu/8}\eta^{-1/2}+N\log N
 \lesssim N^{1+3\nu/2}.
 \end{aligned}
\end{equation}
Combining \eqref{sc:gaussianpairs} and \eqref{sc:schatten} yields
\begin{equation}\label{sc:signedmean}
 |\E_j\Xi'_{ij}|\prec N^3\psi^3+(N^{1+3\nu/2})^2\lesssim N^{2+3\nu}.
\end{equation}
By \eqref{sc:basic} and $\|\widetilde{\bx}_j\|\prec\sqrt N$,
\begin{equation}\label{sc:roughfourth}
 |\Xi'_{ij}|
 \prec \bigl(\sqrt N\,N\psi+N\psi\bigr)(N\psi)^2
 \lesssim N^{7/2}\psi^3 .
\end{equation}

By \eqref{sc:column-weight}, \eqref{sc:linearcentering} and
Lemmas~\ref{ss:resolventidentities} and~\ref{ss:gaussianmoments}, we have
\begin{equation}\label{sc:weighted-linear-mean}
 \begin{aligned}
 \left|\E_j[W_iP_{j\ell}^{(i)}\Xi_{ij}]\right|
 &=\left|\E_j\!\left[\left(W_iP_{j\ell}^{(i)}
             -\frac{W_i^{(j)}}{1+\mathfrak m_j(z_\ell)}\right)\Xi_{ij}\right]\right|\\
 &\le\left(\E_j\left|W_iP_{j\ell}^{(i)}
             -\frac{W_i^{(j)}}{1+\mathfrak m_j(z_\ell)}\right|^2\right)^{1/2}
         \left(\E_j|\Xi_{ij}|^2\right)^{1/2}
 \prec \psi\,N^2\psi^2=N^2\psi^3 .
 \end{aligned}
\end{equation}
Applying \eqref{sc:signedmean} to the first term and
\eqref{sc:roughfourth} to the replacement error gives
\begin{equation}\label{sc:weighted-fourth-mean}
 \begin{aligned}
 \E_j[W_iP_{j\ell}^{(i)}P_{jm}^{(i)}\Xi'_{ij}]
 &=\frac{W_i^{(j)}\,\E_j\Xi'_{ij}}
         {(1+\mathfrak m_j(z_\ell))(1+\mathfrak m_j(z_m))}\\
 &\quad+\E_j\!\left[\left(W_iP_{j\ell}^{(i)}P_{jm}^{(i)}
     -\frac{W_i^{(j)}}{(1+\mathfrak m_j(z_\ell))(1+\mathfrak m_j(z_m))}
                  \right)\Xi'_{ij}\right]\\
 &=O_\prec(N^{2+3\nu})+O_\prec(\psi\,N^{7/2}\psi^3).
 \end{aligned}
\end{equation}
By \eqref{sc:weighted-linear-mean} and \eqref{sc:weighted-fourth-mean}, we have
\[
 \begin{aligned}
 \left|\E_{\cE}\{W_iH_i(\bDelta_i^\ell,\bDelta_i^m)\}\right|
 &\prec N^2\psi^3+\frac{N^{2+3\nu}}{N}
                +\frac{\psi}{N}N^{7/2}\psi^3\\
 &\lesssim N^{1+3\nu}+N^{7/6+4\nu}\lesssim N^{7/6+4\nu}.
 \end{aligned}
\]
\end{proof}

For $0\le t\le T$, define
$\boldsymbol\Theta(t)=(\Theta_1(t),\ldots,\Theta_k(t))$ by
\begin{equation}\label{eq:edge-smoothed-count}
 \Theta_r(t)=\frac1\pi\int_{E(u_r)}^{U}\Impart\Tr\bR_t(x+\ii\eta)\,\dd x,
 \qquad 1\le r\le k.
\end{equation}
Each $\Theta_r(t)$ is the smoothed count of the eigenvalues of $\bK_t$
in $[E(u_r),U]$ at scale $\eta$.
Using Lemma~\ref{sc:response} to bound the fourth cumulant term containing
two resolvent errors in the Ornstein--Uhlenbeck generator expansion, we
obtain the following comparison lemma.

\begin{lemma}\label{lem:tw-flow}
For every $f\in C_b^3(\R^k)$,
\begin{equation}\label{eq:timecomparison}
 |\E_{\cE} f(\boldsymbol\Theta(T))-\E_{\cE} f(\boldsymbol\Theta(0))|
 \prec N^{-1/6+\omega+4\nu}.
\end{equation}
\end{lemma}

\begin{proof}
Along the flow, each observation retains its conditional second moment $\bC_i$,
so the integration limits in \eqref{eq:edge-smoothed-count} are independent of $t$.
With derivatives taken with respect to the $i$th observation, write
\begin{equation}\label{sa:generator}
 \mathcal L_i f=\frac12\Tr(\bC_i\nabla_i^2f)
                 -\frac12\widetilde{\bx}_i^\top\nabla_if,
 \qquad
 \Gamma_i(f,g)=(\nabla_i f)^\top\bC_i\nabla_i g.
\end{equation}
Applying conditional It\^o's formula to $f(\boldsymbol\Theta(t))$
and using the moment bounds on the observations, we obtain
\begin{equation}\label{sa:dynkin}
 \frac{\dd}{\dd t}\E_{\cE} f(\boldsymbol\Theta(t))
 =\sum_{i=1}^N\E_{\cE}\!\left[\E_i\mathcal L_i f(\boldsymbol\Theta(t))\right].
\end{equation}

By \eqref{eq:edge-smoothed-count}, the count difference $\Theta_r-\Theta_r^{(i)}$ equals
\begin{gather}
 \frac1\pi\Impart\int_{E(u_r)}^U
    \Tr\!\left(\bR_t(z)-\bR_t^{(i)}(z)\right)\,\dd x
 =-\frac1\pi\Impart\int_{E(u_r)}^U
    \partial_z\log\!\left(1+\frac{\widetilde{\bx}_i^\top
       \bR_t^{(i)}(z)\widetilde{\bx}_i}{N}\right)\,\dd x \notag\\
 =\frac1\pi\Impart\left[
    \log\!\left(1+\frac{\widetilde{\bx}_i^\top
      \bR_t^{(i)}(E(u_r)+\ii\eta)\widetilde{\bx}_i}{N}\right)
   -\log\!\left(1+\frac{\widetilde{\bx}_i^\top
      \bR_t^{(i)}(U+\ii\eta)\widetilde{\bx}_i}{N}\right)\right],
 \label{sc:logminor}
\end{gather}
where $z=x+\ii\eta$ and the logarithms are taken on the principal branch.

To compute $\E_i\mathcal L_i f(\boldsymbol\Theta)$, we expand
$f(\boldsymbol\Theta)$ to second order in the centered quadratic forms
\[
 \zeta_i^\ell=\frac1N\left\{\widetilde{\bx}_i^\top\bR_t^{(i)}(z_\ell)
   \widetilde{\bx}_i-\Tr\bC_i\bR_t^{(i)}(z_\ell)\right\}.
\]
With $p_{i\ell}=\{1+N^{-1}\Tr\bC_i\bR_t^{(i)}(z_\ell)\}^{-1}$,
writing the imaginary part in \eqref{sc:logminor} as a sum over the
endpoints and their conjugates gives
\[
 \Theta_r=\Theta_{r,i,0}+\sum_\ell c_{r\ell}\log(1+p_{i\ell}\zeta_i^\ell),
 \qquad
 \Theta_{r,i,0}=\Theta_r^{(i)}-\sum_\ell c_{r\ell}\log p_{i\ell},
\]
where $c_{r\ell}$ equals $1/(2\pi\ii)$ at $E(u_r)+\ii\eta$ and
$-1/(2\pi\ii)$ at $U+\ii\eta$, with opposite signs at the conjugate
points and zero elsewhere.

Given $\cE$ and the observations other than the $i$th, $p_{i\ell}$ and $\Theta_{r,i,0}$
are fixed. Expanding $f(\boldsymbol\Theta)$ to second order about the point
where $\zeta_i^\ell=0$ for every $\ell$ gives
\[
 \begin{aligned}
 f(\boldsymbol\Theta)
 ={}&f(\boldsymbol\Theta_{i,0})
     +\sum_{r,\ell}\frac{\partial f}{\partial\Theta_r}(\boldsymbol\Theta_{i,0})
       c_{r\ell}\!\left(p_{i\ell}\zeta_i^\ell-\frac12(p_{i\ell}\zeta_i^\ell)^2\right)\\
 &+\frac12\sum_{r,s,\ell,m}
       \frac{\partial^2 f}{\partial\Theta_r\,\partial\Theta_s}(\boldsymbol\Theta_{i,0})c_{r\ell}c_{sm}
                       p_{i\ell}p_{im}\zeta_i^\ell\zeta_i^m
  +O\!\left(\max_\ell|p_{i\ell}\zeta_i^\ell|^3\right).
 \end{aligned}
\]
By \eqref{sa:generator}, we obtain
\begin{gather}
 \E_i\mathcal L_i\zeta_i^\ell=-\E_i\zeta_i^\ell=0,
 \qquad \Gamma_i(\zeta_i^\ell,\zeta_i^m)
 =\frac4{N^2}\widetilde{\bx}_i^\top\bR_t^{(i)}(z_\ell)\bC_i
                \bR_t^{(i)}(z_m)\widetilde{\bx}_i,
 \label{sc:generatoridentities}\\
 \E_i\mathcal L_i(\zeta_i^\ell\zeta_i^m)
 =-\frac2{N^2}\kappa_i(\bR_t^{(i)}(z_\ell),\bR_t^{(i)}(z_m)).
 \label{sc:quadraticcancel}
\end{gather}
The averaged local law and \eqref{sa:geometry} give $p_{i\ell}\prec1$,
while Lemma~\ref{ss:gaussianmoments} and \eqref{sc:basic} give
$\E_i|\zeta_i^\ell|^p\prec\psi^p$ and $\E_i|\Gamma_i(\zeta_i^\ell,\zeta_i^m)|^p
\prec\psi^{2p}$ for every fixed $p\ge1$.
Since $f\in C_b^3$, the first and second derivative remainders are quadratic
and linear, respectively, when $\max_\ell|p_{i\ell}\zeta_i^\ell|$ is small.
By the moment and polynomial bounds, the complementary event contributes
$O_\prec(N^{-D})$ to the conditional expectation for every fixed $D>0$.
\begin{equation}\label{sc:vectorreduction}
 \begin{split}
 &\E_i\mathcal L_i f(\boldsymbol\Theta)
  =-\frac12\sum_{r,\ell}
        \frac{\partial f}{\partial\Theta_r}(\boldsymbol\Theta_{i,0})c_{r\ell}p_{i\ell}^2
          \E_i\mathcal L_i\big((\zeta_i^\ell)^2\big)\\
 &\qquad+\frac12\sum_{r,s,\ell,m}
        \frac{\partial^2 f}{\partial\Theta_r\,\partial\Theta_s}(\boldsymbol\Theta_{i,0})c_{r\ell}c_{sm}
        p_{i\ell}p_{im}\E_i\mathcal L_i(\zeta_i^\ell\zeta_i^m)
        +O_\prec(\psi^2\cdot\psi+\psi\cdot\psi^2)\\
 &\quad=\frac1{N^2}\sum_r \frac{\partial f}{\partial\Theta_r}(\boldsymbol\Theta_{i,0})
          \sum_\ell c_{r\ell}p_{i\ell}^2
              \kappa_i(\bR_t^{(i)}(z_\ell),\bR_t^{(i)}(z_\ell))\\
 &\qquad-\frac1{N^2}\sum_{r,s}\frac{\partial^2 f}{\partial\Theta_r\,\partial\Theta_s}(\boldsymbol\Theta_{i,0})
          \sum_{\ell,m}c_{r\ell}c_{sm}
              p_{i\ell}p_{im}\kappa_i(\bR_t^{(i)}(z_\ell),\bR_t^{(i)}(z_m))
 +O_\prec(\psi^3).
 \end{split}
\end{equation}

Summing over $i$ in \eqref{sa:dynkin} gives
\begin{equation}\label{eq:tw-generator-bound}
 \left|\frac{\dd}{\dd t}\E_{\cE} f(\boldsymbol\Theta(t))\right|
 \le\frac{C}{N^2}\sum_{i,\ell,m}
 \big|\E_{\cE}\{W_i^{\ell m}\kappa_i(\bR_t^{(i)}(z_\ell),
                              \bR_t^{(i)}(z_m))\}\big|
 +O_\prec(N\psi^3),
\end{equation}
where
\[
 W_i^{\ell m}
 =\one_{\{\ell=m\}}\,p_{i\ell}^2\sum_r c_{r\ell}
   \frac{\partial f}{\partial\Theta_r}(\boldsymbol\Theta_{i,0})
 -p_{i\ell}p_{im}\sum_{r,s}c_{r\ell}c_{sm}
   \frac{\partial^2 f}{\partial\Theta_r\,\partial\Theta_s}(\boldsymbol\Theta_{i,0}),
\]
and each weight is fixed under $\E_i$ and satisfies $W_i^{\ell m}\prec1$.

In \eqref{eq:tw-generator-bound}, expand
\[
 \begin{aligned}
 \kappa_i(\bR_t^{(i)}(z_\ell),\bR_t^{(i)}(z_m))
 ={}&\kappa_i(\bM_{\emp}(z_\ell),\bM_{\emp}(z_m))\\
 &+\big[\kappa_i(\bM_{\emp}(z_\ell),\bDelta_i^m)
       +\kappa_i(\bDelta_i^\ell,\bM_{\emp}(z_m))\big]\\
 &+\kappa_i(\bDelta_i^\ell,\bDelta_i^m).
 \end{aligned}
\]
Lemma~\ref{ss:gaussianmoments} gives $K_{\kappa_i}\prec1$, and
by \eqref{sa:geometry} and \eqref{sc:basic}, the first term and either mixed term satisfy
\begin{equation}\label{eq:tw-cumulant-sums}
 \begin{aligned}
 N^{-2}\sum_i|\E_{\cE}\{W_i^{\ell m}\kappa_i(\bM_{\emp}(z_\ell),\bM_{\emp}(z_m))\}|
       &\prec1,\\
 N^{-2}\sum_i|\E_{\cE}\{W_i^{\ell m}\kappa_i(\bM_{\emp}(z_\ell),\bDelta_i^m)\}|
       &\prec N^{1/2}\psi.
 \end{aligned}
\end{equation}

By \eqref{sc:basic}, \eqref{sc:column-weight} and \eqref{sc:logminor},
deleting the $j$th observation with $j\ne i$ changes $p_{i\ell}$ by $O_\prec(\psi^2)$
and $\Theta_{r,i,0}$ by $O_\prec(\psi)$.
Since $f\in C_b^3$, the resulting weight satisfies
$|W_i^{\ell m}-W_i^{\ell m,(j)}|\prec\psi$, with
$|W_i^{\ell m}|+|W_i^{\ell m,(j)}|\le C\eta^{-2}$.
Lemma~\ref{sc:response} with $H_i=\kappa_i$ gives
\begin{equation}\label{eq:weighteddefect}
 N^{-2}\sum_i|\E_{\cE}\{W_i^{\ell m}\kappa_i(\bDelta_i^\ell,\bDelta_i^m)\}|
       \prec \frac{N}{N^2}N^{7/6+4\nu}=N^{1/6+4\nu}.
\end{equation}

Integrating \eqref{eq:tw-generator-bound} over $[0,T]$ and using
\eqref{eq:tw-cumulant-sums} and \eqref{eq:weighteddefect}, we obtain
\[
 |\E_{\cE} f(\boldsymbol\Theta(T))-\E_{\cE} f(\boldsymbol\Theta(0))|
 \prec T\big(1+N^{1/2}\psi+N^{1/6+4\nu}+N\psi^3\big)
 \lesssim N^{-1/6+\omega+4\nu}=o(1).
\]
\end{proof}

\subsection{Replacement of the Gaussian component}\label{se:transports}

Fix $0<\mathfrak a<\omega$ sufficiently close to $\omega$, and
for $0\le\theta\le1$, define the Gaussian covariances below, where
$(\cdot)_+$ denotes the positive part.
\begin{equation}\label{eq:noisepaths}
 \begin{alignedat}{2}
 &\text{Path I}\qquad &&\bV_i^{(1)}(\theta)=(1-e^{-T})(\bC_i-\theta\bD_i),\\
 &\text{Path II} &&\bV_i^{(2)}(\theta)=(1-e^{-T})\{r_i\bSigma
                     +\theta(N^{-\mathfrak a}\bI_n-\bSigma)_+\},\\
 &\text{Path III} &&\bV_i^{(3)}(\theta)=\bV_i^{(2)}(1)
              -\tfrac14(1-\theta)(1-e^{-T})N^{-\mathfrak a}\bI_n.
 \end{alignedat}
\end{equation}
Path~II starts at the endpoint of Path~I, and Paths~II and~III have the same endpoint.
For $j=1,2,3$, the observation $\by_i=e^{-T/2}\widetilde{\bx}_i(0)
+\bigl(\bV_i^{(j)}(\theta)\bigr)^{1/2}\mathbf g_i$ has conditional second
moment $\bC_i(\theta)=e^{-T}\bC_i+\bV_i^{(j)}(\theta)$.
For this profile let $\bM_\theta$, $m_\theta$, $L_\theta$ and $\gamma_\theta$
be as in Definition~\ref{def:profile-edge} and \eqref{eq:airyscale}, and set
\begin{equation}\label{se:path-matrices}
 \bK_\theta=\frac1N\sum_i\by_i\by_i^\top,\qquad
 \bR_\theta(z)=(\bK_\theta-z\bI_n)^{-1},\qquad
 \bD_i(\theta)=\bC_i(\theta)-r_i\bSigma .
\end{equation}
We use the trace and deletion notation of Definition~\ref{def:column-deletion} for $\bR_\theta$.
Equation~\eqref{eq:scalarreduction} with $\bC_i(\theta)$ and $\bD_i(\theta)$
in place of $\bC_i$ and $\bD_i$ defines $\hM_\theta(s,z)$ and
$\Upsilon_\theta(s,z)$.

\begin{proposition}\label{se:pathlaw}
On $\cE^\ast$, conditionally on $\cE$, estimates
\eqref{se:pathaverage}--\eqref{se:pathexterior} hold uniformly in
$\theta\in[0,1]$ along Paths~I--III.
Proposition~\ref{prop:empedge} holds for $L_\theta,\gamma_\theta$.
For $z=E+\ii\eta$, $|E-L_\theta|\le r$,
$N^{-1+\epsilon_0}\le\eta\le\eta_0$, and each $\cE$-measurable
$\bA$ with $\|\bA\|\le C$,
\begin{align}
 \left|N^{-1}\Tr\{\bA(\bR_\theta(z)-\bM_\theta(z))\}\right|
 &\prec (N\eta)^{-1},\label{se:pathaverage}\\*
 \left|N^{-1}\Tr\{\bA(\bR_\theta(z)-\hM_\theta(s_{R_\theta},z))\}\right|
 &\prec\frac{\eta+\Impart m_\theta(z)}{N\eta}+\frac1{(N\eta)^2},\label{C:eq-pathresidual}\\*
 \left|N^{-1}\Tr\{\bA(\bR_\theta(z)-\bM_\theta(z))\}\right|
 &\prec \frac1{N(E-L_\theta)}+\frac1{(N\eta)^2\sqrt{E-L_\theta}}
 \quad(E>L_\theta).\label{se:pathexterior}
\end{align}
Along Path~I, \eqref{eq:anisotropiclaw} holds with the random equivalent $\bM_\theta$
and with $m_\theta$ in $\Psi$, also after deletion of any fixed number of observations.
\end{proposition}

To control the drift along Path~II, we sharpen \eqref{C:eq-pathresidual}
in the directions where the Gaussian covariance changes.

\begin{lemma}\label{se:lowaverage}
On Path~II, let $z_\ell$ range over the endpoints and their conjugates
defined after \eqref{eq:edge-count-window}, with $(L_\theta,\gamma_\theta)$
in place of $(\Lemp,\gamma_{\emp})$. Under the conditions of
Proposition~\ref{se:pathlaw}, with $\psi=N^{-1/3+\nu}$, we have uniformly
in $\theta\in[0,1]$ and $\ell$
\begin{equation}\label{se:markedresidual}
 \left|\frac1N\Tr\!\left\{(\bI_n-N^{\mathfrak a}\bSigma)_+
       \bigl(\bR_\theta(z_\ell)-\hM_\theta(s_{R_\theta}(z_\ell),z_\ell)\bigr)\right\}\right|
 \prec N^{-\mathfrak a/2}\psi^2.
\end{equation}
Write $s_{M_\theta}(z)=N^{-1}\Tr\{\bSigma\bM_\theta(z)\}$.
For some fixed $r>0$ and all fixed nonnegative integers $a,b$,
\[
 \left|\partial_s^a\partial_z^b\frac1N\Tr\!\left\{(\bI_n-N^{\mathfrak a}\bSigma)_+
       \bigl(\hM_\theta(s,z)+z^{-1}\bI_n\bigr)\right\}\right|
 \prec N^{-\mathfrak a}
\]
uniformly for $\theta\in[0,1]$, $|s-s_{M_\theta}(L_\theta)|\le r$,
and $|z-L_\theta|\le r$.
\end{lemma}

On Paths~I and~II, define $\boldsymbol\Theta^{(1)}(\theta)$ and
$\boldsymbol\Theta^{(2)}(\theta)$, respectively, by \eqref{eq:edge-smoothed-count}
using $\bR_\theta$ and the endpoints and smoothing width in
\eqref{eq:edge-count-window} with $(L_\theta,\gamma_\theta)$.
By \eqref{eq:ou-representation} and \eqref{eq:noisepaths}, conditionally on $\cE$,
\begin{equation}\label{eq:tw-path-junctions}
 \boldsymbol\Theta^{(1)}(0)\overset{\rm d}{=}\boldsymbol\Theta(T),
 \qquad
 \boldsymbol\Theta^{(2)}(0)\overset{\rm d}{=}\boldsymbol\Theta^{(1)}(1).
\end{equation}

\begin{lemma}\label{lem:tw-transports}
For every $f\in C_b^3(\R^k)$,
\begin{equation}\label{eq:transporterrors}
 \begin{aligned}
 |\E_{\cE} f(\boldsymbol\Theta^{(1)}(1))
        -\E_{\cE} f(\boldsymbol\Theta^{(1)}(0))|
       &\prec N^{-1/6+\omega+\nu},\\
 |\E_{\cE} f(\boldsymbol\Theta^{(2)}(1))
        -\E_{\cE} f(\boldsymbol\Theta^{(2)}(0))|
       &\prec N^{\omega-3\mathfrak a/2+2\nu}.
 \end{aligned}
\end{equation}
\end{lemma}

\begin{proof}
Fix $j\in\{1,2\}$, write $\boldsymbol\Theta^{(j)}=\boldsymbol\Theta^{(j)}(\theta)$, and use the representation
\[
 \mathfrak L(z)=\Tr\log(\bK_\theta-z\bI_n),\qquad
 \Theta_r^{(j)}=\sum_\ell c_{r\ell}\mathfrak L(z_\ell).
\]
Conditioning first on $(\widetilde{\bx}_i(0))_{i=1}^N$, we differentiate the
Gaussian expectation with respect to $\theta$ to obtain
\[
 \frac{\mathrm d}{\mathrm d\theta}\E_{\cE} f(\boldsymbol\Theta^{(j)})
 =\E_{\cE}\Bigl\{\tfrac12\sum_i\Tr(\dot{\bC}_i\nabla_i^2)f(\boldsymbol\Theta^{(j)})\Bigr\}
 +\E_{\cE}\sum_{r,\ell}f_r(\boldsymbol\Theta^{(j)})c_{r\ell}
       \dot z_\ell\,\partial_z\mathfrak L(z_\ell),
\]
where dots denote $\theta$-derivatives and $\nabla_i$ is the gradient in $\by_i$.
For a singular Gaussian covariance, the same formula follows by adding
$\epsilon\bI_n$ to the covariance and letting $\epsilon\downarrow0$ with $N$ and $\eta$ fixed.
For the deterministic contribution, define
\begin{equation}\label{se:potential}
 \mathfrak L^*(z)=-\Tr\log(\bM_\theta)-z\Tr\bM_\theta
       +\sum_i\log(1+N^{-1}\Tr(\bC_i(\theta)\bM_\theta))-n .
\end{equation}
The terms involving derivatives of $\bM_\theta$ cancel by \eqref{eq:empcenter}, so
\[
 \partial_z\mathfrak L^*(z)=-\Tr\bM_\theta(z),\qquad
 \partial_\theta\mathfrak L^*(z)
 =\frac1N\sum_i\frac{\Tr\{\dot{\bC}_i\bM_\theta(z)\}}
 {1+N^{-1}\Tr\{\bC_i(\theta)\bM_\theta(z)\}}.
\]
The smoothed count $\Theta_r^*(\theta)=\sum_\ell c_{r\ell}\mathfrak L^*(z_\ell(\theta))$
is deterministic given $\cE$ and uses the same path and endpoints as $\Theta_r^{(j)}$.
Its derivative is
\[
 \dot\Theta_r^*=\sum_\ell c_{r\ell}
 \bigl[(\partial_\theta\mathfrak L^*)(z_\ell)-\dot z_\ell\Tr\bM_\theta(z_\ell)\bigr].
\]
Let
\[
 P_{i\ell}=(1+\varpi_i(z_\ell))^{-1}
           =1-\frac1N\by_i^\top\bR_\theta(z_\ell)\by_i,\qquad
 Q_{\ell m}=\frac1{N^2}\sum_i\by_i^\top\bR_\theta(z_\ell)
            \dot{\bC}_i\bR_\theta(z_m)\by_i.
\]
The Gaussian differentiation formula now reads
\begin{align}
 \frac{\mathrm d}{\mathrm d\theta}\E_{\cE} f(\boldsymbol\Theta^{(j)})
 ={}\E_{\cE}&\sum_r f_r(\boldsymbol\Theta^{(j)})\dot\Theta_r^*
 +\E_{\cE}\sum_{r,\ell}f_r(\boldsymbol\Theta^{(j)})c_{r\ell}
           \mathcal J_\ell\nonumber\\
 &+2\E_{\cE}\sum_{r,s,\ell,m}f_{rs}(\boldsymbol\Theta^{(j)})c_{r\ell}c_{sm}Q_{\ell m},
 \label{se:generator}
\\[-2mm]
 \mathcal J_\ell={}&\frac12\sum_i\Tr\{\dot{\bC}_i\nabla_i^2\mathfrak L(z_\ell)\}
 -(\partial_\theta\mathfrak L^*)(z_\ell)
 +\dot z_\ell\,\partial_z(\mathfrak L-\mathfrak L^*)(z_\ell)\nonumber\\
 ={}&\frac1N\sum_i\Tr\!\left\{\dot{\bC}_i\left(P_{i\ell}\bR_\theta(z_\ell)
               -\frac{\bM_\theta(z_\ell)}
                 {1+N^{-1}\Tr\{\bC_i(\theta)\bM_\theta(z_\ell)\}}\right)\right\}
               \nonumber\\
 &-\dot z_\ell\Tr\{\bR_\theta(z_\ell)-\bM_\theta(z_\ell)\}-Q_{\ell\ell}.
 \label{se:generatorresidual}
\end{align}

Along Path~I, $\dot{\bC}_i=-(1-e^{-T})\bD_i$, and at fixed $(s,z)$,
differentiation of \eqref{eq:scalarreduction} with respect to $\theta$ gives
\[
 \begin{aligned}
 \dot\hM_\theta
 ={}&-\frac1N\sum_i
 \frac{\hM_\theta\dot{\bC}_i\hM_\theta}
      {1+r_i s+N^{-1}\Tr\{\bD_i(\theta)\hM_\theta\}}\\
 &+\frac1{N^2}\sum_i
 \frac{\hM_\theta\bC_i(\theta)\hM_\theta\,
       \Tr\{\dot{\bC}_i\hM_\theta+\bD_i(\theta)\dot\hM_\theta\}}
      {\bigl(1+r_i s+N^{-1}\Tr\{\bD_i(\theta)\hM_\theta\}\bigr)^2}.
 \end{aligned}
\]
By \eqref{eq:envbounds},
\[
 \begin{aligned}
 \|\dot\hM_\theta\|_{\Frob}
 &\le O_\prec(1)\max_i\|\dot{\bC}_i\|_{\Frob}
      +O_\prec(N^{-1/2})\|\dot\hM_\theta\|_{\Frob}\\
 &\le O_\prec(T)+O_\prec(N^{-1/2})\|\dot\hM_\theta\|_{\Frob}.
 \end{aligned}
\]
After absorbing the last term, we take normalized traces and apply Cauchy's formula to obtain
$\|\partial_\theta(N^{-1}\Tr\hM_\theta)\|_{C^k}
+\|\partial_\theta\Upsilon_\theta\|_{C^k}\prec TN^{-1/2}$
on a smaller neighborhood for each fixed $k$. Differentiating the critical-point
equations $\Upsilon_\theta=\partial_s\Upsilon_\theta=0$ and the square-root
coefficient $\gamma_\theta^{3/2}$ then gives
\begin{equation}\label{se:frobeniusedge}
 |\dot L_\theta|+|\dot\gamma_\theta/\gamma_\theta|\prec TN^{-1/2}.
\end{equation}

We apply Proposition~\ref{se:pathlaw} in the eigendirections of $\dot{\bC}_i$
and estimate $P_{i\ell}$ as in \eqref{sc:column-weight}. This gives
\begin{equation}\label{se:frobeniustraces}
 \begin{gathered}
 \left|\frac1N\Tr\!\left\{\dot{\bC}_i
        (\bR_\theta(z_\ell)-\bM_\theta(z_\ell))\right\}\right|
       \prec T\psi/\sqrt N,\\
 \left|\frac1N\Tr\{\dot{\bC}_i\bM_\theta(z_\ell)\}\right|\prec T/\sqrt N,
 \qquad \left|P_{i\ell}-\frac{1}
 {1+N^{-1}\Tr\{\bC_i(\theta)\bM_\theta(z_\ell)\}}\right|\prec\psi .
 \end{gathered}
\end{equation}
In \eqref{se:generatorresidual}, we evaluate $\bR_\theta$ and $\bM_\theta$ at $z_\ell$,
and with \eqref{se:frobeniustraces} for the two terms in the sum and
\eqref{se:frobeniusedge} and \eqref{se:pathaverage} for the moving endpoint, we obtain
\begin{gather}
 |\mathcal J_\ell+Q_{\ell\ell}|
 \le\frac1N\sum_i\Bigl[|P_{i\ell}|\bigl|\Tr\{\dot{\bC}_i(\bR_\theta-\bM_\theta)\}\bigr|
 +\left|P_{i\ell}-\frac{N}{N+\Tr\{\bC_i(\theta)\bM_\theta\}}\right|
 \lvert\Tr\dot{\bC}_i\bM_\theta\rvert\Bigr]\notag\\*
 {}+\left|\dot L_\theta-\frac{\dot\gamma_\theta}{\gamma_\theta}
                 (z_\ell-L_\theta)\right|\,|\Tr(\bR_\theta-\bM_\theta)|
 \prec T\sqrt N\,\psi+TN^{-1/2}\eta^{-1}\le CTN^{1/6+\nu}.
 \label{se:frobeniusmotion}
\end{gather}
By \eqref{ss:normmoments}, the Ward identity and Proposition~\ref{se:pathlaw},
\begin{equation}\label{se:frobeniusQ}
 \begin{aligned}
 |Q_{\ell m}|
 &\prec \frac1{N^2}\sum_i
     \bigl\| |\dot{\bC}_i|^{1/2}\bR_\theta^{(i)}(z_\ell)\bigr\|_{\Frob}
     \bigl\| |\dot{\bC}_i|^{1/2}\bR_\theta^{(i)}(z_m)\bigr\|_{\Frob}\\
 &=\frac1{N^2\eta}\sum_i
     \bigl|\Impart\Tr\{|\dot{\bC}_i|\bR_\theta^{(i)}(z_\ell)\}\bigr|^{1/2}
     \bigl|\Impart\Tr\{|\dot{\bC}_i|\bR_\theta^{(i)}(z_m)\}\bigr|^{1/2}\\
 &\prec\frac{\psi}{N^2\eta}\sum_i\Tr|\dot{\bC}_i|
 \prec\frac{T\psi}{\sqrt N\,\eta}\le CTN^{-1/6+2\nu}.
 \end{aligned}
\end{equation}

With the change of variables $x=E(u)$ from \eqref{eq:edge-count-window},
the bounds on the coefficient derivatives used to prove \eqref{se:frobeniusedge} give
\begin{equation}\label{se:frobeniuscountmotion}
 \begin{aligned}
 |\dot\Theta_r^*|
 &=\frac{N^{1/3}}{\pi}\left|\int_{u_r}^{N^{\nu/4}}
 \Impart\frac{\dd}{\dd\theta}\left[
 \frac{m_\theta(E(u)+\ii\eta)-m_\theta(L_\theta)}{\gamma_\theta}
 -\frac{\sqrt{u+\ii N^{-\nu}}}{N^{1/3}}\right]\dd u\right|\\
 &\prec T N^{-1/6}\int_{u_r}^{N^{\nu/4}}
       \bigl(\eta+|E(u)+\ii\eta-L_\theta|^{3/2}\bigr)\dd u\\
 &\le CT\bigl(N^{-5/6-3\nu/4}+N^{-7/6+5\nu/8}\bigr).
 \end{aligned}
\end{equation}

Substituting the bounds \eqref{se:frobeniustraces}--\eqref{se:frobeniuscountmotion}
into \eqref{se:generator} gives
\begin{equation}\label{se:frobeniusbound}
 \left|\frac{\mathrm d}{\mathrm d\theta}
                  \E_{\cE} f(\boldsymbol\Theta^{(1)})\right|
 \prec TN^{1/6+\nu},
\end{equation}
and integrating over $\theta\in[0,1]$ yields the first bound in \eqref{eq:transporterrors}.

Along Path~II, the common derivative
$\dot{\bC}_i=(1-e^{-T})(N^{-\mathfrak a}\bI_n-\bSigma)_+$ induces a translation
$N^{-1}\Tr\dot{\bC}_i$, which we isolate in the same decomposition
\eqref{se:generator}--\eqref{se:generatorresidual} by setting
\[
 q(s,z)=\frac1N\Tr\{\dot{\bC}_i(\hM_\theta(s,z)+z^{-1}\bI_n)\},
 \qquad q^*(z)=q(s_{M_\theta}(z),z).
\]
By \eqref{eq:empcenter}, the fixed-$z$ derivative following \eqref{se:potential} becomes
\[
 \begin{aligned}
 \frac1N\partial_\theta\mathfrak L^*(z)
 &=\left(\frac1N\sum_j
   \frac{1}{1+N^{-1}\Tr\{\bC_j(\theta)\bM_\theta(z)\}}\right)
   \frac{\Tr\{\dot{\bC}_i\bM_\theta(z)\}}{N}\\
 &=(1-n/N-zm_\theta)
   \left(q^*(z)-\frac{\Tr\dot{\bC}_i}{Nz}\right).
 \end{aligned}
\]
Differentiating this identity in $z$ and using $\partial_z\mathfrak L^*=-Nm_\theta$ gives
\begin{equation}\label{se:lowmaxwell}
 \left(\partial_\theta+\frac{\Tr\dot{\bC}_i}{N}\partial_z\right)m_\theta
 =-\frac{(1-n/N)\Tr\dot{\bC}_i}{Nz^2}
  -\partial_z\{(1-n/N-zm_\theta)q^*\}.
\end{equation}
For $x=z-L_\theta$, let $(\gamma_\theta^{3/2},m_3)$ denote the coefficients of
$x^{1/2}$ and $x^{3/2}$ in $m_\theta$ and $(h_1,h_3)$ the corresponding
coefficients in $(1-n/N-zm_\theta)q^*$. Comparing the $x^{-1/2}$ and $x^{1/2}$
terms in \eqref{se:lowmaxwell} and using Lemma~\ref{se:lowaverage} and the edge
expansion of $s_{M_\theta}$ to bound $h_1$ and $h_3$, we obtain
\begin{equation}\label{se:lowedgespeed}
 \begin{aligned}
 x^{-1/2}\colon\quad \dot L_\theta-\frac{\Tr\dot{\bC}_i}{N}
   &=\frac{h_1}{\gamma_\theta^{3/2}}=O_\prec(TN^{-2\mathfrak a}),\\
 x^{1/2}\colon\quad \frac{\dot\gamma_\theta}{\gamma_\theta}
   &=\frac{m_3(\dot L_\theta-N^{-1}\Tr\dot{\bC}_i)-h_3}{\gamma_\theta^{3/2}}
     =O_\prec(TN^{-2\mathfrak a}).
 \end{aligned}
\end{equation}

At $z=z_\ell$, we set $\Delta_q=N^{-1}\Tr\{\dot{\bC}_i(\bR_\theta-\bM_\theta)\}$
and substitute $N^{-1}\sum_jP_{j\ell}=1-n/N-zm_R$ into \eqref{se:generatorresidual}.
Holding $\dot z_\ell=\dot L_\theta-(\dot\gamma_\theta/\gamma_\theta)(z_\ell-L_\theta)$
fixed in the Taylor expansion in $s$, we use \eqref{C:eq-pathresidual},
\eqref{se:markedresidual} and Lemma~\ref{se:lowaverage} to obtain
\begin{align}
 &|\mathcal J_\ell+Q_{\ell\ell}|
 =N\left|\frac{\Delta_q}{N}\sum_j P_{j\ell}
   -\left(zq^*+\dot z_\ell-\frac{\Tr\dot{\bC}_i}{N}\right)(m_R-m_\theta)\right|
   \label{se:lowdriftstart}\\
 &\quad=N\left|(1-n/N-zm_\theta)\Delta_q
   -\left[z(q^*+\Delta_q)+\dot z_\ell-\tfrac1N\Tr\dot{\bC}_i\right](m_R-m_\theta)\right|
   \label{se:lowdrift}\\
 &\quad\le N\left|\left[\left(1-\frac nN\right)q(s,z)
    -\left(zq(s,z)+\dot z_\ell-\frac{\Tr\dot{\bC}_i}{N}\right)
       \frac{\Tr\hM_\theta(s,z)}{N}\right]_{s=s_{M_\theta}}^{s=s_{R_\theta}}\right|\nonumber\\
 &\qquad+N\left|1-n/N-zm_R\right|\left|q^*+\Delta_q-q(s_{R_\theta},z)\right|\nonumber\\
 &\qquad+N\left|zq(s_{R_\theta},z)+\dot z_\ell-\frac{\Tr\dot{\bC}_i}{N}\right|
       \left|m_R-\frac{\Tr\hM_\theta(s_{R_\theta},z)}{N}\right|\nonumber\\
 &\quad\prec N|s_{R_\theta}-s_{M_\theta}|
       \biggl|(1-n/N-zm_\theta)\,\partial_s q(s_{M_\theta},z)\nonumber\\
 &\qquad\quad-\left(zq^*+\dot z_\ell-\frac{\Tr\dot{\bC}_i}{N}\right)
       \frac{\Tr\partial_s\hM_\theta(s_{M_\theta},z)}{N}\biggr|\nonumber\\
 &\qquad+TN^{1-2\mathfrak a}|s_{R_\theta}-s_{M_\theta}|^2
       +TN^{1-3\mathfrak a/2}\psi^2+TN^{1-2\mathfrak a}\psi^2\nonumber\\
 &\quad\overset{\eqref{ss:normalform}}{\prec}
       N|s_{R_\theta}-s_{M_\theta}|
       \left|h_1-\gamma_\theta^{3/2}\left(\dot L_\theta-\frac{\Tr\dot{\bC}_i}{N}\right)
             +\gamma_\theta^{1/2}\dot\gamma_\theta(z_\ell-L_\theta)\right|\nonumber\\
 &\qquad+TN^{1-2\mathfrak a}|s_{R_\theta}-s_{M_\theta}|
       \bigl(\sqrt{|z-L_\theta|}+|s_{R_\theta}-s_{M_\theta}|\bigr)
       +TN^{1-3\mathfrak a/2}\psi^2 \nonumber\\
 &\quad\overset{\eqref{se:lowedgespeed}}{\prec}
       TN^{1-2\mathfrak a}|s_{R_\theta}-s_{M_\theta}|
       \bigl(\sqrt{|z-L_\theta|}+|s_{R_\theta}-s_{M_\theta}|\bigr)
       +TN^{1-3\mathfrak a/2}\psi^2 \nonumber\\
 &\quad\overset{\eqref{eq:edge-count-window},\,\eqref{se:pathaverage}}{\prec}
       TN^{1-3\mathfrak a/2}\psi^2.
 \label{se:floorresidual}
\end{align}

\begin{equation}\label{se:lowviscosity}
 \begin{aligned}
 |Q_{\ell m}|&=\frac1N\left|\Tr\{\dot{\bC}_i\bR_\theta(z_\ell)
                       \bK_\theta\bR_\theta(z_m)\}\right|\\
 &\prec TN^{-\mathfrak a}+TN^{1-2\mathfrak a}\psi^2
       \le CTN^{1-3\mathfrak a/2}\psi^2 .
 \end{aligned}
\end{equation}

In \eqref{se:frobeniuscountmotion}, we differentiate $m_\theta(z)/\gamma_\theta$
at fixed $u$, with $z=E(u)+\ii\eta$ and $x=z-L_\theta$.
By \eqref{se:lowmaxwell}, \eqref{se:lowedgespeed} and Lemma~\ref{se:lowaverage},
Cauchy's formula on a fixed small circle about zero in the $\sqrt{x}$-plane
bounds the real Laurent coefficients of this derivative by $O_\prec(TN^{-\mathfrak a})$,
so the $x$-term contributes $O_\prec(TN^{-\mathfrak a}\eta)$ to the imaginary part.
\begin{align}
 |\dot\Theta_r^*|
 &=\frac{N^{1/3}}{\pi\gamma_\theta}
   \left|\int_{u_r}^{N^{\nu/4}}\Impart\!\left[
   \left(\partial_\theta+
   \left(\dot L_\theta-\frac{\dot\gamma_\theta}{\gamma_\theta}x\right)\partial_z
   -\frac{\dot\gamma_\theta}{\gamma_\theta}\right)m_\theta(z)\right]\dd u\right|\nonumber\\
 &\overset{\eqref{se:lowmaxwell}}{\prec} N^{1/3}\int_{u_r}^{N^{\nu/4}}\!
   \biggl[\frac{\left|\gamma_\theta^{3/2}(\dot L_\theta-N^{-1}\Tr\dot{\bC}_i)-h_1\right|}
                  {2\sqrt{|x|}}\nonumber\\
 &\qquad+\frac32\sqrt{|x|}\,
   \left|m_3(\dot L_\theta-N^{-1}\Tr\dot{\bC}_i)-h_3-\gamma_\theta^{1/2}\dot\gamma_\theta\right|
   +TN^{-\mathfrak a}\bigl(\eta+|x|^{3/2}\bigr)\biggr]\dd u\nonumber\\
 &\overset{\eqref{se:lowedgespeed}}{\prec} TN^{1/3-\mathfrak a}
   \int_{u_r}^{N^{\nu/4}}\bigl(\eta+|x|^{3/2}\bigr)\dd u\nonumber\\
 &\le CTN^{1-\mathfrak a}(U-E(u_r))
   \bigl(\eta+\max_\ell|z_\ell-L_\theta|^{3/2}\bigr)\nonumber\\
 &\le CTN^{1-\mathfrak a}\max_\ell|z_\ell-L_\theta|^2
 \le CTN^{1-3\mathfrak a/2}\psi^2 .
 \label{se:floorcountmotion}
\end{align}

Substituting \eqref{se:floorresidual}--\eqref{se:floorcountmotion} into
\eqref{se:generator} gives
\begin{equation}\label{se:floorbound}
 \left|\frac{\mathrm d}{\mathrm d\theta}
        \E_{\cE} f(\boldsymbol\Theta^{(2)})\right|
 \prec TN^{1-3\mathfrak a/2}\psi^2
 =N^{\omega-3\mathfrak a/2+2\nu}.
\end{equation}
Integrating over $\theta\in[0,1]$ gives the second bound in \eqref{eq:transporterrors},
whose exponent is negative for $\mathfrak a<\omega$ sufficiently close to $\omega$
because $\omega>4\nu$.
\end{proof}

\subsection{Edge universality at the Gaussian divisible endpoint}\label{se:gaussiansection}

At the common endpoint of Paths~II and~III in \eqref{eq:noisepaths}, let
$\bY^+=N^{-1/2}(\by_1,\ldots,\by_N)$ and denote the eigenvalues of
$\bY^+\bY^{+\top}$ by $\lambda_1^+\ge\cdots\ge\lambda_n^+$.
Denote the edge and scaling factor at the start of Path~III by $L(0),\gamma(0)$
and those at its endpoint by $L^+,\gamma^+$.

For $v>0$, the white Wishart edge and scaling factor for Gaussian entries of variance $v/N$ are
\[
 L^{\mathrm W}(v)=v\big(1+\sqrt{n/N}\big)^2,\qquad
 \gamma^{\mathrm W}(v)=\frac{(n/N)^{1/6}}{v(1+\sqrt{n/N})^{4/3}} .
\]
Choose $\mathfrak v>0$ to match the scaling factors of the singular values at the start of Path~III, so that
\[
 2\sqrt{L^{\mathrm W}(\mathfrak v)}\,\gamma^{\mathrm W}(\mathfrak v)
 =2\sqrt{L(0)}\,\gamma(0).
\]
\begin{lemma}\label{lem:tw-endpoint}
On $\cE^\ast$, conditionally on $\cE$, there is a coupling of $\bY^+$
and an $n\times N$ matrix with i.i.d.\ $\mathcal N(0,v/N)$ entries, where
$v=\mathfrak v+\varphi$ and $\varphi=\tfrac14(1-e^{-T})N^{-\mathfrak a}$.
Denoting the ordered eigenvalues of its left Gram
matrix by $\lambda_1^{\mathrm W}\ge\cdots\ge\lambda_n^{\mathrm W}$,
we have, for every fixed $k$ and $\epsilon>0$,
\[
 \Prob\!\left(
 \max_{1\le j\le k} N^{2/3}
 \big|\gamma^+(\lambda_j^+-L^+)-
       \gamma^{\mathrm W}(v)\bigl(\lambda_j^{\mathrm W}-L^{\mathrm W}(v)\bigr)\big|
 >\epsilon\,\middle|\,\cE\right)\xrightarrow{\Prob}0 .
\]
\end{lemma}

\begin{proof}[Proof of Theorem~\ref{thm:tw}]
Since $L^{\mathrm W}(v)=vL^{\mathrm W}(1)$ and
$\gamma^{\mathrm W}(v)=\gamma^{\mathrm W}(1)/v$, the conditional law of
the normalized Wishart eigenvalues is independent of $\cE$.
By Soshnikov~\cite[Theorem~1]{Soshnikov2002}, applied to the transpose when $n>N$,
and Lemma~\ref{lem:tw-endpoint} (proved in Appendix~\ref{C:app-regularity}),
the conditional joint law of $(Z_j^+)_{j=1}^k$, where
$Z_j^+=\gamma^+N^{2/3}(\lambda_j^+-L^+)$, converges weakly in probability
to the GOE edge law for every fixed $k$.

By \eqref{eq:timecomparison}, \eqref{eq:tw-path-junctions} and
\eqref{eq:transporterrors}, for every $f\in C_b^3(\R^k)$, we have
\begin{equation}\label{eq:tw-totalcomparison}
 |\E_{\cE} f(\boldsymbol\Theta(0))-\E_{\cE} f(\boldsymbol\Theta^{(2)}(1))|
 \prec N^{-1/6+\omega+4\nu}+N^{\omega-3\mathfrak a/2+2\nu}=o(1),
\end{equation}
uniformly for shifts of each $u_r$ by $O(N^{-\nu/2})$.

Set $Z_j=\gamma_{\emp}N^{2/3}(\lambda_j-\Lemp)$, so that $Z_j<u_j$ is
equivalent to $\#\{\ell:Z_\ell\ge u_j\}\le j-1$. In
\eqref{eq:tw-totalcomparison}, take $f$ to be a product of fixed cutoffs,
with the $j$th factor decreasing smoothly from one to zero between
$j-1$ and $j$. Applying
Lemma~\ref{se:desmooth} to $\bK_0$ and $\bY^+\bY^{+\top}$ then gives
\[
 \begin{aligned}
 &\Prob\{Z_j^+<u_j-CN^{-\nu/2},\ 1\le j\le k\mid\cE\}-o_{\Prob}(1)
 \le \Prob\{Z_j<u_j,\ 1\le j\le k\mid\cE\}\\
 &\qquad\le \Prob\{Z_j^+<u_j+CN^{-\nu/2},\ 1\le j\le k\mid\cE\}+o_{\Prob}(1).
 \end{aligned}
\]
By continuity of the GOE edge marginals, both bounds converge in probability
to the same joint limit, also for weak inequalities. Taking $k=1$ gives
\eqref{eq:conditionaltw}, and taking expectations of the bounded conditional
probabilities yields the unconditional limits.
\end{proof}

\section{Centering and phase transitions}\label{sec:phaseproof}\label{sx:phase}

We compute $\Lcut-\Lpop$ and $\Lemp-\Lcut$ by expanding the scalar
equations at their critical points and compare the leading terms $\varkappa_N\mathsf V_N$ and
$\Lpop(\bar\rho-1)+\beta_N$ with the $N^{-2/3}$ scale of
$\lambda_1-\Lemp$.

\subsection{Edge shifts}\label{sx:pertproof}

At the critical points identified in Section~\ref{ss:scalarsec}, the following
expansions give the first-order terms in Lemma~\ref{lem:fold} for the two edge shifts.

\begin{lemma}\label{lem:perturbation}
Under Assumptions~\ref{ass:model}, \ref{A:ass-qfc} and~\ref{ass:edge},
we have $\|\Upsilon_{\cut}-\Upsilon_0\|_{C^2}\prec\mathsf V_N+N^{-1}$ and
$\|\Upsilon-\Upsilon_{\cut}\|_{C^2}\prec\nu_N/\sqrt N$ for
$|s-s_0(\Lpop)|,|z-\Lpop|<r$ with $r>0$ sufficiently small, and
\begin{align}
 -\left.\frac{\Upsilon_{\cut}-\Upsilon_0}{\partial_z\Upsilon_0}
   \right|_{(s_0(\Lpop),\Lpop)}
 &=\varkappa_N\mathsf V_N
   +O_\prec\!\left(\nu_N\mathsf V_N
   +\left(\frac{\mathsf V_N}N\right)^{1/2}+\frac1N\right),
 \label{eq:pert-det}\\
 -\left.\frac{\Upsilon-\Upsilon_{\cut}}{\partial_z\Upsilon_{\cut}}
   \right|_{(s_{\cut}(\Lcut),\Lcut)}
 &=\Lpop(\bar\rho-1)+\beta_N
   +O_\prec\!\left(\nu_N\left(\frac{\mathsf V_N}N\right)^{1/2}
   +\frac1N\right).
 \label{eq:pert-rand}
\end{align}
\end{lemma}

\begin{proof}
At $(s,z)=(s_0(\Lpop),\Lpop)$, we compute the coefficients of $p_{\cut}-p_0$
and $\mathsf V_N$ in \eqref{eq:pert-det} from
$\bM_0(z)=-z^{-1}(\bI_n+v_0\bSigma)^{-1}$, $f_0'(v_0)=0$ and $f_0(v_0)=z$.
\begin{align}
 \frac{N^{-1}\Tr\{(\bSigma\bM_0(z))^2\}}{-\partial_z\Upsilon_0(s,z)}
 &=\frac{N^{-1}\Tr\{(\bSigma\bM_0(z))^2\}}{N^{-1}\Tr\{\bSigma\bM_0(z)^2\}}
 =\frac{(zv_0)^{-2}}{z^{-1}}=\Lpop(1+s)^2,\label{sx:scaling}\\
 -\Lpop(1+s)^2\frac{s}{(1+s)^3}
 &=-\frac{\Lpop s}{1+s}=-\Lpop(1+\Lpop v_0)=\varkappa_N .\label{sx:kappa}
\end{align}

In the proof of \eqref{ss:cutresponse}, retain $\E|\rho_i-1|^2$ before
averaging over $i$. On $\{\chi_i=0\}$ we have
$1\le N^{\alpha/2}|\rho_i-1|$, so the Cauchy--Schwarz inequality and the
polynomial moment bounds give, for every fixed $D>0$,
\[
 \bigl\|\E[(\bx_i\bx_i^\top-\rho_i\bSigma)(1-\chi_i)]\bigr\|_{\Frob}
 \le C_D N^{-D}(\E|\rho_i-1|^2)^{1/2}.
\]
Since $N^{-1}\sum_i(\E|\rho_i-1|^2)^{1/2}\le\mathsf V_N^{1/2}$, the
scalar and matrix expansions there give, for each fixed $k\ge0$,
\begin{equation}\label{sx:refinedresponse}
 |\partial_s^k(p_{\cut}-p_0)|\prec\mathsf V_N+N^{-1},\qquad
 \|\partial_s^k\bH_{\cut}\|_{\Frob}\prec\mathsf V_N^{1/2}.
\end{equation}
Expanding the resolvent in $\bT_{\cut}-\bT_0=(p_{\cut}-p_0)\bSigma+\bH_{\cut}$ gives
\begin{align*}
 \Upsilon_{\cut}-\Upsilon_0
 ={}&\frac1N\Tr\bigl\{\bSigma(\bT_0-z\bI_n)^{-1}
        [(p_{\cut}-p_0)\bSigma+\bH_{\cut}](\bT_0-z\bI_n)^{-1}\bigr\}\\
   &+O_\prec\bigl((\mathsf V_N+N^{-1})^2+\mathsf V_N/N\bigr),
\end{align*}
since the quadratic remainder is bounded by a constant times
$|p_{\cut}-p_0|^2+N^{-1}\|\bH_{\cut}\|_{\Frob}^2$.
The linear term in $\bH_{\cut}$ is $O_\prec((\mathsf V_N/N)^{1/2})$ by
Frobenius duality. By \eqref{sx:refinedresponse}, both bounds hold through
two derivatives, giving $\|\Upsilon_{\cut}-\Upsilon_0\|_{C^2}\prec\mathsf V_N+N^{-1}$.
In the scalar expansion at $s=s_0(\Lpop)$, $\E(\rho_i-1)=0$ and
\eqref{ss:radialmom} give $\E[(\rho_i-1)\chi_i]=O(N^{-D})$ for each
fixed $D>0$. Using the same moment bound to truncate at
$|\rho_i-1|\le N^\epsilon\nu_N$ in the cubic remainder for arbitrarily
small fixed $\epsilon>0$ gives
\[
 (p_{\cut}-p_0)(s_0(\Lpop))=-\frac{s_0(\Lpop)\mathsf V_N}{(1+s_0(\Lpop))^3}
   +O_\prec(\nu_N\mathsf V_N+N^{-1}),
\]
which gives \eqref{eq:pert-det} by \eqref{sx:kappa} and
$\mathsf V_N\prec\nu_N^2$. Lemma~\ref{lem:fold} at $(s_0(\Lpop),\Lpop)$ then gives
$|s_{\cut}(\Lcut)-s_0(\Lpop)|+|\Lcut-\Lpop|\prec\mathsf V_N+N^{-1}$.

For \eqref{eq:pert-rand}, the $C^2$ bound follows from \eqref{ss:fullscalar},
and the expansion in \eqref{ss:fullresponse} gives, for bounded $\bA,\bB$,
\begin{subequations}\label{sx:fullinverse}
\begin{equation*}\tag{\theparentequation}
 \frac1N\left|\Tr\!\left\{\bA\left[\hM^{-1}+z\bI_n-p_{\emp}\bSigma-\bH_{\emp}
       -\frac{\Tr(\bH_{\emp}'\hM)}{N}\bSigma\right]\bB\right\}\right|
 \prec N^{-1}.
\end{equation*}
Fix $(s,z)=(s_{\cut}(\Lcut),\Lcut)$, so that the fraction
$(\rho_i-1)^2\chi_i/(1+\rho_i s)$, taken to be zero when $\chi_i=0$,
is $O_\prec(\nu_N^2)$ and has second moment
$O_\prec(\nu_N^2\E(\rho_i-1)^2+N^{-D})$ for every fixed $D>0$.
By the independence of the observations and Rosenthal's inequality,
\begin{equation}\label{sx:radial-fluctuations}
 \left|\frac1N\sum_i(1-\E)
     \left[\frac{(\rho_i-1)^2\chi_i}{1+\rho_i s}\right]\right|
 \prec\nu_N\Bigl(\frac{\mathsf V_N}{N}\Bigr)^{1/2}+\frac1N,\qquad
 |\bar\rho-1|\prec\Bigl(\frac{\mathsf V_N}{N}\Bigr)^{1/2}+\frac1N.
\end{equation}

The resolvent identity, \eqref{sx:refinedresponse} and the bound on the
displacement of the critical point give, for bounded $\bA,\bB$,
\[
 \frac1N|\Tr\{\bA(\bM_{\cut}(\Lcut)-\bM_0(\Lpop))\bB\}|
 \prec\mathsf V_N+N^{-1},\qquad
 \|\bM_{\cut}(\Lcut)-\bM_0(\Lpop)\|
 \prec\mathsf V_N^{1/2}+N^{-1}.
\]
For the coefficient of $\bar\rho-1$ and the trace involving $\bH_{\cut}'$,
\eqref{sx:scaling} and \eqref{sx:refinedresponse} give
\begin{equation}\label{sx:edge-coefficient-trace}
 \begin{gathered}
 \frac{N^{-1}\Tr\{(\bSigma\bM_{\cut}(z))^2\}}
      {-\partial_z\Upsilon_{\cut}(s,z)}\,\frac{1}{(1+s)^2}
 =\Lpop+O_\prec(\mathsf V_N+N^{-1}),\\
 \frac1N\left|\Tr\bigl\{\bH_{\cut}'(s)\bM_{\cut}(\Lcut)
  -\bH_{\cut}'(s_0(\Lpop))\bM_0(\Lpop)\bigr\}\right|
 \prec\Bigl(\frac{\mathsf V_N}{N}\Bigr)^{1/2}\mathsf V_N^{1/2}+N^{-1},
 \end{gathered}
\end{equation}
\end{subequations}
where $\mathsf V_N^{1/2}\prec\nu_N$. The coefficient $\Lpop$ agrees
with the response to a common change in squared length, since multiplying
the population covariance by $t>0$ moves its right edge from $\Lpop$ to
$t\Lpop$.

The trace involving $\bH_{\cut}'$ comes from expanding the reciprocal
$(1+r_i s+N^{-1}\Tr(\bD_i\hM))^{-1}$ to first order in the trace
correction. Differentiating $\bH_{\cut}$ and
using \eqref{sx:scaling} and \eqref{sx:kappa} gives
\begin{equation}\label{sx:betaformula}
\begin{aligned}
 &\frac{\Lpop(1+s_0(\Lpop))^2}{N}\Tr\{\bH_{\cut}'(s_0(\Lpop))\bM_0(\Lpop)\}\\
 &\quad=-\frac{\Lpop(1+s_0(\Lpop))^2}{N^2}\sum_i
   \E\left[\frac{\rho_i\chi_i\Tr\{(\bx_i\bx_i^\top-\rho_i\bSigma)\bM_0(\Lpop)\}}
                  {(1+\rho_is_0(\Lpop))^2}\right]
 =\beta_N.
\end{aligned}
\end{equation}
Compare \eqref{sx:fullinverse} with $\bM_{\cut}(z)^{-1}=\bT_{\cut}(s)-z\bI_n$
using \eqref{ss:empresponse}, \eqref{ss:matrixelimination} and \eqref{sx:refinedresponse}.
Since $|\rho_i-r_i|\le\varsigma$ when all observations are retained, we expand
$p_{\emp}-p_{\cut}$ at $\rho_i=1$ as in the proof of Lemma~\ref{ss:analyticresponses}.
By \eqref{sx:radial-fluctuations}, \eqref{sx:edge-coefficient-trace} and \eqref{sx:betaformula}, we obtain
\[
 \begin{aligned}
 -\frac{\Upsilon-\Upsilon_{\cut}}{\partial_z\Upsilon_{\cut}}
 &=
 \frac{N^{-1}\Tr\{(\bSigma\bM_{\cut}(z))^2\}}{-\partial_z\Upsilon_{\cut}(s,z)}
 \Biggl[\frac{\bar\rho-1}{(1+s)^2}
       +\frac1N\Tr\bigl\{\bH_{\cut}'(s)\bM_{\cut}(z)\bigr\}\\
 &\hspace{35mm}
       -\frac{s}{N(1+s)^2}\sum_i(1-\E)
          \left[\frac{(\rho_i-1)^2\chi_i}{1+\rho_i s}\right]\Biggr]
       +O_\prec(N^{-1})\\
 &=\bigl[\Lpop+O_\prec(\mathsf V_N+N^{-1})\bigr](\bar\rho-1)
   +\frac{\Lpop(1+s_0(\Lpop))^2}{N}
       \Tr\{\bH_{\cut}'(s_0(\Lpop))\bM_0(\Lpop)\}\\
 &\quad+O_\prec\!\left(\nu_N\sqrt{\frac{\mathsf V_N}{N}}+\frac1N\right)\\
 &=\Lpop(\bar\rho-1)+\beta_N
   +O_\prec\!\left(\nu_N\sqrt{\frac{\mathsf V_N}{N}}+\frac1N\right).
 \end{aligned}
\]
\end{proof}

\subsection{Proofs of Proposition~\ref{prop:edgecomparison} and Corollaries~\ref{thm:cut}--\ref{cor:ratio}}\label{sx:betabound}

\begin{proof}[Proof of Proposition~\ref{prop:edgecomparison}]
Applying Lemma~\ref{lem:fold} at the two regular critical points and using
Lemma~\ref{lem:perturbation} gives
\[
 \begin{aligned}
 \left|\Lcut-\Lpop+
    \left.\frac{\Upsilon_{\cut}-\Upsilon_0}{\partial_z\Upsilon_0}
    \right|_{(s_0(\Lpop),\Lpop)}\right|
 &\lesssim\|\Upsilon_{\cut}-\Upsilon_0\|_{C^2}^2
   \prec(\mathsf V_N+N^{-1})^2,\\
 \left|\Lemp-\Lcut+
    \left.\frac{\Upsilon-\Upsilon_{\cut}}{\partial_z\Upsilon_{\cut}}
    \right|_{(s_{\cut}(\Lcut),\Lcut)}\right|
 &\lesssim\|\Upsilon-\Upsilon_{\cut}\|_{C^2}^2\prec\nu_N^2/N .
 \end{aligned}
\]
Since $(\mathsf V_N+N^{-1})^2\prec\nu_N\mathsf V_N+N^{-1}$, substituting
\eqref{eq:pert-det} and \eqref{eq:pert-rand} gives
\eqref{eq:phase-det} and \eqref{eq:phase-rand}.

Substituting $-1+c\le s_0(\Lpop)\le-c$ and $c\le\Lpop\le C$ into
\eqref{sx:kappa} gives $c\le\varkappa_N\le c^{-1}$, and by
\eqref{sx:refinedresponse} with $k=1$ and \eqref{sx:betaformula},
$|\beta_N|\prec(\mathsf V_N/N)^{1/2}$. If
$\E(\bx_i\bx_i^\top\mid\rho_i)=\rho_i\bSigma$ for every $i$,
conditioning each summand in \eqref{sx:betaformula} on $\rho_i$ gives
$\beta_N=0$. The bound on $\bar\rho-1$ in the proof of
Lemma~\ref{lem:perturbation} and $\mathsf V_N\prec\nu_N^2$ now yield
\eqref{eq:centershift} from the two edge expansions. The ratios of the
scaling factors were obtained in Section~\ref{ss:edgeproof}.
\end{proof}

\begin{proof}[Proofs of Corollaries~\ref{thm:cut}, \ref{thm:pop} and~\ref{cor:ratio}]
To change the centering in Theorem~\ref{thm:tw}, decompose
\[
 \lambda_1-\Lpop=(\lambda_1-\Lemp)+(\Lemp-\Lcut)+(\Lcut-\Lpop),
\]
where $\lambda_1-\Lemp=O_{\Prob}(N^{-2/3})$ by Theorem~\ref{thm:tw}.
Inserting the bounds on $\bar\rho-1$ and $\beta_N$ into \eqref{eq:phase-rand} gives
\begin{equation}\label{eq:randshiftbound}
 |\Lemp-\Lcut|\prec\left(\frac{\mathsf V_N}N\right)^{1/2}+\frac1N .
\end{equation}
Since $\Lemp,\gamma_{\emp}$ are $\cE$-measurable and
$\gamma_{\cut}/\gamma_0\to1$, $\gamma_{\emp}/\gamma_0\xrightarrow{\Prob}1$,
Theorem~\ref{thm:tw} transfers to either deterministic centering and its
scaling factor whenever the corresponding displacement from $\Lemp$ is
$o_{\Prob}(N^{-2/3})$.

For Corollary~\ref{thm:cut}(i), independence gives
$\Var\{N^{2/3}(\bar\rho-1)\}=N^{1/3}\mathsf V_N\to0$, so that
Chebyshev's inequality, $N^{2/3}\beta_N\to0$ and \eqref{eq:phase-rand}
give $\Lemp-\Lcut=o_{\Prob}(N^{-2/3})$. In (ii) and (iii),
$N\mathsf V_N\ge cN^{2/3}$, and truncating at $|\rho_i-1|\le N^\epsilon\nu_N$
and using \eqref{ss:radialmom} on the complement gives, for sufficiently
small fixed $\epsilon>0$ and every fixed $D>0$,
\[
 \frac{\sum_i\E|\rho_i-1|^3}{(N\mathsf V_N)^{3/2}}
 \le \frac{N^\epsilon\nu_N}{(N\mathsf V_N)^{1/2}}+O(N^{-D})\longrightarrow0 .
\]
The Lyapunov central limit theorem therefore gives
\begin{equation}\label{eq:rhoclt}
 \sqrt{N/\mathsf V_N}\,(\bar\rho-1)\Rightarrow\mathcal N(0,1).
\end{equation}
In (ii), \eqref{eq:phase-rand} and \eqref{eq:rhoclt} give
$\gamma_{\cut}N^{2/3}(\Lemp-\Lcut)\Rightarrow Y\sim\mathcal N(\mathfrak b,\mathfrak s^2)$.
By Theorem~\ref{thm:tw}, the conditional characteristic function of
$\gamma_{\emp}N^{2/3}(\lambda_1-\Lemp)$ given $\cE$ converges at each
frequency in probability and, by boundedness, in $L^1$ to that of $W\sim\TW_1$.
Since the edge displacement is $\cE$-measurable, the joint characteristic
function converges to the product of the two limits. Thus
\[
 \bigl(\gamma_{\emp}N^{2/3}(\lambda_1-\Lemp),\,
       \gamma_{\cut}N^{2/3}(\Lemp-\Lcut)\bigr)
 \ \Rightarrow\ (W,Y),\qquad W\ \text{and}\ Y\ \text{independent}.
\]
Since $\gamma_{\cut}/\gamma_{\emp}\xrightarrow{\Prob}1$, Slutsky's lemma
gives $\gamma_{\cut}N^{2/3}(\lambda_1-\Lcut)\Rightarrow W+Y$.
In (iii), $N^{1/3}\mathsf V_N\to\infty$ gives
$N^{-2/3}=o\{(\mathsf V_N/N)^{1/2}\}$, so that by \eqref{eq:phase-rand} and
tightness at $\Lemp$,
\[
 \lambda_1-\Lcut-\beta_N=\Lpop(\bar\rho-1)
   +o_{\Prob}\{(\mathsf V_N/N)^{1/2}\},
\]
and (iii) follows from \eqref{eq:rhoclt}.

For Corollary~\ref{thm:pop}(i), $N^{2/3}\mathsf V_N\to0$ gives
$\Lemp-\Lpop=o_{\Prob}(N^{-2/3})$ by \eqref{eq:phase-det} and
\eqref{eq:randshiftbound}. In (ii),
$\gamma_0\varkappa_NN^{2/3}\mathsf V_N\to\mathfrak c\in(0,\infty)$
implies $\mathsf V_N\asymp N^{-2/3}$, so the same two estimates give
\[
 \gamma_0N^{2/3}(\Lcut-\Lpop)\to\mathfrak c,\qquad
 N^{2/3}(\Lemp-\Lcut)\xrightarrow{\Prob}0 .
\]
Theorem~\ref{thm:tw} and Slutsky's lemma yield the shifted limit
$\TW_1+\mathfrak c$. In (iii), $N^{2/3}\mathsf V_N\to\infty$ and
\eqref{eq:phase-det} give $\Lcut-\Lpop\ge c\mathsf V_N/2$ for all
sufficiently large $N$, since $\varkappa_N\ge c$. By
\eqref{eq:randshiftbound} and tightness at $\Lemp$, both $\Lemp-\Lcut$
and $\lambda_1-\Lemp$ are $o_{\Prob}(\mathsf V_N)$, which proves (iii).

For Corollary~\ref{cor:ratio}, substituting \eqref{eq:phase-rand} on
$\{\bar\rho>1/2\}$ gives
\[
 \begin{aligned}
 \frac{\lambda_1}{\bar\rho}-\Lcut-\beta_N
 &=\frac{\lambda_1-\Lemp}{\bar\rho}
   +(\Lemp-\Lcut-\beta_N)-\frac{\Lemp}{\bar\rho}(\bar\rho-1)\\
 &=\frac{\lambda_1-\Lemp}{\bar\rho}-(\Lemp-\Lpop)(\bar\rho-1)
   +\frac{\Lemp}{\bar\rho}(\bar\rho-1)^2
   +O_\prec\!\left(\nu_N\sqrt{\frac{\mathsf V_N}{N}}+\frac1N\right)\\
 &=\frac{\lambda_1-\Lemp}{\bar\rho}
   +O_\prec(N^{-1/2-2\alpha}+N^{-1}).
 \end{aligned}
\]
For $\alpha>1/12$ the remainder is $o_{\Prob}(N^{-2/3})$, and the
claim follows from Theorem~\ref{thm:tw} since both $\bar\rho$ and
$\gamma_{\cut}/\gamma_{\emp}$ converge to one in probability.
\end{proof}

\appendix
\section{The self-consistent equations and the stability of the empirical edge}\label{B:app-center}

\subsection{Existence and uniqueness of \texorpdfstring{$\bM_{\cut}$ and $\bM_{\emp}$}{M\_c and M\_e}}\label{ss:existence}

\begin{proposition}\label{ss:center}
For all positive semidefinite matrices $\bC_1,\ldots,\bC_N$,
\eqref{eq:empcenter} has a unique solution such that, for every
unit vector $\bu\in\C^n$, $z\mapsto\bu^*\bM_{\emp}(z)\bu$ is the
Stieltjes transform of a probability measure on $[0,\infty)$.
For every $z\in\C_+$, \eqref{eq:cutcenter} has a unique solution
with $\Impart s_{\cut}(z)>0$, and for every unit vector
$\bu\in\C^n$, $z\mapsto\bu^*\bM_{\cut}(z)\bu$ is the Stieltjes
transform of a probability measure with compact support in
$[0,\infty)$.
\end{proposition}

\begin{proof}
To obtain \eqref{eq:empcenter} from a block Dyson equation, use the
self-adjoint, positivity-preserving map on blocks of sizes $n$ and $N$ given by
\[
 \begin{aligned}
 \cS[\bA]&=\diag\left(\frac1N\sum_i\bC_i(\bA_{22})_{ii},
        \left(\frac1N\Tr(\bC_i\bA_{11})\right)_{i=1}^N\right),\\
 \|\cS\|&=\|\cS[\bI_{n+N}]\|
 =\max\{\|\overline{\bC}\|,\max_i\Tr\bC_i/N\}.
 \end{aligned}
\]
By Helton, {Rashidi Far} and Speicher~\cite{HeltonEtAl2007} and Alt, Erd{\H o}s and Kr{\"u}ger~\cite[Proposition~2.1]{AltErdosKruger2020},
$-\cM^{-1}=w\bI_{n+N}+\cS[\cM]$ has a unique solution with positive imaginary
part on $\C_+$. Its matrix-valued measure has mass $\bI_{n+N}$ and is supported
on $|x|\le 2\|\cS\|^{1/2}$ and is symmetric by uniqueness, since
$\cM(-\bar w)=-\cM(w)^*$. For $w=\sqrt z$ with $\Impart w>0$, substituting
the lower diagonal entries $-[w+N^{-1}\Tr(\bC_i\cM_{11}(w))]^{-1}$
in the upper block gives \eqref{eq:empcenter} for
$\bM_{\emp}(z)=\cM_{11}(w)/w$. Its measure is the pushforward of
the upper-block measure under $x\mapsto x^2$. Conversely, for any solution
in the stated class, $w\bM_{\emp}(w^2)$ is the transform of its symmetrized
square-root measure. Adjoining the lower diagonal entries gives a solution
of the block equation with positive imaginary part, hence the unique one.

For \eqref{eq:cutcenter}, fix $z=E+\ii\eta\in\C_+$ and define
$G_{\cut}(s,z)=N^{-1}\Tr\{\bSigma(\bT_{\cut}(s)-z\bI_n)^{-1}\}$
for $s\in\C_+$. Then
\begin{equation}\label{ss:cutpositive}
 \begin{aligned}
 -\Impart\bT_{\cut}(s)
 &=(\Impart s)\frac1N\sum_i
       \E\frac{\rho_i\bx_i\bx_i^\top\chi_i}{|1+\rho_i s|^2}\succeq0,\\
 \Impart G_{\cut}(s,z)
 &\ge\frac\eta N\left\|(\bT_{\cut}(s)-z\bI_n)^{-1}\bSigma^{1/2}\right\|_{\Frob}^2
 \ge\frac{N\eta}{\Tr\bSigma}|G_{\cut}(s,z)|^2.
 \end{aligned}
\end{equation}
Thus $G_{\cut}(\cdot,z)$ maps $\C_+$ into the closed disk with
diameter $[0,\ii\Tr\bSigma/(N\eta)]$ and extends continuously to zero
with positive imaginary part, so that Brouwer's theorem gives a fixed
point in $\C_+$. Since the image is bounded, the Schwarz--Pick lemma gives
uniqueness and
$|\partial_s G_{\cut}|<1$ at the fixed point, which therefore depends
analytically on $z$.

For $x<0$, $G_{\cut}(\cdot,x)$ maps $[0,\Tr\bSigma/(N|x|)]$
into itself, and at any fixed point $s>0$ in this interval,
$0\preceq-s\bT_{\cut}'(s)\preceq\bT_{\cut}(s)$ implies
$0\le s\partial_sG_{\cut}(s,x)<G_{\cut}(s,x)=s$.
Since $\partial_zG_{\cut}(s,x)>0$, the real fixed point extends into
$\C_+$ with positive imaginary part and hence agrees with $s_{\cut}$.
Finally, the fixed-point equation is analytic in $1/z$ near zero with
$s_{\cut}=O(1/z)$ and $\bM_{\cut}=-\bI_n/z+O(z^{-2})$.
The Stieltjes representation and inversion therefore give a probability
measure with compact support in $[0,\infty)$ in each unit direction.
\end{proof}

\subsection{Stability of the empirical edge}\label{ss:deletionsec}

We work on $\cE^\ast$ with the notation of Section~\ref{ss:centerproof}.

\begin{lemma}\label{lem:proof-centerdeletion}
Let $\bM_{\emp}^{(\mathcal T)}$ and $\Lemp^{(\mathcal T)}$ be the matrix
and right edge in Definition~\ref{def:profile-edge} with $\bC_i$ set to
zero for $i\in\mathcal T$ and the normalization $1/N$ retained.
For each fixed $k$, uniformly over
$\mathcal T\subseteq\{1,\ldots,N\}$ with $|\mathcal T|\le k$ and
$z=E+\ii\eta$ in a fixed neighborhood of $\Lemp$ in $\C_+$,
\begin{equation}\label{eq:centerdeletion}
 |\Lemp^{(\mathcal T)}-\Lemp|\prec N^{-1},\qquad
 \|\bM_{\emp}^{(\mathcal T)}(z)-\bM_{\emp}(z)\|
 \prec \frac{N^{-1}}{\sqrt{|E-\Lemp|+\eta}+N^{-1/2}}.
\end{equation}
\end{lemma}

\begin{proof}
We omit the summands indexed by $\mathcal T$ in \eqref{eq:scalarreduction},
and by the resolvent identity, the contraction bound following that equation
and Cauchy's formula, for each fixed $j$,
\[
 \|\hM^{(\mathcal T)}-\hM\|_{C^j(\op)}
 +\|\Upsilon^{(\mathcal T)}-\Upsilon\|_{C^j}
 \lesssim \frac1N\sum_{i\in\mathcal T}\|\bC_i\|
 \prec \frac{|\mathcal T|}{N}
\]
by \eqref{eq:envbounds}. Lemmas~\ref{lem:fold} and~\ref{lem:right-edge-identification}
give $|\Lemp^{(\mathcal T)}-\Lemp|\prec N^{-1}$, and in the square-root coordinate
of Proposition~\ref{prop:empedge}, local inversion gives
\[
 \sup_{|\xi|\le c}\left\|\bM_{\emp}^{(\mathcal T)}(\Lemp^{(\mathcal T)}+\xi^2)
             -\bM_{\emp}(\Lemp+\xi^2)\right\|\prec N^{-1}
\]
on a fixed disk. At the same spectral point $z$, boundedness of the
$\xi$-derivative on a smaller disk gives
\[
 \begin{aligned}
 \|\bM_{\emp}^{(\mathcal T)}(z)-\bM_{\emp}(z)\|
 &\le O_\prec(N^{-1})+C\big|\sqrt{z-\Lemp^{(\mathcal T)}}-\sqrt{z-\Lemp}\big|\\
 &\prec \frac{N^{-1}}{\sqrt{|E-\Lemp|+\eta}+N^{-1/2}},
 \end{aligned}
\]
by rationalizing the two square roots on the same branch.
There are $O(N^k)$ sets with $|\mathcal T|\le k$, so a union bound gives
the stated uniformity.
\end{proof}

\begin{remark}\label{rem:partition}
For any two deterministic partitions of $\{\rho:|\rho-1|\le N^{-\alpha/2}\}$
into at most $N^C$ intervals of length at most $\varsigma=N^{-3}$, the
empirical edges for the same sample differ by $O_\prec(N^{-1})$.
On the common high-probability event the conditional means of $\rho_i$
under the two partitions are within $\varsigma$ of $\rho_i$, and
\eqref{ss:empresponse} compares both responses to $\bH_{\cut}$.
Applying Lemma~\ref{lem:fold} to \eqref{ss:fullresponse} for the two partitions
and using \eqref{ss:matrixelimination} and Cauchy's formula gives
\[
 \begin{aligned}
 |\Lemp-\widetilde\Lemp|
 &\lesssim\|\Upsilon-\widetilde\Upsilon\|_{C^2}\\
 &\prec\|p_{\emp}-\widetilde p_{\emp}\|_{C^2}
  +N^{-1/2}\|\bH_{\emp}-\widetilde{\bH}_{\emp}\|_{C^2(\Frob)}+N^{-1}\\
 &\prec \varsigma+N^{-1/2}\cdot N^{-1/2}+N^{-1}\lesssim N^{-1}.
 \end{aligned}
\]
\end{remark}

\section{Local laws along Paths~I--III}\label{C:app-pathlaw}

\subsection{Proof of Lemma~\ref{ss:gaussianmoments}}\label{C:app-ou-moments}

\begin{proof}
Fix $t\ge0$ and condition on $\cE$, so that the observations in
\eqref{eq:ou-representation} are centered with second moments $\bC_i$. For the centered quadratic
form, \eqref{eq:conditionalqfc} bounds the initial contribution and the
Gaussian moment formula bounds the Gaussian contribution. Integrating first
over $\mathbf g_i$ and applying \eqref{ss:normmoments} gives
\[
 \E_i\big|\widetilde{\bx}_i(0)^\top(\bA+\bA^\top)\bC_i^{1/2}\mathbf g_i\big|^p
 \prec \|\bC_i\|^{p/2}\|\bA\|_{\Frob}^p\prec\|\bA\|_{\Frob}^p .
\]
The flow coefficients are bounded by one, so the argument of
Lemma~\ref{ss:moments}(i) gives the other moment bounds uniformly in the
choice of $t$.

On $\cE^\ast$, $\|\widetilde{\bx}_i(0)\|^2+\Tr\bC_i\le CN$, so Gaussian
concentration gives $\max_i\|\widetilde{\bx}_i(t)\|\le C_1\sqrt N$ with
high probability. Truncating each observation at this level preserves
conditional independence and, by symmetry, centering. H\"older's inequality
on the discarded event preserves the conditional moment bounds and gives
the $O_\prec(N^{-D})$ second-moment error uniformly in $i$ for every
fixed $D>0$. The conditional matrix Bernstein inequality as in
Lemma~\ref{ss:moments}(ii) gives the bound $C+(\log N)^2$ for the
truncated matrix, hence for $\|\bK_t\|$ with high probability.
\end{proof}

\subsection{Proof of Proposition~\ref{se:pathlaw}}\label{C:app-pathlaw-proof}

\begin{proof}
By \eqref{eq:noisepaths}, on Path~I
$\bD_i(\theta)=[1-(1-e^{-T})\theta]\bD_i$, while on Paths~II and~III
$\bD_i(\theta)-e^{-T}\bD_i$ is common to all observations and has norm
$O(TN^{-\mathfrak a})$. Since $\min_i r_i\ge1/2$ with high probability,
the covariances on Path~III are positive by \eqref{eq:noisepaths},
and the proof of Lemma~\ref{ss:gaussianmoments} applies to each path.
Use the reciprocal weights
$w_i(s)=[1+r_i s+N^{-1}\Tr\{\bD_i(\theta)\hM_\theta(s,z)\}]^{-1}$
in the path version of \eqref{eq:scalarreduction}.
The derivative of the matrix map has norm $O_\prec(N^{-1/2}+TN^{-\mathfrak a})$
on the neighborhood in Section~\ref{ss:centerproof}, since
$N^{-1}\max_i\|\bD_i(\theta)\|_1\prec N^{-1/2}+TN^{-\mathfrak a}$
and $\|N^{-1}\sum_i\bC_i(\theta)\|\prec1$.
The path map differs from the original map there by $O_\prec(T)$.
Contraction and Cauchy's formula thus give
$\|\Upsilon_\theta-\Upsilon\|_{C^k}\prec T$ for each fixed $k$ on a smaller
neighborhood. Proposition~\ref{ss:center} and the continuation in
Lemma~\ref{lem:right-edge-identification} identify the critical value with
$L_\theta$, so Proposition~\ref{prop:empedge} and
Lemma~\ref{lem:proof-centerdeletion} apply.
On Path~I the profile also satisfies \eqref{eq:envbounds}, so the proofs
in Sections~\ref{sec:localproof} and~\ref{sa:refreshdrift} give the
averaged and anisotropic estimates, including their deleted versions.

On Paths~II and~III, evaluate $\hM_\theta$ and $w_i$ at
$s=s_{R_\theta}$ and use the trace and deletion notation following
\eqref{se:path-matrices}. Under the path version of \eqref{ss:prior},
let $\Phi$ be the scale in Lemma~\ref{lem:proof-averaging} with
$m_\theta$ in place of $m_{\emp}$. If this a priori bound holds along the
vertical segment from $\eta_0$ to $\eta$, integration of the spectral
representation gives
\[
 \frac1N\Tr|\bR_\theta(E+\ii\eta)|
 \lesssim 1+\int_\eta^{\eta_0}\frac{\Impart m_R(E+\ii v)}v\,\dd v
 \lesssim 1+\log(\eta_0/\eta)
\]
with high probability. We use \eqref{ss:coefficient-gap} with
$\Delta_b=N^{-1}\sum_i r_i\{(1+\varpi_i)^{-1}-w_i(s)\}$,
and since $N^{-1}\sum_i(1+\varpi_i)^{-1}
=1-N^{-1}\Tr(\bK_\theta\bR_\theta)=1-n/N-zm_R$,
taking the trace in the equation for $\hM_\theta$ gives
\begin{equation}\label{se:stableweights}
 \frac1N\sum_i\left(\frac1{1+\varpi_i}-w_i(s)\right)
 =-\frac zN\Tr(\bR_\theta-\hM_\theta)
 +\left(\frac1N\sum_i r_iw_i(s)\right)\Upsilon_\theta(s,z).
\end{equation}
By the Ward identity, \eqref{eq:conditionalqfc} and \eqref{eq:envbounds},
\[
 1+\varpi_i-w_i(s)^{-1}
 =\frac1N\Tr\{(\bD_i(\theta)-e^{-T}\bD_i)(\bR_\theta-\hM_\theta)\}
     +O_\prec(\Phi).
\]
Indeed, deleting the $i$th observation costs $O_\prec((N\eta)^{-1})$, and
$N^{-1}\|\bR_\theta^{(i)}\|_{\Frob}\prec\Phi$ controls both the
centered form and the trace against $e^{-T}\bD_i$. The common trace
is $O_\prec(TN^{-\mathfrak a})$ by the trace norm bound, also after
any fixed number of deletions. Thus the rank-one expansion in
\eqref{ss:fixed-difference} gives the hypotheses of \eqref{eq:column-fluctuation-average}
for the observations along the paths.

Test the rank-one identity \eqref{eq:residual-identity} at $a=1$
against $\bB\hM_\theta$ for bounded $\cE$-measurable $\bB$.
Apply \eqref{eq:column-fluctuation-average} with weight $w_i(s)$
and test $\bB\hM_\theta(s,z)$ on a polynomial grid in $s$ before
substituting $s_{R_\theta}$. Each centered trace and each trace against
$e^{-T}\bD_j$, normalized by $N$, is $O_\prec(\Phi)$. Thus the
reciprocal replacement above and \eqref{ss:finedeletion} give
\begin{equation}\label{se:fourresidual}
 \begin{aligned}
 \frac1N\Tr\{\bB(\bR_\theta-\hM_\theta)\}
 &=-\frac{\Delta_b}{N}\Tr(\bB\hM_\theta\bSigma\bR_\theta)\\
 &\quad-\frac1N\sum_j\left(\frac1{1+\varpi_j}-w_j(s)\right)
       \frac{\Tr\{\bB\hM_\theta(\bD_i(\theta)-e^{-T}\bD_i)\bR_\theta\}}N\\
 &\quad+O_\prec\!\left(\Phi^2+
       \frac{\Phi}N\left|\Tr\{(\bD_i(\theta)-e^{-T}\bD_i)
                               (\bR_\theta-\hM_\theta)\}\right|\right).
 \end{aligned}
\end{equation}
The normalized traces multiplying the two coefficient differences are $O_\prec(1)$ and
$O_\prec(TN^{-\mathfrak a})$, respectively. Taking the maximum over
$\bB=\bI_n,\bSigma,(\bD_i(\theta)-e^{-T}\bD_i)/(TN^{-\mathfrak a})$
in \eqref{se:fourresidual} and using \eqref{se:stableweights} absorbs
an $O_\prec(TN^{-\mathfrak a})$ multiple of this maximum. Hence, for
each of the three tests,
\[
 \frac1N|\Tr\{\bB(\bR_\theta-\hM_\theta)\}|\prec\Phi^2+|\Delta_b|,
 \qquad
 |\Delta_b|\prec\Phi+TN^{-\mathfrak a}(\Phi^2+|\Delta_b|),
\]
which gives $\Delta_b\prec\Phi$.
For $\bB=\bD_i$, Frobenius duality improves the two normalized traces
in \eqref{se:fourresidual} to $O_\prec(\Phi)$ and
$O_\prec(TN^{-\mathfrak a}\Phi)$, so
$N^{-1}|\Tr\{\bD_i(\bR_\theta-\hM_\theta)\}|\prec\Phi^2$ uniformly
in $i$. Expanding as in \eqref{ss:dimprovement} and applying
\eqref{eq:column-fluctuation-average} with weights $r_iw_i(s)^2$ on the
same grid gives
\[
 \Delta_b=-\frac1N\sum_i r_iw_i(s)^2\zeta_i
       +O_\prec(\Phi^2+TN^{-\mathfrak a}|\Delta_b|),
 \qquad \Delta_b\prec\Phi^2 ,
\]
where $\zeta_i=N^{-1}\Tr[(\by_i\by_i^\top-\bC_i(\theta))\bR_\theta^{(i)}]$.
Substitution in \eqref{se:fourresidual}, in particular for $\bB=\bSigma$, gives
\begin{equation}\label{se:reducedresidual}
 \frac1N\left|\Tr\{\bB(\bR_\theta-\hM_\theta)\}\right|
       +|\Upsilon_\theta(s_{R_\theta},z)|\prec\Phi^2 .
\end{equation}

At $\eta_0$, the fixed-height comparison in
Lemma~\ref{lem:resolvent-residual}(i) has an additional $O_\prec(T)$
profile error by \eqref{eq:noisepaths}, giving the a priori bound with a
polynomially small $\Lambda$. Equation~\eqref{se:reducedresidual} and
linear stability improve
both trace errors to $O_\prec(N^{-1})$. Along the vertical grid, until
either error reaches $N^{-\epsilon_0/8}$, the trace norm bound above
holds and $N^{-1}\|\bR_\theta^{(i)}\|_{\Frob}\prec(N\eta)^{-1/2}$.
Apply \eqref{eq:conditionalqfc} on the grid before imposing the
stopping condition. Bounding the centered traces separately in the
derivation of \eqref{se:fourresidual} and using the deletion bound
$2/(N\eta)$ gives \eqref{se:reducedresidual} with error
$O_\prec((N\eta)^{-1/2})$ by the first absorption.
Lemma~\ref{lem:scalar-stability} on the vertical segment and the
bounded $s$-derivative of $\hM_\theta$ improve both errors to
$O_\prec((N\eta)^{-1/4})$, excluding a first exit by continuity.
Starting from this a priori bound, \eqref{se:reducedresidual} and
Lemma~\ref{lem:scalar-stability} improve $\Lambda$ to
$O_\prec((N\eta)^{-1}+\sqrt{\Lambda/(N\eta)})$ as in
Section~\ref{B:ss-avgproof}. Iteration gives \eqref{se:pathaverage}
and \eqref{C:eq-pathresidual}, and exterior stability gives
\eqref{se:pathexterior}. The proofs of \eqref{eq:top-edge-upper} and
\eqref{ss:sharpcount} give edge exclusion and the counting estimate.
After finitely many deletions the normalization remains $1/N$ and
\eqref{eq:centerdeletion} compares the random equivalents.

Finally, couple the observations along each path with the same Gaussian vectors.
The square roots of the Lipschitz covariances are $1/2$-H\"older continuous. The
resolvent identity, the bounds on the norms of the observations and the polynomial derivative
bounds for $L_\theta,\gamma_\theta$ from the critical-point equations
extend the estimates from a polynomial grid to all $\theta$.
\end{proof}

\subsection{Proof of Lemma~\ref{se:lowaverage}}\label{C:app-lowaverage}

\begin{proof}
Take $\bA=(\bI_n-N^{\mathfrak a}\bSigma)_+$, the test in
\eqref{se:markedresidual}, so that on Path~II,
$\bC_i(\theta)=r_i\bSigma+e^{-T}\bD_i
+\theta(1-e^{-T})N^{-\mathfrak a}\bA$. Since
$\bA^{1/2}\bSigma\bA^{1/2}\preceq N^{-\mathfrak a}\bI_n$,
\eqref{eq:envbounds} and \eqref{ss:hilbertsum} give
\[
 \max_i\frac1N\Tr(\bA\bC_i(\theta))
 +\left\|\bA^{1/2}\left(\frac1N\sum_i\bC_i(\theta)\right)\bA^{1/2}\right\|
 \prec N^{-\mathfrak a}+N^{-1/2}\lesssim N^{-\mathfrak a}.
\]
By \eqref{eq:conditionalqfc}, $\max_i\|\bA^{1/2}\by_i\|^2\prec
N^{1-\mathfrak a}$, and the conditional matrix Bernstein inequality with
truncation as in
Lemma~\ref{ss:moments}(ii), followed by the $\theta$-grid argument above, gives
\begin{equation}\label{se:lowenergy}
 \|\bA^{1/2}\bK_\theta\bA^{1/2}\|\prec N^{-\mathfrak a},\qquad
 \|\bA^{1/2}\bK_\theta^{(\mathcal T)}\|^2
 \le \|\bK_\theta\|\,\|\bA^{1/2}\bK_\theta\bA^{1/2}\|
 \prec N^{-\mathfrak a}.
\end{equation}
For $(s,z)$ in a fixed neighborhood of the critical point, evaluate
$\hM_\theta$ at $(s,z)$, where
$z\bI_n+\hM_\theta^{-1}=N^{-1}\sum_i w_i(s)\bC_i(\theta)$ by \eqref{eq:scalarreduction}.
The bounded reciprocals, positivity of the $\bC_i(\theta)$ and the projected
covariance bound above give, by the Cauchy--Schwarz inequality,
\[
 \|(z\bI_n+\hM_\theta^{-1})\bA^{1/2}\|\prec N^{-\mathfrak a/2},\qquad
 \frac1N|\Tr\{\bA(z\bI_n+\hM_\theta^{-1})\}|\prec N^{-\mathfrak a}.
\]
The resolvent identity and symmetry of $\hM_\theta$ then give
\[
 \begin{aligned}
 \|(\hM_\theta+z^{-1}\bI_n)\bA^{1/2}\|&\prec N^{-\mathfrak a/2},\\
 \frac1N|\Tr\{\bA(\hM_\theta+z^{-1}\bI_n)\}|
 &\lesssim \|(z\bI_n+\hM_\theta^{-1})\bA^{1/2}\|^2
       +\frac1N|\Tr\{\bA(z\bI_n+\hM_\theta^{-1})\}|\prec N^{-\mathfrak a}.
 \end{aligned}
\]
Cauchy's formula on a smaller neighborhood gives the asserted derivative
bounds. Expanding about $-z^{-1}\bA^{1/2}$ in the first estimate gives,
uniformly in $i$,
\[
 \begin{aligned}
 \frac1N|\Tr\{\bC_i(\theta)\hM_\theta\bA\hM_\theta\}|
 &\lesssim \frac1N\Tr(\bA\bC_i(\theta))
   +\|\bC_i(\theta)\|\,\|(\hM_\theta+z^{-1}\bI_n)\bA^{1/2}\|^2\\
 &\prec N^{-\mathfrak a}.
 \end{aligned}
\]

At the endpoints $z_\ell$, Proposition~\ref{se:pathlaw} gives the path
version of \eqref{ss:prior} with $\Lambda=(N\eta)^{-1}$. Applying
$z\bR_\theta^{(\mathcal T)}=\bK_\theta^{(\mathcal T)}\bR_\theta^{(\mathcal T)}-\bI_n$
at the conjugate endpoint, \eqref{ss:restored-bounds} and \eqref{se:lowenergy}
give, for bounded $|\mathcal T|$ and $j\in\mathcal T$,
\begin{equation}\label{se:markedWard}
 \begin{aligned}
 \frac1N\|\bR_\theta^{(\mathcal T)}\bA\|_{\Frob}
 &\prec N^{-1/2}+N^{-\mathfrak a/2}\psi\lesssim N^{-\mathfrak a/2}\psi,\\
 \|\bA(\bR_\theta^{(\mathcal T)})^*\by_j\|
 &\prec N^{(1-\mathfrak a)/2}+N^{1-\mathfrak a/2}\psi
 \lesssim N^{1-\mathfrak a/2}\psi .
 \end{aligned}
\end{equation}
For $|\mathcal I|\ge1$, the rightmost minor in \eqref{ss:fixed-difference}
omits the observation that forms its end vector, so multiplication by $\bA$ gains
$N^{-\mathfrak a/2}$ by \eqref{se:markedWard}. For $\mathcal I=\varnothing$
the same gain follows from the Frobenius bound. Applying
\eqref{eq:column-fluctuation-average} to the rescaled traces on a grid in $s$ gives
\begin{equation}\label{se:markedFA}
 \frac1{N^2}\sum_i w_i(s)\Tr\big[(\by_i\by_i^\top-\bC_i(\theta))
               \bR_\theta^{(i)}\bA\hM_\theta(s,z)\big]
 \prec N^{-\mathfrak a/2}\psi^2
\end{equation}
and bounded parameter derivatives extend the estimate to $s=s_{R_\theta}$.

At $s=s_{R_\theta}$, testing \eqref{C:eq-pathresidual} against
$\bD_i(\theta)$ and using \eqref{ss:finedeletion} gives
$w_i(s)-(1+\varpi_i)^{-1}=w_i(s)^2\zeta_i+O_\prec(\psi^2)$.
In the rank-one expansion for the trace against $\bA$, apply
\eqref{C:eq-pathresidual} with test $\bA\hM_\theta(s,z)\bC_i(\theta)$ on the same grid to replace
$\bR_\theta$ by $\hM_\theta$ in the term multiplied by this reciprocal
difference, at cost $O_\prec(\psi^3)$. By \eqref{se:markedWard}, a deletion
costs $O_\prec(N^{-\mathfrak a/2}\psi^2)$, as does replacing
$(1+\varpi_i)^{-1}$ by $w_i(s)$ in a centered trace. Thus
\[
 \begin{aligned}
 \frac1N\Tr\{\bA(\bR_\theta-\hM_\theta)\}
 &=-\frac1{N^2}\sum_i w_i(s)\Tr\big[(\by_i\by_i^\top-\bC_i(\theta))
                      \bR_\theta^{(i)}\bA\hM_\theta\big]\\
 &\quad+\frac1N\sum_i w_i(s)^2\zeta_i
     \frac1N\Tr\{\bC_i(\theta)\hM_\theta\bA\hM_\theta\}
       +O_\prec(N^{-\mathfrak a/2}\psi^2+\psi^3)
 \\
 &=O_\prec(N^{-\mathfrak a/2}\psi^2)
 \end{aligned}
\]
by \eqref{se:markedFA}, \eqref{eq:column-fluctuation-average} and
$\psi\le N^{-\mathfrak a/2}$, which proves \eqref{se:markedresidual}.
\end{proof}

\section{Proof of Lemma~\ref{lem:tw-endpoint}}\label{C:app-regularity}

\begin{proof}
Condition on $\cE$ as in Proposition~\ref{se:pathlaw}, so that the
matching of the scaling factors in Section~\ref{se:gaussiansection} gives
$\mathfrak v\asymp1$. Start an additive
matrix Brownian motion at the normalized observation matrix on Path~III
at $\theta=0$, and a second at a white Gaussian matrix of entry variance
$\mathfrak v/N$, both with entrywise variance rate $1/N$. At $t=\theta\varphi$
the first flow has the Path~III marginal by \eqref{eq:noisepaths}, and the
second is white Gaussian with entry variance $(\mathfrak v+t)/N$. Write
$L,\gamma,m,\bR,\lambda_i$ for the current edge, scaling factor, deterministic
trace, resolvent and ordered Gram eigenvalues, with a superscript
$\mathrm W$ for the white flow when comparing the two.

For either flow $\partial_t\bC_i=\bI_n$, so \eqref{eq:empcenter} and
the derivatives following \eqref{se:potential} give, at fixed $z$,
\begin{equation}\label{couple:traceflow}
 \frac1N\partial_t\mathfrak L^*=m(1-n/N-zm),\qquad
 \partial_t m=-\partial_z\{m(1-n/N-zm)\}.
\end{equation}
The exterior expansion of $m(L+y^2)$ in Section~\ref{ss:edgeproof} is
analytic in $y$, with linear coefficient $\gamma^{3/2}$ and coefficients
smooth in $t$ by the critical-point equations. Comparing $y^{-1}$ and
$y$ in \eqref{couple:traceflow} gives
\begin{equation}\label{couple:velocity}
 \frac{\dd\sqrt L}{\dd t}=-\sqrt L\,m(L)+\frac{1-n/N}{2\sqrt L},
 \qquad \frac1\gamma\frac{\dd\gamma}{\dd t}
 =2m(L)+L\left.\partial_y^2 m(L+y^2)\right|_{y=0}=O(1).
\end{equation}
Thus $|2\sqrt L\,\gamma-2\sqrt{L^{\mathrm W}}\,\gamma^{\mathrm W}|
\le Ct$ by the initial matching of the scaling factors in
Section~\ref{se:gaussiansection}.

Couple the two singular spectra by driving their squared singular values
with common Brownian motions independent of one another and of the initial spectra, as in
Wang~\cite[Section~3.1]{WangDBM}. In time $t/N$ each squared system has the
unique noncolliding strong solution of Graczyk and Ma{\l}ecki~\cite[Section~6.4]{GraczykMalecki2014}
with Dyson index $\mathfrak d=1$ and drift constant
$\mathfrak p=\max(n,N)$, so each coupled spectrum has the
path law of its matrix flow. For each positive upper singular value, It\^o's formula gives
\begin{equation}\label{couple:sde}
 \dd\sqrt{\lambda_i}=\frac{\dd B_i}{\sqrt N}
 +\left[\frac1{2N}\sum_{r\ne i}
  \left(\frac1{\sqrt{\lambda_i}-\sqrt{\lambda_r}}
       +\frac1{\sqrt{\lambda_i}+\sqrt{\lambda_r}}\right)
  +\frac{|n-N|}{2N\sqrt{\lambda_i}}\right]\dd t ,
\end{equation}
where singular-value sums run up to $\min(n,N)$. The upper singular
values stay positive with high probability by rigidity, including when $n=N$.

Take $0<\omega-\mathfrak a<1/100$, set $k_N=\lfloor N^{\omega-\mathfrak a}\rfloor$
and write
\[
 \mathfrak u_i=(\sqrt{\lambda_i}-\sqrt L)
              -(\sqrt{\lambda_i^{\mathrm W}}-\sqrt{L^{\mathrm W}}).
\]
For either flow, \eqref{eq:airyscale} and \eqref{eq:rigidity} give, for
$r\le k_N^8$,
\[
 \sqrt L-\sqrt{\lambda_r}
 =\frac1{2\sqrt L\,\gamma}\left(\frac{3\pi r}{2N}\right)^{2/3}
 +O_\prec\!\left(N^{-2/3}r^{-1/3}+(r/N)^{4/3}\right).
\]
Together with \eqref{couple:velocity} and $\varphi\asymp N^{-1/3}k_N$, this yields
\begin{equation}\label{se:coupling-pinned}
 \max_{k_N<r\le k_N^8}|\mathfrak u_r|
 \prec N^{-2/3}k_N^{-1/3}+\varphi(k_N^8/N)^{2/3}+(k_N^8/N)^{4/3}
 \lesssim N^{-2/3}k_N^{-1/3}.
\end{equation}
The fixed-time count and rigidity bounds follow from
Proposition~\ref{se:pathlaw} and Section~\ref{sec:rigidityproof} for both
profiles. To use these bounds and the trace estimate below uniformly in
$0\le t\le\varphi$, take a mesh of size $N^{-A}$. The matrix Brownian
increments within each interval are $O_\prec(N^{(1-A)/2})$ in Frobenius
norm. Weyl's inequality and the resolvent identity extend the grid
bounds to each interval for sufficiently large $A$, using
\eqref{couple:traceflow} and the regular edge expansion for the
deterministic traces and quantiles.

To estimate the drift from $r>k_N^8$, take
$\eta=N^{-2/3}k_N^{3/2}$ and $w=\sqrt L+\ii\eta$ for either flow.
Partial fractions, \eqref{se:pathaverage} at $z=w^2$, and
\eqref{couple:velocity} give
\[
\begin{aligned}
 &\frac1{2N}\sum_r\left(\frac1{w-\sqrt{\lambda_r}}
                       +\frac1{w+\sqrt{\lambda_r}}\right)+\frac{|n-N|}{2Nw}
 =-\frac wN\Tr\bR(w^2)+\frac{1-n/N}{2w}\\
 &\qquad=\frac{\dd\sqrt L}{\dd t}
  -\frac{(2\sqrt L\,\gamma)^{3/2}}{2}\sqrt{\ii\eta}
  +O_\prec\!\left((N\eta)^{-1}+\eta\right).
\end{aligned}
\]
For the first $k_N^8$ poles take the current classical location $q_{k_N^8}$ and
set $x=\sqrt L-\sqrt{q_{k_N^8}}\asymp(k_N^8/N)^{2/3}$.
Truncating the two upper counts at rank $k_N^8$ preserves their
$O_\prec(1)$ difference in \eqref{ss:sharpcount}, so integration by
parts against $(y+\ii\eta)^{-1}$ costs $O_\prec((N\eta)^{-1})$.
Changing variables in \eqref{eq:airyscale} therefore gives
\[
\begin{aligned}
 \frac1{2N}\sum_{r\le k_N^8}\frac1{w-\sqrt{\lambda_r}}
 &=\frac{(2\sqrt L\,\gamma)^{3/2}}{2\pi}
     \int_0^x\frac{\sqrt y}{y+\ii\eta}\,\dd y
     +O_\prec\!\left((N\eta)^{-1}+k_N^8/N\right)\\
 &=\frac{2\sqrt L\,\gamma}{\pi}\left(\frac{3\pi k_N^8}{2N}\right)^{1/3}
   -\frac{(2\sqrt L\,\gamma)^{3/2}}{2}\sqrt{\ii\eta}\\
 &\quad+O_\prec\!\left((N\eta)^{-1}+k_N^8/N+\eta(N/k_N^8)^{1/3}\right).
\end{aligned}
\]
On subtracting, the $\sqrt{\ii\eta}$ terms cancel, and for $i\le k_N$,
$|\sqrt{\lambda_i}-\sqrt L|\prec(k_N/N)^{2/3}=o(\eta)$.
After the first $k_N^8$ poles are removed, rigidity bounds the cost of replacing
$w$ by $\sqrt{\lambda_i}$ in the remaining sums by
\[
 C\eta\left(1+\frac1N\sum_{k_N^8<r\le c_*N}(N/r)^{4/3}\right)
 \lesssim\eta(N/k_N^8)^{1/3}
\]
with high probability, and omitting the $r=i$ mirror term costs $O(N^{-1})$.
Using \eqref{couple:velocity} in the leading term, we obtain for the
difference of the remaining drifts relative to their edge velocities,
uniformly in $i\le k_N$,
\[
 O_\prec\!\left(\varphi(k_N^8/N)^{1/3}+(N\eta)^{-1}
              +\eta(N/k_N^8)^{1/3}+k_N^8/N\right)
 =O_\prec(N^{-1/3}k_N^{-7/6}).
\]

Subtracting \eqref{couple:sde} for the two flows cancels the Brownian terms
and gives, for $i\le k_N$,
\[
 \frac{\dd\mathfrak u_i}{\dd t}
 =-\frac1{2N}\sum_{\substack{r\le k_N^8\\r\ne i}}
 \frac{\mathfrak u_i-\mathfrak u_r}
 {(\sqrt{\lambda_i}-\sqrt{\lambda_r})
  (\sqrt{\lambda_i^{\mathrm W}}-\sqrt{\lambda_r^{\mathrm W}})}
 +O_\prec(N^{-1/3}k_N^{-7/6}).
\]
By \eqref{se:coupling-pinned}, the boundary maximum over $k_N<r\le k_N^8$
is at most $N^{-2/3}k_N^{-1/10}$ with high probability. Above this level
the signed interaction terms are nonpositive at a maximizing index.
For $2k_N\le r\le3k_N$ both gaps in the denominator are at most
$C(k_N/N)^{2/3}$ by rigidity. Keeping this block in the differential
inequality, valid for almost every $t$, and integrating gives, with high probability,
\[
\begin{aligned}
 &\frac{\dd}{\dd t}\left(\max_{i\le k_N}|\mathfrak u_i|-N^{-2/3}k_N^{-1/10}\right)_+\\
 &\qquad\le -cN^{1/3}k_N^{-1/3}
       \left(\max_{i\le k_N}|\mathfrak u_i|-N^{-2/3}k_N^{-1/10}\right)_+
       +N^{-1/3}k_N^{-11/10},\\
 &\max_{i\le k_N}|\mathfrak u_i(\varphi)|
 \le N^{-2/3}k_N^{-1/10}+O(1)e^{-ck_N^{2/3}}
       +\varphi N^{-1/3}k_N^{-11/10}
 \lesssim N^{-2/3}k_N^{-1/10}.
\end{aligned}
\]
At $t=\varphi$, squaring the singular values and using
\eqref{couple:velocity} and rigidity yields, for each fixed $k$ and
$v=\mathfrak v+\varphi$,
\[
 \max_{j\le k}\big|\gamma^+(\lambda_j^+-L^+)
   -\gamma^{\mathrm W}(v)(\lambda_j^{\mathrm W}-L^{\mathrm W}(v))\big|
 \prec N^{-2/3}k_N^{-1/10}+\varphi N^{-2/3}+N^{-4/3}.
\]
Sampling each terminal matrix from its conditional law given $\cE$ and
its coupled singular values lifts the coupling to the matrices. Since the
last bound is $o_{\Prob}(N^{-2/3})$, the conditional probability in
Lemma~\ref{lem:tw-endpoint} tends to zero in probability.
\end{proof}

\begin{samepage}
\section{Smoothed and sharp counts}\label{C:app-desmooth}

\begin{lemma}\label{se:desmooth}
For $\bK_0$ and $\bY^+\bY^{+\top}$, use their respective edge and scaling factor
$(L,\gamma)=(\Lemp,\gamma_{\emp})$ and $(L^+,\gamma^+)$ in
\eqref{eq:edge-count-window} and \eqref{eq:edge-smoothed-count}.
For the ordered eigenvalues of either matrix set $Z_j=\gamma N^{2/3}(\lambda_j-L)$.
With high probability, for $1\le r\le k$ and uniformly over shifts of each
$u_r$ by $O(N^{-\nu/2})$,
\begin{equation}\label{se:countsandwich}
 (1-o(1))\#\{j:Z_j\ge u_r+N^{-\nu/2}\}\le\Theta_r
   \le\#\{j:Z_j\ge u_r-N^{-\nu/2}\}+o(1).
\end{equation}
\end{lemma}
\end{samepage}

\begin{proof}
Following Pillai and Yin~\cite[Lemma~4.1 and Corollary~4.2]{PillaiYin2014}, write
$E=E(u_r)$, $h=N^{-\nu/2}/(\gamma N^{2/3})$ and $w=U-E\asymp N^{-2/3+\nu/4}$.
The edge bounds \eqref{eq:top-edge-upper} and \eqref{ss:sharpcount}
apply to both matrices by Section~\ref{sec:rigidityproof} and the proof
of Proposition~\ref{se:pathlaw}, and in particular $\lambda_1<U-h$ with
high probability. Each eigenvalue above $E+h$ then contributes at least
$1-C\eta/h$ to the integral in \eqref{eq:edge-smoothed-count}, giving the
lower bound in \eqref{se:countsandwich}.

For the upper bound, \eqref{ss:sharpcount} and the square-root density
give $\#\{j:|\lambda_j-E|\le2d\}\prec1+N^{2/3}d+Nd^{3/2}$ for
$h\le d\le c$, uniformly over the stated shifts. Summing the kernel
integrals below $E-h$ over $d=2^j h\le c$, $j\ge0$, gives
\[
 \begin{aligned}
 \Theta_r-\#\{j:\lambda_j\ge E-h\}
 &\le \frac1\pi\sum_{\lambda_j<E-h}
      \int_E^U\frac{\eta\,\dd x}{(x-\lambda_j)^2+\eta^2}\\
 &\prec \sum_d (1+N^{2/3}d+Nd^{3/2})
       \min\!\left\{\frac{\eta}{d},\frac{\eta w}{d^2}\right\}+N\eta w\\
 &\lesssim \eta/h+N^{2/3}\eta\log N+N\eta\sqrt w+N\eta w
 \lesssim N^{-\nu/2}.
 \end{aligned}
\]
\end{proof}

\medskip
\noindent\textbf{Statement on AI use.}\enspace
The authors formulated the research problem and developed the main ideas
and arguments of the proofs. They used Codex (OpenAI), including
\mbox{GPT-6 Astra} and \mbox{GPT-6.2 Astra}, to assist with literature searches,
check mathematical calculations and proofs, work out some technical
details, and revise the manuscript and its LaTeX source. The authors
reviewed all AI-assisted material, verified the final proofs, and take
full responsibility for the accuracy and integrity of the manuscript.

\raggedbottom
\bibliographystyle{plain}
\bibliography{references}
\end{document}